\documentclass[12pt,reqno,letterpaper]{amsart}
\usepackage[OT1]{fontenc}
\usepackage{amsthm,amsmath,amsfonts,amssymb,amsaddr}
\usepackage{mathtools}
\usepackage{booktabs,graphicx,enumitem}
\usepackage{natbib}
\usepackage{fullpage}
\usepackage{newtxtext,newtxmath}
\usepackage{accsupp,needspace}
\usepackage[unicode,hidelinks,bookmarksnumbered]{hyperref}
\usepackage{bookmark}
\usepackage[figure,table]{hypcap}
\hypersetup{
  pdftitle={Oracle Risk and Inference on the Error Variance under Adaptive Bayesian Shrinkage},
  pdfauthor={Tomoya Wakayama},
  pdfkeywords={Adaptive shrinkage, Horseshoe prior, Hyperprior, Minimax risk, Oracle risk, Signal strength, Inference on the error variance}
}

\mathtoolsset{showonlyrefs=true}
\numberwithin{equation}{section}
\newtheorem{theorem}{Theorem}[section]
\newtheorem{corollary}[theorem]{Corollary}
\newtheorem{lemma}[theorem]{Lemma}
\newtheorem{proposition}[theorem]{Proposition}

\newcommand{\svar}{s_{\rm var}}
\newcommand{\T}{\mathrm{\scriptscriptstyle T}}
\expandafter\def\csname descriptionphase\endcsname{The horizontal axis gives the number of signals and the vertical axis the risk reduction factor. For a bounded factor, inference on the error variance is efficient only to the left of the vertical boundary, and the posterior mean never attains the oracle risk. For a diverging factor, the posterior mean attains the oracle risk throughout, and inference on the error variance is efficient only to the left of the sloping boundary. On the dotted vertical line a fixed positive linear penalty achieves both goals for normal product priors. For the horseshoe and Cauchy slab only the posterior mean attains its goal. Without a penalty neither goal holds there. The hatched region is unattainable.}
\expandafter\def\csname descriptionslab\endcsname{Six panels compare the Cauchy slab priors at k = 3. At one million observations, increasing the signal count from 72 to 269 leaves the unpenalized prior's risk ratio near 2.04 while the mean total variation distance rises from 0.255 to 0.677. The penalized prior gives lower values of both measures.}
\expandafter\def\csname descriptionproducts\endcsname{Two panels compare risk at zero coefficients and total risk per signal at k = 3. At one million observations, the beta mixture exceeds the bounded mixture by 0.570 at null coordinates and 0.569 overall.}
\expandafter\def\csname descriptionslab-weak\endcsname{Six panels compare the Cauchy slab priors at k = 2. At one million observations with the unpenalized prior, increasing the signal count from 72 to 269 raises the risk ratio from 2.109 to 2.132 and the mean total variation distance from 0.254 to 0.674.}
\expandafter\def\csname descriptionproducts-weak\endcsname{Two panels compare risk at zero coefficients and total risk per signal at k = 2. At one thousand observations the beta mixture has lower total risk than the rapidly vanishing mixture despite a higher loss at zero coefficients. The ordering of total risk reverses at all larger sample sizes.}

\newcommand{\slabcaption}[1]{%
Cauchy slab with $k=#1$. The top row shows the risk ratio $R_n/s$ and the bottom
row the mean total variation distance $D_{\rm TV}$ for the unpenalized prior
(uniform on $\tau$, solid lines with filled circles) and the penalized prior
(\mbox{$\mathrm{Beta}(1,1+p)$}, dashes with open squares).
Dotted lines mark the oracle risk ratio of one. Short grey dashes show the mean
distance when the variance update uses only observations at null coordinates. Vertical bars show
$\pm1.96$ Monte Carlo standard errors over $2000$ replications.}
\newcommand{\productcaption}[1]{%
Normal product priors with $k=#1$ and $s$ nearest to $\svar$.
Panels (a) and (b) show $R_0/s$ and $R_n/s$ for five hyperpriors.
Dashed lines with squares denote the fixed penalty, dot-dashed lines with
triangles the bounded mixture, solid lines with filled circles the beta mixture, dotted lines with diamonds the rapidly vanishing
mixture and short grey dashes with open circles the unpenalized prior.
The density of the rapidly vanishing mixture is proportional to
$\exp\{-\exp(c^{-3})\}$ on $(0,1)$. The horizontal dotted line in (b)
marks one. Vertical bars show $\pm1.96$ Monte Carlo standard errors
over 2000 replications. Horizontal offsets separate methods.}

\AddToHook{cmd/thebibliography/after}{\rightskip=0pt plus 1.5em\relax\interlinepenalty=10000}
\providecommand{\doi}[1]{doi:\nobreakspace\href{https://doi.org/#1}{\nolinkurl{#1}}}

\title{Oracle Risk and Inference on the Error Variance\\
       under Adaptive Bayesian Shrinkage}
\author{Tomoya Wakayama}
\address{RIKEN Center for Advanced Intelligence Project}
\date{December 22, 2026}

\AddToHook{cmd/@set@authors@addresses/after}{\bigskip\medskip\nobreak}

\begin{document}
\pdfbookmark[1]{Title and Abstract}{front}
\begin{abstract}
In sparse linear regression, adaptive Bayesian shrinkage can match the risk of
an oracle that knows the support yet yield inefficient posterior inference on
the error variance. The converse can also occur. Small fitted values at zero
coefficients can contribute little to squared error while collectively
shifting the variance posterior downwards. We study this effect for the
horseshoe, a spike-and-slab prior with a Cauchy slab and products of
independent normal variables. All hyperpriors in our class yield the same
sharp minimax risk. When the loss from excessive shrinkage of signals is
negligible relative to the oracle risk, both properties depend on how much
noise is fitted at zero coefficients, and we give necessary and sufficient
conditions for each. Efficient inference on the error variance becomes the
more demanding of the two when the number of signals grows sufficiently fast
with the sample size. Even when that loss is negligible, the posterior mean
fails to match the oracle under the standard half-Cauchy prior on the
horseshoe scale or the uniform prior on the slab weight. With a fixed positive
linear penalty on weak shrinkage, it attains the oracle risk in all three
families.
\end{abstract}
\maketitle

% introduction.tex
\section{Introduction}

When the signals in a sparse regression stand out clearly from the noise, not knowing
where they are should cost little, although their sizes must still be estimated. Many
procedures adapt to unknown sparsity and are asymptotically minimax
\citep{AbramovichEtAl2006Adapting,SuCandes2016Slope}, and sharp conditions are known for
recovering the support \citep{ButuceaEtAl2018Hamming}. \citet{Ndaoud2019Interplay} showed
that, for strong enough signals, the minimax risk falls to that of an oracle who knows the
support, even without exact recovery of the support. We say that an estimator attains the oracle risk if its risk agrees to first order with that of least squares on the true support.

Knowing the support has a second benefit when the error variance is unknown. The residuals from least squares on the true support contain only noise. Their sum of squares divided by the residual degrees of freedom yields an unbiased estimator of the error variance.
When the support is unknown, the scaled lasso estimates the coefficients
and the noise level jointly \citep{SunZhang2012Scaled}. Variance estimates can be
too small when irrelevant variables fit noise \citep{FanEtAl2012Variance}. The same
concern arises when Bayesian shrinkage adapts to unknown sparsity.
Heavy-tailed local scales protect large signals
\citep{CarvalhoEtAl2010Horseshoe}, and a shared shrinkage parameter is learned
from the data
\citep{VanderPasEtAl2017Adaptive,PaulChakrabarti2025Contraction}.
We aim to characterize when adaptive shrinkage achieves oracle accuracy for
the mean and when the variance posterior has the same normal limit as if the
support were known.

Sharp minimaxity does not tell us when either goal is attained. We take the
design matrix $X$ of $n$ observations on $p$ predictors to be orthogonal, with
$X^{\T}X=nI_p$, where $I_p$ is the identity matrix of order $p$. This
lets us isolate the contribution of each observation. The
oracle risk in units of the error variance is then $s$, the number of nonzero
coefficients, whereas the minimax risk is $2s\log(p/s)$ to first order
\citep[Sections~8.6--8.8]{DonohoEtAl1992NearlyBlack,Johnstone2019Gaussian}. Every
hyperprior in our class attains this minimax risk. An error of order $s$
disappears from the leading minimax term, although it is of the same order as
the entire oracle risk. How much noise does the posterior mean still fit at zero coefficients when it estimates the signals accurately?
We answer this question for three ways of learning the amount of shrinkage from
the data, namely the global scale of the horseshoe, the slab weight of a
spike-and-slab prior with a Cauchy slab, and a common number of factors in products of independent normal variables. The resulting normal product priors extend the two-factor prior of
\citet{ZhouEtAl2015Product}.

Our main result is that in all three families the risk $R_0$ of fitting noise at zero coefficients governs both goals, on different scales. Put $\svar=n^{1/2}/\log n$.
Suppose there are exactly $s$ signals in the range of Section~\ref{sec:criteria}.
The loss $M_n$ in~\eqref{eq:Mn} measures the effect of shrinking signals nearly to zero. When $M_n=o(s)$, Corollary~\ref{cor:two} shows that the posterior mean
attains the oracle risk if and only if $R_0=o(s)$, since the risk on the
support is $s+o(s)$. Inference on the error variance is efficient if and only if
$R_0=o(\svar)$. The variance score is the derivative of the marginal loglikelihood with respect to the variance. Fitting noise at zero coefficients lowers its expectation by an amount of order $R_0\log n$. This shift must be negligible
relative to the pure-noise fluctuations of order $n^{1/2}$. Attaining the oracle risk imposes the tighter bound when $s=o(\svar)$, even if $s$ diverges, and
efficient inference does so when $\svar=o(s)$.

We next show how the hyperprior determines the order of $R_0$. A scalar equation
balances the gain from fitting strong signals against the likelihood cost at zero coefficients and any penalty on weak shrinkage. When $M_n=o(s)$, the standard half-Cauchy prior on
the horseshoe scale and the uniform prior on the slab weight leave $R_0$ of
order $s$. Their posterior means are sharp minimax but fail to attain the oracle risk. A linear penalty with any fixed positive coefficient
(Section~\ref{sec:balance}) allows the posterior mean to attain the oracle risk in all three families. For example,
this can be achieved by replacing the uniform prior on the slab weight with
a $\mathrm{Beta}(1,1+p)$ prior or by multiplying the half-Cauchy density
of the horseshoe scale $\tau$ by $\exp(-p\tau)$ and normalizing.

We also locate the transition from the minimax risk to the oracle risk,
studied by \citet{Ndaoud2019Interplay}, for posterior means that learn
the shrinkage from the data. When every signal
reaches the standardized threshold $\{2\log(p/s)\}^{1/2}$ for signal retention,
the leading loss from excessive shrinkage of signals is common to all hyperpriors in our class.
Even if $R_0=o(s)$, uniform attainment of the oracle risk requires the weakest signal to exceed this threshold by about $\{2\log\log(p/s)\}^{1/2}$. For equally strong
signals near this boundary, we give the limiting risk ratio. Signal strength
thus determines when the loss from excessive shrinkage becomes negligible, and the hyperprior
determines whether the remaining risk is small enough for the intended inference.

Further results describe the limits of inference on the error variance when $M_n=o(s)$.
No hyperprior in our class yields efficient inference at $s\asymp n^{1/2}$.
At $s\asymp\svar$, the joint posterior can lose efficiency even when the
directions orthogonal to the columns of $X$ alone suffice for efficient
estimation. With a fixed positive linear penalty, only normal product priors attain
both goals when $p=n$ and $s\asymp(n/\log n)^{1/2}$. Mixing over the penalty
coefficient can eliminate this improvement if the mixing law puts enough mass near zero.

These results complement several lines of work. For the horseshoe,
\citet{VanderPasEtAl2014Horseshoe} bounded the risk at zero coefficients
separately at a given global scale. With known variance,
\citet{GhoshChakrabarti2017Optimality} obtained sharp minimaxity at two
prescribed scales, but here the scale is learned from the data and the
variance is unknown. The oracle scale of
\citet{Han2026HigherOrder} minimizes the worst-case risk for a given prior,
whereas our oracle fits least squares on the known support.
\Citet{VanderPasEtAl2017Adaptive} and \citet{Song2020Sharp} used prior
probabilities of intervals of the global scale to obtain adaptive posterior
contraction. We compare posterior odds of such intervals to obtain upper and
lower risk bounds of the same order. Other work used exponentially decreasing
priors on model size \citep{CastilloVanderVaart2012Needles} or calibrated the
global scale to an anticipated effective number of nonzero coefficients
\citep{PiironenVehtari2017Sparsity}. For the variance,
\citet{SunZhang2012Scaled} proved asymptotic normality of a noise level
estimator, and \citet{SongLiang2023Nearly} approximated the joint posterior of
the active coefficients and variance under conditions for consistent selection,
while we assess the marginal variance posterior directly.
% model.tex
\section{Model and Adaptive Priors}\label{sec:model}

\subsection{Model and Inferential Goals}\label{sec:criteria}

We observe a response vector $Y$ with true coefficients $\beta^*$, Gaussian
errors $\varepsilon$ and unknown variance $v^*$,
\begin{equation}\label{eq:model}
  Y=X\beta^*+\varepsilon,\qquad X^{\T}X=nI_p,\qquad \varepsilon\sim N(0,v^*I_n),
\end{equation}
where $I_n$ is the identity of order $n$, $S=\{j:\beta^*_j\ne0\}$ is the support and $\sigma^*=(v^*)^{1/2}$ is the
unknown noise level. Write $\operatorname{pr}^*$ and $E^*$ for probability and expectation
under~\eqref{eq:model}. The columns of $X$ are orthogonal and have equal length,
so $p\le n$. Rotate $Y$ into an orthonormal basis whose first
$p$ vectors are the columns of $n^{-1/2}X$, and divide by $\sigma^*$. This gives
\[
  x_i=\theta_i+Z_i\quad(i=1,\ldots,n),\qquad
  \theta_j=n^{1/2}\beta^*_j/\sigma^*\ (j\le p),\qquad \theta_i=0\ (i>p),
\]
with independent standard normal $Z_i$. The unknown $\sigma^*$ serves only to
express sampling distributions and risk in noise units, and the posterior is
computed from $Y$. The rotated likelihood factors over coordinates, but the fitted values
remain dependent through the shared shrinkage parameter and variance.
For a general design, orthogonalization can destroy sparsity.

For worst-case risk we allow at most $s$ nonzero coefficients and take
\[
  \Theta_s=\{\beta\in\mathbb{R}^p:\ \|\beta\|_0\le s,\ \|\beta\|_\infty\le M_0\}
\]
with $M_0>0$ fixed. In comparisons with the oracle for an individual vector
$\beta^*\in\Theta_s$, we take $|S|=s$. We fix $0<\eta<1$ and consider
$1\le s\le pn^{-\eta}$ and $v^*$ in a fixed compact subinterval of $(0,\infty)$.
These bounds give $|\theta_j|=O(n^{1/2})$ uniformly and allow arbitrarily weak
signals.

For the posterior mean $\hat\beta$ we use the squared error of the fitted mean in units
of the true variance,
\begin{equation}\label{eq:risk}
  R_n=E^*\{\|X(\hat\beta-\beta^*)\|^2\}/v^*=\sum_{j\le p}E^*\{(\hat\theta_j-\theta_j)^2\},
  \qquad \hat\theta_j=n^{1/2}\hat\beta_j/\sigma^*.
\end{equation}
Write $R_n=R_0+R_S$, where $R_0$ is the risk at zero coefficients and $R_S$ is the risk on the support. We call the coordinates outside the support null coordinates.
The oracle uses $x_j$ on $S$ and zero elsewhere. Each nonzero coefficient contributes one unit to the standardized risk of the oracle, so for $|S|=s$ its risk is $s$. We say that the posterior mean attains the oracle risk if $R_n/s\to1$.

For a candidate variance $v$, put $r=v/v^*$ and define the oracle centre
\[
  Z_{\rm or}=(2n)^{-1/2}\sum_{i\notin S}(Z_i^2-1),
\]
using the $p-s$ null coordinates and the $n-p$ directions outside the column space of
$X$. Let $\mathcal{L}(\cdot\mid Y)$ denote the posterior law. We call inference on the error variance efficient if the total variation distance tends to zero in probability,
\begin{equation}\label{eq:efficient}
  D_{\rm TV}=\bigl\|\mathcal{L}\{(n/2)^{1/2}(r-1)\mid Y\}-N(Z_{\rm or},1)\bigr\|_{\rm TV}
  \xrightarrow{\mathrm{pr}^*}0.
\end{equation}
The oracle has $n-s$ independent noise coordinates for estimating $v$.
Since $s=o(n)$, using $n$ in the normalization has no first-order effect.
Since $s(\log n)^2=o(n)$, the signals contribute negligibly to the
curvature of the variance loglikelihood.
The total variation distance in~\eqref{eq:efficient} measures agreement in
both the random centre and the spread. As $Z_{\rm or}$ is asymptotically
standard normal, equal-tailed credible intervals for $v$ then have
asymptotically nominal frequentist coverage at each fixed credibility level.

\citet{FinocchioSchmidtHieber2020Variance} studied the variance posterior for
Gaussian sequences with some known means. \citet{BandyopadhyayGhosh2026Unknown}
studied posterior means with a separate unknown variance per coordinate.

In the bounds below $c$ and $C$ denote fixed positive constants that may vary
between inequalities. We write $a\lesssim b$ if $a\le Cb$, and $a\asymp b$
if both $a\lesssim b$ and $b\lesssim a$. The symbols $O_{\mathrm p}$ and $o_{\mathrm p}$
refer to stochastic orders under model~\eqref{eq:model}.

\subsection{Adaptive Priors and a Common Shrinkage Scale}\label{sec:priors}

Some conjugate priors tie the coefficient scale to the error variance and can lead to
posterior underestimation of the variance \citep{MoranEtAl2019Variance}. We therefore give $v$ an inverse gamma prior with fixed positive shape and scale,
independent of the coefficients. This separates the two scales a priori but not a
posteriori, since even at fixed shrinkage fitting noise can shift the variance score
through the likelihood.

We express the shared parameter of each prior on a common scale $q$, with
larger values giving weaker shrinkage. This scale measures the expected
number of coefficients that escape strong shrinkage, exactly for the slab,
up to a constant factor for the horseshoe and as an upper bound for the product prior.

\emph{Horseshoe and Cauchy slab.} Given the shared parameter $\tau$, the scaled coefficients
$U=n^{1/2}\beta_j$ are independent across $j$. With $C_{\rm loc}$ standard
Cauchy and $G$ an independent standard normal variable, the horseshoe and
the spike-and-slab prior specify, respectively,
\[
  U=\tau|C_{\rm loc}|G,\qquad
  U\sim(1-\tau)\delta_0+\tau\,\mathcal{L}(C_{\rm loc}).
\]
The global scale $\tau>0$ of the horseshoe prior is estimated from the data \citep{CarvalhoEtAl2010Horseshoe}.
The slab has unknown weight $0<\tau\le1$ against a point mass $\delta_0$ at zero.
\citet{JohnstoneSilverman2004Needles} estimated this weight by marginal
maximum likelihood (see also \citet{CastilloMismer2018} for a Cauchy slab), and
\citet[Example~2.2]{CastilloVanderVaart2012Needles} related a beta prior on it
to an exponentially decreasing prior on the model size.

For both families set $q=p\tau$. For the slab, $q$ is the expected number of
nonzero coefficients given $\tau$. Horseshoe coefficients are nonzero almost
surely, so we count local scales $\tau|C_{\rm loc}|$ exceeding one in the
units of $U$. Their expected number is asymptotic to $2q/\pi$ as $\tau\to0$.

\emph{Normal product priors.} Conditional on the number $L$ of scale factors, the coefficients are independent with
\[
  \beta_j=G_{j0}\prod_{k=1}^{L}|G_{jk}|,
\]
where the $G_{jk}$ are independent standard normal variables, so $\beta_j$ has the distribution of a product of $L+1$ independent standard normal variables. \citet{ZhouEtAl2015Product} used two factors for sparse
signal recovery. \citet{RoyEtAl2021PING} proposed choosing the number of factors in products
of spatial processes by cross-validation.

The number of scale factors $L$ is common to all coefficients. We average the conditional estimates over its posterior distribution. Increasing $L$ concentrates more prior mass near zero while preserving heavy tails.

To express $L$ on the common scale $q$, we bound the expected number of local scales
$\prod_{k=1}^{\ell}|G_{jk}|$ that exceed $n^{-1/2}$ when $L=\ell$. This is the same cutoff as one
in the units of $U$. By Markov's inequality the expected count is at most
\[
Q_\ell=p\min_{t\ge0}\bigl[n^{t/2}\{E(|G|^t)\}^{\ell}\bigr].
\]
The bound equals $p$ for small values of $\ell$ and then decreases with $\ell$. We take $q=Q_L$ and write
$L_e=\min\{\ell\ge 1:Q_\ell\le 1\}$ for the smallest number of scale factors that makes this bound at most one.

\subsection{The Balance Equation and Risk Reduction}\label{sec:balance}

The posterior location of $q$ is set by a balance between the signals,
the null coordinates and the hyperprior.
Suppose a fixed positive fraction of the signals lie well above the threshold for signal retention. Increasing $q$ by a fixed factor can improve the
loglikelihood by order one for each such signal. The combined gain, of order
$s$, competes with the loglikelihood cost at null coordinates and a penalty
$\psi_n(q)$ that reduces prior mass at large $q$.

We use $q_s$ for the value that balances these contributions. Here $s$ denotes the true
number of signals or an upper bound used in the analysis. We choose the
hyperprior without knowing $s$. Section~\ref{sec:hyperprior-conditions} gives the conditions
on its probabilities.

For the horseshoe, multiply the half-Cauchy density of $\tau$ by
$\exp(-c_np\tau)$ and normalize, with $0\le c_n\le C_0$ for a fixed $C_0>0$
(cf.~the exponential prior used for prediction by \citet[(3.3)]{ZhaiRockova2026}). At $c_n=0$ this gives
the original half-Cauchy density. For $q$ near $q_s$ and $v=v^*$, consider the null coordinates at which $|x_j|$ exceeds a sufficiently large multiple of $(\log n)^{1/2}$.
The horseshoe predicts a mean count of order $q(\log n)^{-1/2}$, but pure noise rarely
produces even one. This excess tail mass leaves less probability for typical
noise observations. The expected loglikelihood cost is therefore of order
$q(\log n)^{-1/2}$ and the penalty is $c_nq$. We obtain
\[
  q_s(\log n)^{-1/2}+c_nq_s=s,\qquad
  q_s=\frac{s(\log n)^{1/2}}{1+c_n(\log n)^{1/2}}.
\]
Without the penalty, the solution is $s(\log n)^{1/2}$. Dividing this value by the
penalized solution $q_s$ gives $1+c_n(\log n)^{1/2}$, the risk reduction factor $F_s$ in
this example. Under suitable signal conditions, the
risk at null coordinates is of order $s/F_s$.

In general, for $q$ near $q_s$, the cost at null coordinates is of order $q(\log n)^{-\gamma_s}$, with an exponent
$\gamma_s$ that depends on the prior family. For the horseshoe and the slab, $\gamma_s=1/2$. For the product prior, $\gamma_s$ depends only on the ratio $\log(p/s)/\log n$ and stays in a fixed closed
subinterval of $(1/2,1)$. We define it in Appendix~\ref{app:conditions}. The general balance equation defines
$q_s>0$ and $F_s$ by
\begin{equation}\label{eq:balance}
q_s(\log n)^{-\gamma_s}+\psi_n(q_s)=s,\qquad F_s=s(\log n)^{\gamma_s}/q_s.
\end{equation}
Table~\ref{tab:scales} gives the common scale and the exponent for each family. Under the signal conditions in
Section~\ref{sec:mechanism}, the posterior places $q$ within a constant factor of $q_s$.

\begin{table}[!t]
\centering
\begingroup
\small
\setlength{\tabcolsep}{3pt}
\renewcommand{\arraystretch}{1.15}
\begin{tabular*}{\linewidth}{@{\extracolsep{\fill}}lccc@{}}
\toprule
 & Normal product prior & Horseshoe & Cauchy slab\\
\midrule
Shared parameter & Number of scale factors $L$ & Global scale $\tau$ & Slab weight $\tau$\\
$q$, larger for weaker shrinkage & $Q_L$ & $p\tau$ & $p\tau$\\
Exponent $\gamma_s$ & Between $1/2$ and 1 & $1/2$ & $1/2$\\
\bottomrule
\end{tabular*}
\par\endgroup\medskip
\caption[Common scale for the three prior families]{Common scale for the three prior families.
For the normal product prior, $\gamma_s$ is defined in Appendix~\ref{app:conditions}.}
\label{tab:scales}
\end{table}

The risk reduction factor $F_s$ is the ratio of the unpenalized solution
$s(\log n)^{\gamma_s}$ to $q_s$. Thus $q_s(\log n)^{-\gamma_s}=s/F_s$ exactly.
If a fixed positive fraction of the signals reach the threshold for signal retention,
Theorem~\ref{thm:main}(ii) gives $R_0\asymp s/F_s$ after averaging over
shrinkage and variance. Without a penalty, $F_s=1$.
A linear penalty $\psi_n(q)=c_nq$ gives $F_s=1+c_n(\log n)^{\gamma_s}$, which diverges
for every fixed $c_n=c>0$.

\subsection{The Class of Hyperpriors}\label{sec:hyperprior-conditions}

For a given prior family, the orders in our later results depend on the
hyperprior only through the penalty $\psi_n$ on weak shrinkage. The hyperprior
$\pi_n$ on the shared parameter is independent of the variance and the local variables. It may
depend on $n$ and $p$ and is chosen independently of $s$ and the data. We assume
conditions~\mbox{\eqref{eq:bins}--\eqref{eq:end}} in Appendix~\ref{app:conditions}.
Informally, the prior probability near a given $q$ is of the form
$\exp\{-\psi_n(q)\}$, up to constants in the exponent and polynomial factors in
$q$. The penalty may be identically zero. Otherwise it grows at a polynomial
rate and at most slightly faster than linearly. The prior also places enough
mass where $q$ is of order one and has at most an exponentially decreasing tail
beyond.

\emph{Examples.} For the product prior, the hyperprior
\begin{equation}\label{eq:linear}
  \pi_n(\ell)\propto\exp(-c_nQ_\ell)\,1\{1\le\ell\le L_e\}\qquad(0\le c_n\le C_0)
\end{equation}
has penalty $\psi_n(q)=c_nq$. At $c_n=0$ it is uniform over the possible values of $L$.
The horseshoe example of Section~\ref{sec:balance} and the
$\mathrm{Beta}(a,1+c_np)$ prior on the slab weight, with fixed $a>0$ and
bounded $c_n\ge0$, have the same penalty.
\Citet[\S\,5]{vanErvenSzabo2021} compared the uniform and $\mathrm{Beta}(1,p+1)$ priors numerically.
In particular, the standard
half-Cauchy prior on the horseshoe scale and the uniform prior on the slab
weight have $\psi_n=0$.

Under these conditions $q_s$ is unique and $1\le F_s=o(\log n)$ in every family.
We next compare the resulting risk at null coordinates with the loss on the support
and with the fluctuations of the variance score.
% results.tex
\section{Oracle Risk and Inference on the Error Variance}\label{sec:results}

\subsection{Main Results}\label{sec:main}

For a vector with exactly $s$ signals, the excess risk of the posterior mean
splits into two terms, $R_n-s=R_0+(R_S-s)$.
Fitting noise at null coordinates contributes $R_0\ge 0$, whereas $R_S-s$ can have either sign,
because shrinking a very weak signal to zero can cost less than the oracle's unit
risk.

To quantify the loss from excessive shrinkage, we compare each standardized
magnitude $|\theta_j|$ with the threshold $\rho_s$ for signal retention. Write $A_s=\log(p/s)$.
Define the threshold, the signed gap $u_j$ and the
nonnegative weighted loss $M_n$ by
\begin{equation}\label{eq:Mn}
  \rho_s=(2A_s)^{1/2},\qquad u_j=|\theta_j|-\rho_s,\qquad
  M_n=\sum_{j\in S}w_j\bar\Phi(u_j),
\end{equation}
where $w_j=\max\{1,\min(\theta_j^2,2A_s)\}$ and $\bar\Phi$ is the standard normal
survival function. The observation in the signal direction,
$\operatorname{sign}(\theta_j)x_j$, falls below $\rho_s$ with probability
$\bar\Phi(u_j)$. The posterior mean makes no binary decision. When a fixed
positive fraction of the signals reach $\rho_s$, however, the fitted value
changes from nearly zero to nearly $x_j$ as $|x_j|$ crosses a narrow band
around $\rho_s$ (Section~\ref{sec:signal}). This transition explains why the probability $\bar\Phi(u_j)$ enters the loss $M_n$.

A signal at or above the threshold has weight $2A_s$.
Below the threshold the weight is the squared signal size with a lower bound
of one, the oracle's risk per signal.
When every signal reaches the threshold, $M_n$ gives the leading loss due to excessive shrinkage of signals. With weaker signals we use $M_n$ to
bound the departure of $R_S$ from $s$.

The theorem addresses, in turn, the worst-case risk, the sources of excess risk,
attainment of the oracle risk along individual signal sequences and efficient inference. Write $R_n(\beta^*)$ for the risk of the posterior mean and
$R_n(\tilde\beta,\beta^*)$ for the risk of an arbitrary estimator $\tilde\beta$
under the loss in~\eqref{eq:risk}.
Recall that $\svar=n^{1/2}/\log n$.

\begin{theorem}\label{thm:main}
Consider model~\eqref{eq:model} with one of the three coefficient priors and
the independent inverse gamma prior on $v$ in Section~\ref{sec:priors}.
Let the hyperprior satisfy the assumptions of Section~\ref{sec:hyperprior-conditions},
including conditions~\mbox{\eqref{eq:bins}--\eqref{eq:end}} of Appendix~\ref{app:conditions}.
The following hold uniformly over
$1\le s\le pn^{-\eta}$ and over the true values in the ranges of
Section~\ref{sec:criteria}. Part~(i) allows $|S|\le s$. In parts~(ii)--(iv),
suppose that $|S|=s$.
\begin{enumerate}[label=\textup{(\roman*)},leftmargin=2.2em,itemsep=2pt]
\item On $\Theta_s$ the posterior mean attains the sharp minimax risk,
\[
  \sup_{\beta^*\in\Theta_s}R_n(\beta^*)\sim\inf_{\tilde\beta}\sup_{\beta^*\in\Theta_s}
  R_n(\tilde\beta,\beta^*)\sim2s\log(p/s).
\]
\item If a fixed positive fraction of the signals have $u_j\ge0$, then
$R_0\asymp s/F_s$. If $u_j\ge0$ for every $j\in S$, then
\begin{equation}\label{eq:expansion}
  R_n=s+R_0+M_n+o(s/F_s+M_n).
\end{equation}
\item For any sequence of signal strengths, $F_s\to\infty$ and $M_n=o(s)$ imply
$R_n/s\to1$. Conversely, if $\min_{j\in S}|\theta_j|\ge1+\delta_{\min}$ for
a fixed $\delta_{\min}>0$, then $R_n/s\to1$ implies both conditions.
\item If $M_n=O(s)$ and a fixed positive fraction of the signals have $u_j\ge0$,
then the signal risk satisfies \mbox{$R_S=s+O(M_n+s/\log n)$}. With efficiency defined by~\eqref{eq:efficient},
\begin{equation}\label{eq:variance}
  D_{\rm TV}\xrightarrow{\mathrm{pr}^*}0\iff\frac{s}{\svar F_s}\to0.
\end{equation}
\end{enumerate}
\end{theorem}

Part~(i) extends the sharp minimax result of \citet{GhoshChakrabarti2017Optimality}
for suitable fixed scales to adaptive shrinkage. When every signal reaches the
threshold, the leading loss $M_n$ from excessive signal shrinkage in~\eqref{eq:expansion}
is common to all hyperpriors in the class. The risk reduction factor $F_s$
determines the order of $R_0$. Since $F_s=o(\log n)$, the remainder
scale $s/\log n$ in part~(iv) is $o(s/F_s)$. It is therefore negligible
even on the scale of the risk at null coordinates.

Each signal below the threshold contributes at least $1/2$ to $M_n$.
If $M_n=o(s)$, only a vanishing fraction of signals can lie below the
threshold. Part~(iv) then gives $R_S=s+o(s)$ and allows us to express
both goals in terms of $R_0$.

\begin{corollary}\label{cor:two}
Under the model, prior and hyperprior assumptions of Theorem~\ref{thm:main}, the
following statements hold uniformly over the same ranges of sparsity and true
parameter values. Suppose $|S|=s$ and $M_n=o(s)$, and recall that $\svar=n^{1/2}/\log n$. With efficiency as in~\eqref{eq:efficient},
\begin{equation}\label{eq:two}
  R_n/s\to1\iff R_0=o(s),\qquad
  D_{\rm TV}\xrightarrow{\mathrm{pr}^*}0\iff R_0=o(\svar).
\end{equation}
Both goals hold if and only if $F_s/(1+s/\svar)\to\infty$. If $s/\svar\to 0$,
attaining the oracle risk implies efficient inference. If $s\asymp \svar$, the
two are equivalent. If $s/\svar\to\infty$, the implication is reversed.

Irrespective of the relative sizes of $s$ and $\svar$, if $M_n=o(s/F_s)$, then
$R_n-s\sim R_0$ and $R_n-s$ may replace $R_0$ in~\eqref{eq:two}, so that the total
excess risk then decides both goals.
\end{corollary}

\begin{figure}[!t]
\centering
\begingroup
  \edef\plottext{\csname descriptionphase\endcsname}%
  \BeginAccSupp{method=escape,Alt={\plottext}}%
  \includegraphics[width=\linewidth]{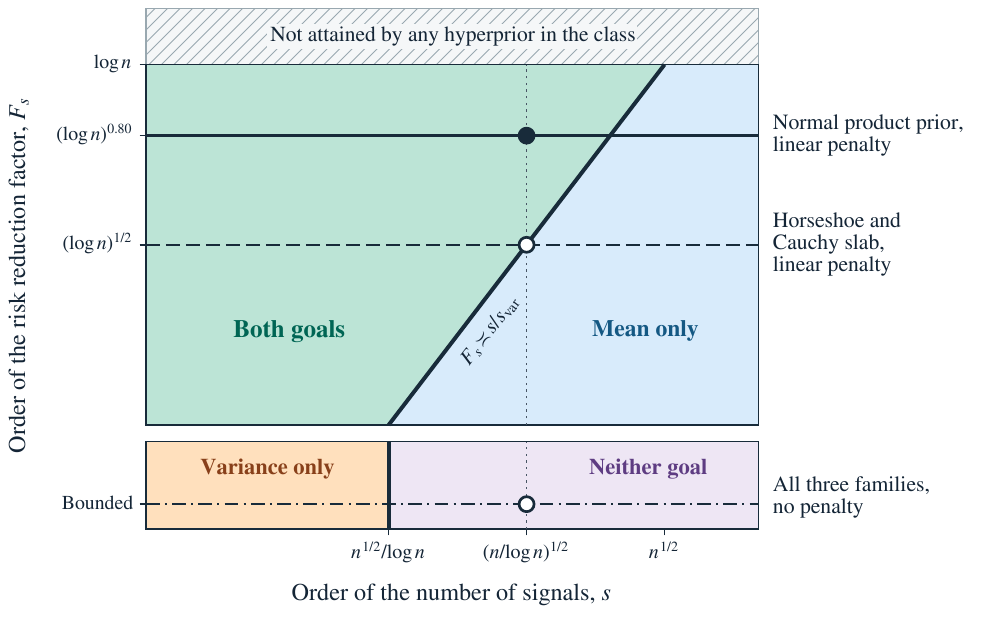}%
  \EndAccSupp{}%
\endgroup
\caption[Attaining the oracle risk and efficient inference on the error variance]{The two goals are attainment of the oracle risk by the posterior mean and efficient inference on the error variance. The regions show which goals hold when $p=n$,
$0<\eta<1/2$, $|S|=s$ and $M_n=o(s)$. Orders are placed on each axis
by their exponent of $\log n$, and the lower strip contains bounded
$F_s$. Horizontal lines show $F_s$ for a fixed positive linear penalty
and for no penalty, as in Table~\ref{tab:hyperpriors}. For the normal product prior, the exponent is
the limit of $\gamma_s$. The thick boundary, $F_s\asymp s/\svar$
with $\svar=n^{1/2}/\log n$, belongs to the region on its right.
Circles mark the comparison at $s\asymp(n/\log n)^{1/2}$ in Section~\ref{sec:mixing},
filled where both goals hold. Penalties that grow faster than linearly,
as~\eqref{eq:growth} allows, can place $F_s$ above the line of the same family.}
\label{fig:phase}
\end{figure}

The comparison between the two goals uses the orders in
Theorem~\ref{thm:main}(ii),
\[
\frac{R_0}{s}\asymp\frac{1}{F_s}, \qquad \frac{R_0}{\svar}\asymp\frac{s}{\svar F_s}.
\]
The two ratios differ by the factor $s/\svar$, which therefore decides which
goal is more demanding. Figure~\ref{fig:phase} shows the four possible outcomes for $p=n$.

\subsection{Why the Two Goals Differ}\label{sec:mechanism}

At a null coordinate, a small fitted value contributes quadratically to squared error and can affect the expected variance score to first order. Across many null coordinates, these contributions can shift the variance posterior appreciably even when their combined risk is small.

\emph{Cumulative effects of shrinkage at null coordinates.} Fix the shared parameter so that $q$ is within a
constant factor of $q_s$, and evaluate the fit at the true variance. At a null coordinate, write the fitted value as $Zh(Z)$, where
$Z$ is standard normal and $0\le h\le1$. Let $E_0$ denote expectation over
$Z$. The variance score is the derivative of the marginal loglikelihood
with respect to $r=v/v^*$ at $r=1$. The risk and the shift in the expected score relative to pure noise are, respectively,
\begin{equation}\label{eq:moments}
  E_0\{Z^2h(Z)^2\},\qquad -\tfrac12E_0[Z^2h(Z)\{1-h(Z)\}].
\end{equation}
\Needspace{5\baselineskip}
Most of the risk comes from rare observations near the level at which
$h$ approaches one, a level of order $(\log n)^{1/2}$. For more moderate
observations, $h$ is small, so their contribution to the risk is quadratic in
$h$, but their contribution to the shift in the expected score is negative and of first order
in $h$. After integration, the magnitude of this shift exceeds the risk by a factor of order $\log n$.

To compare the two effects after averaging over shrinkage, we need to
locate the posterior mass of $q$. The balance equation does this for all
three families.

Let $\Pi$ denote the posterior. For a function $f$ of the shared
parameter, write $f=f_0+O_{\Pi,*}(1)$ if, for every $\epsilon>0$, a band of
fixed width centred at $f_0$ has expected posterior mass at least $1-\epsilon$
for all sufficiently large $n$. Under the assumptions of Theorem~\ref{thm:main}(iv),
\begin{equation}\label{eq:location}
  \log q=\log q_s+O_{\Pi,*}(1).
\end{equation}
Thus the posterior places $q$ within a constant factor of $q_s$, and the
hyperprior affects this location only through $q_s$. The same bound holds
if a fixed positive fraction of the signals satisfy
$|\theta_j|\ge(1+\epsilon)\rho_s$ for a fixed $\epsilon>0$.
For the product prior, Appendix~\ref{app:conditions} restates~\eqref{eq:location}
in terms of the number of scale factors. Related results locate the horseshoe scale
\citep{VanderPasEtAl2017Uncertainty} and empirical Bayes estimates of the slab weight
\citep{CastilloSzabo2020,AbrahamCastilloRoquain2022}.

\emph{Dependence induced by the shared shrinkage parameter.} Following
\citet{VanderPasEtAl2014Horseshoe,VanderPasEtAl2016Conditions}, we analyse the risk separately at zero
and nonzero coefficients. Because the posterior averages over a shared shrinkage parameter, a large
observation at a zero coefficient can increase its own error and weaken
shrinkage at other coordinates. The risk involves the square of the posterior average of the fit, so by Jensen's
inequality averaging the squared fit at fixed shrinkage gives only an upper bound. For the lower bound we condition on the observation
and show that the posterior still concentrates near the location
in~\eqref{eq:location}.

The shift in the expected score persists when we average over the shared parameter. Under Theorem~\ref{thm:main}(iv), consider a
band on which $|\log(q/q_s)|$ is at most a fixed constant. Write $\ell_q(r)$ for the loglikelihood
at fixed $q$ after integrating out the coefficients. Uniformly on this band,
\[
\ell_q'(1)=(n/2)^{1/2}Z_{\rm or}-B_q+o_{\mathrm p}(n^{1/2})+O_{\mathrm p}(s),\qquad B_q\asymp R_0\log n,
\]
where $-B_q$ is the total shift in the expected score at null coordinates. After this mean is subtracted, the change in the score at null coordinates is negligible on the scale of the pure-noise fluctuations. Since
$F_s=o(\log n)$, the signal contribution is negligible relative to $B_q$. The curvature is
$-n/2+o_{\mathrm p}(n)$ uniformly for $|r-1|\le (\log n)^{-6}$. Dividing $B_q$ by the magnitude of the curvature gives a downward displacement of order $B_q/n$ in $r$, hence of order
$B_q/n^{1/2}\asymp R_0/\svar$ on the scale of~\eqref{eq:efficient}.

If $R_0\log n=o(n^{1/2})$, the oracle normal approximation holds uniformly on each such band. The total
variation distance of the mixture from the oracle law is bounded by the posterior average of the
conditional distances. By~\eqref{eq:location}, the mass outside the band can be made arbitrarily small by widening
the band.

Conversely, suppose $n^{-1/2}R_0\log n$ stays away from zero along a
subsequence. We use an inner band to secure a positive gap in distribution
functions and a wider band to control how much the remaining mass can offset
it. At $Z_{\rm or}$ the oracle distribution function equals $1/2$. With
probability bounded away from zero, the conditional distribution functions
of the statistic in~\eqref{eq:efficient} exceed $1/2$ there by a fixed amount
throughout the inner band, which has substantial posterior mass. On the wider
band the displacements have the same sign, giving a uniform lower bound of
$1/2-o_{\mathrm p}(1)$. We can make the mass outside the wider band too small to
cancel the gap. This proves necessity in~\eqref{eq:variance} (Appendix~\ref{sm:variance}, equations~\eqref{s1:shiftorder}--\eqref{s1:normal}).

\subsection{Hyperprior Choice and Mixing}\label{sec:mixing}

\begin{table}[!t]
\centering
\begingroup
\small
\setlength{\tabcolsep}{3pt}
\renewcommand{\arraystretch}{1.08}
\begin{tabular*}{\linewidth}{@{\extracolsep{\fill}}lccc@{}}
\toprule
Hyperprior & Penalty $\psi_n(q)$ & Risk reduction factor $F_s$ & Oracle risk attained\\
\midrule
\multicolumn{4}{@{}l@{}}{\emph{Normal product priors, common number of scale factors $L$}}\\
\quad Uniform on $1\le L\le L_e$ & $0$ & $1$ & No\\
\quad Linear penalty~\eqref{eq:linear} & $c_nq$ & $1+c_n(\log n)^{\gamma_s}$ & $c_n(\log n)^{\gamma_s}\to\infty$\\
\addlinespace[5pt]
\multicolumn{4}{@{}l@{}}{\emph{Horseshoe, global scale $\tau$}}\\
\quad Half-Cauchy & $0$ & $1$ & No\\
\quad Half-Cauchy, penalized & $c_nq$ & $1+c_n(\log n)^{1/2}$ & $c_n(\log n)^{1/2}\to\infty$\\
\addlinespace[5pt]
\multicolumn{4}{@{}l@{}}{\emph{Cauchy slab, mixing weight $\tau$}}\\
\quad Uniform & $0$ & $1$ & No\\
\quad $\mathrm{Beta}(a,1+c_np)$ & $c_nq$ & $1+c_n(\log n)^{1/2}$ & $c_n(\log n)^{1/2}\to\infty$\\
\addlinespace[5pt]
\multicolumn{4}{@{}l@{}}{\emph{Normal product priors, mixtures of~\eqref{eq:linear} over $c$}}\\
\quad $c\sim\mathrm{Beta}(a,1)$, $0<a<1$ & $0$ & $1$ & No\\
\quad $c$ on $[c_-,c_+]\subset(0,\infty)$ & $\asymp q$ & $\asymp (\log n)^{\gamma_s}$ & Yes\\
\bottomrule
\end{tabular*}
\par\endgroup\medskip
\caption[Risk reduction factors and conditions for attaining the oracle risk]{Risk reduction factors and conditions for attaining the oracle risk.
Assume $|S|=s$ and $M_n=o(s)$.
Here $\svar=n^{1/2}/\log n$, $0\le c_n\le C_0$ and $a>0$ is fixed.
For the normal product prior, $1/2<\gamma_s<1$ (see Appendix~\ref{app:conditions}), and for the horseshoe and Cauchy slab $\gamma_s=1/2$.
For $F_s$ as in~\eqref{eq:balance}, the order of $R_0/s$ is $1/F_s$.
The posterior mean attains the oracle risk if and only if $F_s\to\infty$, and inference on the error variance is
efficient if and only if $s=o(\svar F_s)$.
The penalized horseshoe density is proportional to the half-Cauchy density times $\exp(-c_np\tau)$.
The last two rows average the normalized prior probabilities for $L$ in~\eqref{eq:linear} over $c$.}
\label{tab:hyperpriors}
\end{table}

Throughout this subsection, except in the final paragraph
on worst-case risk, we assume that $|S|=s$ and $M_n=o(s)$.
To decide whether a penalty allows the posterior mean to attain the oracle risk, we can test its size at the
unpenalized solution $s(\log n)^{\gamma_s}$ without first solving for $q_s$.
At this solution a penalty of order $s$ can change the constant while leaving
$R_0$ of order $s$. Indeed, $s(\log n)^{\gamma_s}=F_sq_s$ and $\psi_n(q_s)/s=1-1/F_s$ by
\eqref{eq:balance}. Applying the growth condition~\eqref{eq:growth} with $t=F_s$ shows that
$\psi_n\{s(\log n)^{\gamma_s}\}/s$ diverges when $F_s$ diverges and stays bounded
along any subsequence on which $F_s$ is bounded.

Corollary~\ref{cor:two} gives the two criteria
\begin{equation}\label{eq:criteria}
  R_n/s\to1\Longleftrightarrow\frac{\psi_n\{s(\log n)^{\gamma_s}\}}{s}\to\infty,\quad
  (R_n/s,D_{\rm TV})\xrightarrow{\mathrm{pr}^*}(1,0)
  \Longleftrightarrow\frac{F_s}{1+s/\svar}\to\infty.
\end{equation}

Table~\ref{tab:hyperpriors} compares the three families. In each, $R_0/q_s\asymp (\log n)^{-\gamma_s}$, with exponent $1/2$ for
the horseshoe and the slab and a larger exponent for the product prior.

By~\eqref{eq:location}, the penalty lowers the posterior location of $q$ from order $s(\log n)^{\gamma_s}$ by the factor
$F_s$. For the normal product prior, the number of scale factors is of order $\log n$. The penalty increases the posterior centre of $L$ by only $O(\log\log n)$
(see~\eqref{eq:depth} in Appendix~\ref{app:conditions}), yet reduces $R_0$
from order $s$ to order $s/F_s$.

For the horseshoe with known variance,
\citet[Corollary~1]{GhoshChakrabarti2017Optimality} obtained sharp minimaxity
at two prescribed scales, $s/p$ and $(s/p)\{\log(p/s)\}^{1/2}$, as $s\to\infty$.
Since~\mbox{$A_s\asymp \log n$}, the location bound~\eqref{eq:location} recovers
both orders for $q_s/p$ as the hyperprior varies. A~fixed~positive linear
penalty gives the smaller order and $R_0\asymp s/(\log n)^{1/2}$, whereas the standard
half-Cauchy hyperprior gives the larger order and $R_0\asymp s$.

Take $p=n$, $0<\eta<1/2$ and $s\asymp(n/\log n)^{1/2}$. A fixed linear penalty
coefficient $c_n=c>0$ gives $F_s\to\infty$, so the posterior mean attains the oracle risk in all three families.
For efficient inference we need $F_s$ to grow faster than
$s/\svar\asymp (\log n)^{1/2}$. For the product prior, $A_s/\log n\to1/2$, so $\gamma_s$
tends to a limit of about $0.80$ (see Appendix~\ref{app:conditions}). Thus
$F_s/(\log n)^{1/2}=(\log n)^{-1/2}+c(\log n)^{\gamma_s-1/2}$ tends to infinity for the normal product prior and to $c$ for the horseshoe and the slab.
With this penalty, only normal product priors attain both goals at this sparsity.

Both one-way implications in Corollary~\ref{cor:two} can be strict. At the
same sparsity, reducing the coefficient for the normal product prior to $c_n=(\log n)^{-1/2}$ leads to inefficient inference, although the posterior mean still attains the oracle risk.
Conversely, when $s=o(\svar)$, every hyperprior in the class gives
efficient inference, and the uniform priors in
Table~\ref{tab:hyperpriors} fail to attain the oracle risk.

\emph{Mixing over penalties.} For the product prior, \mbox{$F_s=1+c(\log n)^{\gamma_s}\to\infty$} for each fixed $c>0$, but not uniformly as $c$ approaches zero. To see why this matters,
draw $c$ from a probability law $G_{\rm mix}$ on $(0,\infty)$ and then draw
the number $\ell$ of scale factors from~\eqref{eq:linear} with $c_n=c$.
With~$Z(c)$ denoting
the normalizing constant at each $c$, the resulting hyperprior is
\begin{equation}\label{eq:mixture}
  \pi_n(\ell)=\int\frac{\exp(-cQ_\ell)}{Z(c)}\,\mathrm{d}G_{\rm mix}(c),\qquad
  Z(c)=\sum_{j=1}^{L_e}\exp(-cQ_j).
\end{equation}
Equation~\eqref{eq:mixture} averages the normalized prior probabilities for the number of scale factors over the mixing law.
We compute the posterior mean and its risk under the resulting hyperprior.
The risk need not equal the average of the risks at fixed $c$.

For large $q=Q_\ell$, the factor $\exp(-cq)$ stays close to one when
$c\ll1/q$. The mass near zero thus determines the penalty on weak shrinkage.
For $G_{\rm mix}=\operatorname{Beta}(a,1)$ with $0<a<1$, the probability
that $c<1/q$ is $q^{-a}$ for $q\geq1$.
On the bins of Appendix~\ref{app:conditions},
\begin{equation}\label{eq:mixorder}
  \pi_n(\ell)\asymp\frac{Q_\ell^{-a}}{1+\log_+Q_\ell},\qquad \log_+q=\max(0,\log q).
\end{equation}
The logarithmic factor arises from the normalizing constant, which satisfies
$Z(c)\asymp 1+\min\{\log n,\log(1/c)\}$ for $0<c\leq1$.
For any exponent $\omega$ with $a<\omega<1$, the polynomial-factor condition~\eqref{eq:tilt} absorbs this
factor. Thus~\eqref{eq:mixorder} satisfies the penalty condition~\eqref{eq:bins} with $\psi_n=0$.
Under the beta mixture, the risk at null coordinates is again of order $s$, so the posterior mean fails to attain the oracle risk.

A mixing distribution supported on $[c_-,c_+]\subset(0,\infty)$ retains a linear penalty, so $R_n/s\to1$. Keeping $c$ bounded
away from zero in this way is sufficient but not necessary. For example,
on the same interval $(0,1)$ as the beta law, a density proportional to
$\exp\{-\exp(c^{-3})\}$ gives $\psi_n(q)=q/\log^{1/3}(e+q)$ and $R_n/s\to1$ throughout our sparsity range.

\Needspace{5\baselineskip}
\emph{A penalty outside the class.} For the product prior, a stronger penalty can raise
the leading worst-case risk over $\Theta_s$, where $|S|\le s$ and signals
can be arbitrarily weak
(cf.~\citet{BhattacharyaEtAl2016Suboptimality} on suboptimal posterior concentration).
The prior \mbox{$\pi_n(L)\propto\exp(-Q_L^{\nu})$} on
$1\le L\le L_e$ with a fixed $\nu>1$ violates the growth condition~\eqref{eq:growth}. Its
worst-case risk is asymptotic to $2s\log(p/s^{1/\nu})$, which exceeds the minimax risk by a
constant factor when $s$ grows as a positive power of $n$ (Appendix~\ref{sm:hyperprior}, equation~\eqref{s2:power}).

\subsection{Attaining Both Goals}\label{sec:attain}

Under the assumptions of Corollary~\ref{cor:two}, a fixed positive linear
penalty attains both goals for $s=o\{\svar(\log n)^{\gamma_s}\}$. The growth
condition~\eqref{eq:growth} limits how far other hyperpriors in the class
can extend this range.

\begin{proposition}\label{prop:attain}
Fix the prior family and the exponent $\chi$ in the growth condition~\eqref{eq:growth}, and
suppose that $|S|=s$ and $M_n=o(s)$. Some hyperprior in the class attains both
goals if~and~only~if
\begin{equation}\label{eq:both}
  s=o\{\svar(\log n)^{\gamma_s}\log^{\chi}(e+s)\}.
\end{equation}
If the sparsity range of Section~\ref{sec:criteria} includes $s\asymp n^{1/2}$, then
no hyperprior in the class yields efficient inference on the error variance at that sparsity.
\end{proposition}

By the growth condition~\eqref{eq:growth} and the balance equation~\eqref{eq:balance},
$F_s\lesssim (\log n)^{\gamma_s}\log^\chi(e+s)$. Setting
$\psi_n(q)=q\log^\chi(e+q)$ attains this order, so~\eqref{eq:criteria} gives the equivalence
(Appendix~\ref{sm:hyperprior}).
The restriction on $\chi$ in~\eqref{eq:growth} keeps the scale
in~\eqref{eq:both} of smaller order than $n^{1/2}$ in every family.
Suppose the sparsity range in Section~\ref{sec:criteria} includes
$s\asymp n^{1/2}$. At this sparsity $s/\svar\to\infty$, so efficient
inference would imply attainment of the oracle risk by Corollary~\ref{cor:two}.
The same hyperprior would then attain both goals, which~\eqref{eq:both}
rules out.

For Gaussian noise, point estimators of the variance can still attain the
rate $n^{-1/2}$ there \citep{CommingesEtAl2021Adaptive}. Efficient posterior
inference also requires the correct random centre and spread.

\begin{proposition}\label{prop:residual}
Suppose that $p=o(n)$, $|S|=s$, $M_n=o(s)$ and $s\asymp \svar$, that this regime
lies in the sparsity range of Section~\ref{sec:criteria}, and that $F_s$ remains
bounded. For $\hat v_\perp=\|(I_n-XX^{\T}/n)Y\|^2/(n-p)$ we have
\[
  (n/2)^{1/2}(\hat v_\perp/v^*-1)=Z_{\rm or}+o_{\mathrm p}(1),
\]
whereas the variance posterior does not satisfy~\eqref{eq:efficient}.
\end{proposition}

The joint fit can therefore lose efficiency
even when the residual directions alone suffice for efficient estimation
(Appendix~\ref{sm:variance}).

\subsection{Signal Strength and Attainment of the Oracle Risk}\label{sec:signal}

For the posterior mean to attain the oracle risk uniformly, the weakest
signal must exceed $\rho_s$ by about $(2\log A_s)^{1/2}$. To show this,
we take $|S|=s$ and allow $M_n$ to be large.
For a signal at the shrinkage threshold, the observation in the signal direction falls below the threshold with probability $1/2$. Shrinking such a signal nearly to zero incurs a squared error of about $2A_s$. Suppose a fixed
positive fraction of signals reach $\rho_s$. For each $j$ with $u_j\ge0$,
the risk $R_j=E^*\{(\hat\theta_j-\theta_j)^2\}$ at that coordinate satisfies
\begin{equation}\label{eq:Rj}
  R_j=1+2A_s\bar\Phi(u_j)\{1+o(1)\}+O(1/\log n)
\end{equation}
(Appendix~\ref{sm:risk}). By symmetry, consider a positive signal at or
above the threshold. The fit changes from nearly zero to nearly the
observed value in a narrow band around the threshold. For gaps in the
transition region, the probability of this band is negligible relative
to the probability that the observation falls below the threshold. For larger gaps the proof controls the absolute
error. This explains why the leading loss from excessive shrinkage of signals
in~\eqref{eq:expansion} is common to all the hyperpriors even though the
risk at null coordinates can differ in order.
When all signals reach the threshold, summing
\eqref{eq:Rj} shows that the posterior mean can attain the oracle risk only if the average probability that an observation falls below the threshold in the signal direction is $o(1/A_s)$.

\citet{Ndaoud2019Interplay} studied the corresponding minimax transition.
\citet{AbrahamEtAl2024Sharp} derived the testing boundary for the sum of the
false discovery and false negative rates
(see also \citet{PaulEtAl2026Testing} for one-group priors). Each false negative contributes equally to the false negative rate. Near the shrinkage threshold, shrinking a signal nearly to zero incurs a squared error of about $2A_s$.

For a lower bound $m\ge0$ on the signals, let $\Theta_s(m)$ be the set of vectors in
$\Theta_s$ with exactly $s$ nonzero coefficients and $\min_{j\in S}|\theta_j|\ge m$. For any
deterministic $m=m_n$ for which this~set~is~nonempty,
\begin{equation}\label{eq:uniform}
  \sup_{\beta^*\in\Theta_s(m)}\Bigl|\frac{R_n(\beta^*)}{s}-1\Bigr|\to0
  \iff \bigl\{F_s\to\infty,\ A_s\bar\Phi(m-\rho_s)\to0\bigr\}.
\end{equation}
The first condition controls the risk at null coordinates. The second ensures that eventually
$m>\rho_s$ and \mbox{$M_n/s\le2A_s\bar\Phi(m-\rho_s)\to0$} uniformly, so
\eqref{eq:expansion} gives sufficiency.

For necessity, take all standardized magnitudes equal to $\max(m,\rho_s)$.
Then~\eqref{eq:expansion} applies even when $m<\rho_s$. With $d_n=(m-\rho_s)_+$,
the loss per signal is $2A_s\bar\Phi(d_n)$. For this to vanish, $d_n$ must
diverge. By Mills' ratio the second condition in~\eqref{eq:uniform} is equivalent to
\[
  d_n^2-2\log A_s+\log\log A_s\to+\infty.
\]
When $F_s\to\infty$, it therefore suffices that
\[
  \min_{j\in S}|\beta^*_j|\ge\sigma^*n^{-1/2}\bigl[\{2\log(p/s)\}^{1/2}+\{2\log\log(p/s)\}^{1/2}\bigr],
\]
and the right side tends to zero.

For an individual vector, the posterior mean can attain the oracle risk even with a few weak signals. Suppose the remaining signals exceed $\rho_s$ by a fixed relative
margin. Then $M_n=o(s)$ if there are $o(s)$ exceptions of bounded
standardized magnitude or $o(s/A_s)$ exceptions of arbitrary magnitude.

The lower bound in Theorem~\ref{thm:main}(iii) matters only for necessity. For a signal of
standardized magnitude one, setting the estimate to zero incurs the oracle's
unit risk. Take half the signals to have standardized magnitude one and the
other half magnitude $2\rho_s$. If $F_s\to\infty$, then $R_n/s\to1$ even
though $M_n/s\to1/2$.

\emph{The transition for signals of equal strength.} We now consider a window in which
$M_n=o(s)$ fails and Corollary~\ref{cor:two} no longer applies. Suppose
$F_s\to\infty$ and all signals have the same gap $u_j=d_n\ge0$.
For any fixed real $x$,
\begin{equation}\label{eq:window}
  d_n^2=2\log A_s-\log\log A_s+x+o(1)\ \Longrightarrow\ R_n/s\to1+e^{-x/2}/\pi^{1/2}.
\end{equation}
The term $-\log\log A_s$ compensates for the factor $1/d_n$ in the normal
tail.
In~\eqref{eq:window} all signals reach the threshold and $M_n/s$ tends to a
positive constant, as in the preceding example with unit signals, but the limiting
risk ratio now exceeds one. The difference arises from the loss incurred by shrinking a signal to zero. For a unit signal this loss equals the oracle risk at that coordinate. Near the shrinkage threshold it is about $2A_s$.

Theorem~\ref{thm:main}(iv) still applies, so inference is efficient if and only if $s=o(\svar F_s)$.
Here, efficient inference need not imply $R_n/s\to1$, even when $s/\svar\to\infty$. This does not contradict
Corollary~\ref{cor:two}, which assumes $M_n=o(s)$.

For larger gaps, $M_n=o(s/F_s)$ ensures that the excess risk is asymptotically
equivalent to the risk at null coordinates. Under the weaker condition $M_n=o(s)$,
excessive shrinkage of signals can still dominate the excess risk, which can then
overstate the error relevant to inference on the error variance. For proofs of~\eqref{eq:uniform}
and~\eqref{eq:window} and a comparison of the two losses, see Appendix~\ref{sm:signals}.
% numerical.tex
\section{Numerical Illustration}\label{sec:numerical}

We compare the risk ratio $R_n/s$ and the total variation distance
$D_{\rm TV}$ in~\eqref{eq:efficient}. We set $p=n$, so there are no residual directions outside the column space of $X$,
and the oracle estimates the variance from the null coordinates alone. Take $v^*=1$ and set the first $s$ standardized
means to $k\rho_s$, with $k=3$ in the main study and $k=2$ in a sensitivity
analysis. Both gaps $(k-1)\rho_s$ grow faster than the gap in~\eqref{eq:window}, so the loss from excessive shrinkage of signals is asymptotically negligible. At the smaller sample sizes with $k=2$,
however, the loss on the signals still differs between priors (Appendix~\ref{sm:product}).

We use $n=1,2,5,10,20,50,100,200,500,1000$ in thousands. For the
Cauchy slab we take
\[
  s=2,\qquad s\simeq\svar,\qquad s\simeq\Bigl(\frac{n}{\log n}\Bigr)^{1/2},
\]
rounding to the nearest integer.
The three sequences represent the three cases of Corollary~\ref{cor:two}, namely
$s/\svar\to 0$, $s\asymp \svar$ and $s/\svar\to\infty$.

The latter two choices give $s=72$ and $s=269$
at~$n=10^6$. For the normal product prior, we use the middle sequence.
For a given linear penalty coefficient the horseshoe and the Cauchy slab
have the same risk reduction factor (Table~\ref{tab:hyperpriors}), so we report
only the slab.
We give $v$ an inverse gamma prior with shape $2$ and scale $1$
and integrate over both the shared parameter and the variance. Each setting
uses $2000$ independent replications. Within a replication we use the same
noise for all priors and both signal strengths. We compute the total variation
distance separately for each sample and use paired Monte Carlo standard errors
for differences. Appendices~\ref{sm:design} and~\ref{sm:accuracy}
describe posterior integration and the numerical checks.

\begin{figure}[!t]
\centering
\begingroup
  \edef\plottext{\csname descriptionslab\endcsname}%
  \BeginAccSupp{method=escape,Alt={\plottext}}%
  \includegraphics[width=.94\linewidth]{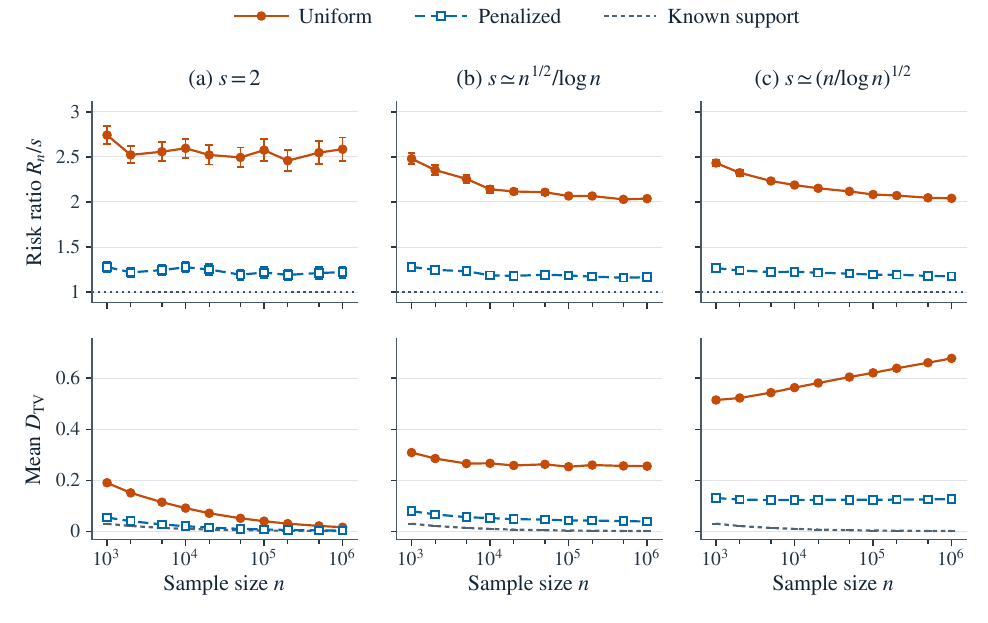}%
  \EndAccSupp{}%
\endgroup
\caption[Risk and total variation distance for the Cauchy slab]{\slabcaption{3}}
\label{fig:tv}
\end{figure}

\begin{table}[!t]
\centering
\begingroup
\small
\setlength{\tabcolsep}{3pt}
\renewcommand{\arraystretch}{1.15}
\begin{tabular*}{\linewidth}{@{\extracolsep{\fill}}rrrrrr@{}}
\toprule
$s$ & $R_n/s$ & $R_0/s$ & $R_0/\svar$ & Mean $D_{\rm TV}$ & Coverage of $95\%$ credible interval (\%)\\
\midrule
$2$   & $2.586$ & $1.531$ & $0.04$ & $0.016$ & $95.00$\\
$72$  & $2.037$ & $0.987$ & $0.98$ & $0.255$ & $90.65$\\
$269$ & $2.040$ & $0.985$ & $3.66$ & $0.677$ & $48.35$\\
\bottomrule
\end{tabular*}
\par\endgroup\medskip
\caption[Risk and inference on the error variance under the unpenalized prior on the Cauchy slab weight]{Unpenalized prior on the Cauchy slab weight at $p=n=10^6$, $v^*=1$ and $k=3$.
Estimates use $2000$ replications.
Here $\svar=n^{1/2}/\log n$ and $D_{\rm TV}$ is the distance in~\eqref{eq:efficient}. The interval for $v$ is equal-tailed.}
\label{tab:slab-comparison}
\end{table}

Figure~\ref{fig:tv} compares the unpenalized prior, uniform on the slab weight
$\tau$, with the penalized prior, $\mathrm{Beta}(1,1+p)$. For reference,
the grey curves use only observations at null coordinates to estimate the variance.

At $n=10^6$ the estimated risk ratio under the unpenalized prior barely changes
between Figure~\ref{fig:tv}(b) and Figure~\ref{fig:tv}(c), yet inference on the error variance
deteriorates. Table~\ref{tab:slab-comparison} shows how the estimated risk at null coordinates stays nearly constant relative to $s$ but grows relative to $\svar$, so
the mean distance from the oracle law rises and coverage falls.

For $s=2$, Corollary~\ref{cor:two} and Table~\ref{tab:hyperpriors} imply
efficient inference under the unpenalized prior. In
Figure~\ref{fig:tv}(a), the mean distance fell from $0.190$ at $n=10^3$ to
$0.016$ at $n=10^6$, where the estimated risk ratio was still $2.586$.

\begin{figure}[!t]
\centering
\begingroup
  \edef\plottext{\csname descriptionproducts\endcsname}%
  \BeginAccSupp{method=escape,Alt={\plottext}}%
  \includegraphics[width=\linewidth]{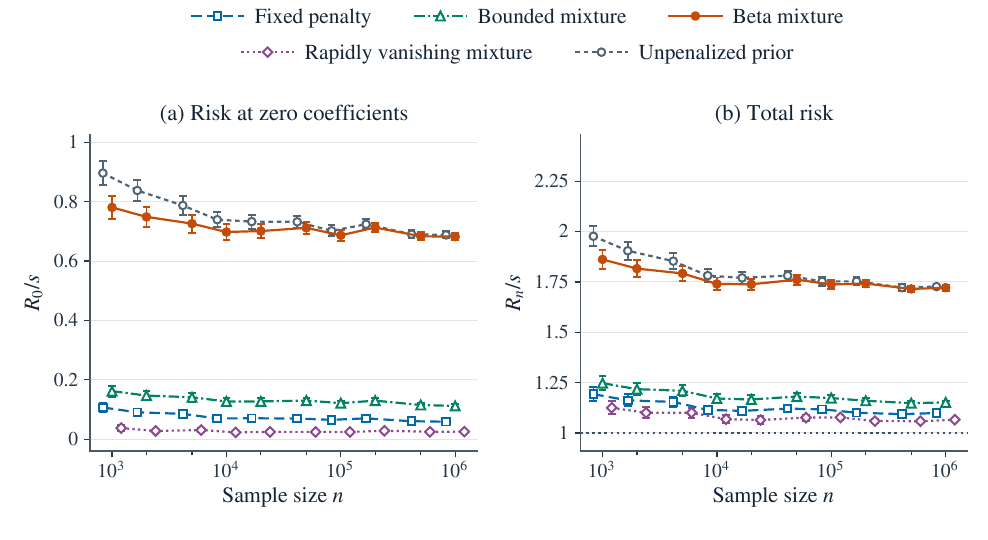}%
  \EndAccSupp{}%
\endgroup
\caption[Risk at null coordinates and total risk for the normal product prior]{\productcaption{3}}
\label{fig:mix}
\end{figure}

Under the penalized prior in Figure~\ref{fig:tv}(c), $F_s=1+(\log n)^{1/2}\to\infty$ and
$R_n/s\to1$. Convergence is slow, because $R_0/s$ is of order $(\log n)^{-1/2}$, and the
estimated ratio remains visibly above one at the largest sample size. Since $s/(\svar F_s)\to 1$, \eqref{eq:variance} rules out efficient inference asymptotically, although the displacement at $n=10^6$ is modest.
In Figure~\ref{fig:tv}(b) the two
goals are equivalent.

The posterior can have the right spread and a displaced centre. For the
penalized prior at $n=10^6$, $s=269$ and $k=3$, the posterior
of $(n/2)^{1/2}(r-1)$ had an average standard deviation of $1.001$. Its mean
lay on average $0.316$ below $Z_{\rm or}$, and the $95\%$ interval for $v$
covered the truth in $93.85\%$ of samples. Fitting noise biases variance
estimates downwards, as in \citet{FanEtAl2012Variance}. Figure~\ref{fig:oracle-supp-slab}
gives the comparison for $k=2$.

For the normal product prior, we compare risks at $s\sim \svar$, where the two goals
in~\eqref{eq:two} are equivalent (Figure~\ref{fig:mix}). The unpenalized prior
is uniform over the number of scale factors. In~\eqref{eq:mixture} we use the fixed penalty
($c=1/3$), the bounded mixture ($c$ uniform on $(1/6,1/2)$), the beta mixture ($c\sim\mathrm{Beta}(1/2,1)$) and the rapidly vanishing
mixture (density proportional to $\exp\{-\exp(c^{-3})\}$ on $(0,1)$).

As Table~\ref{tab:hyperpriors} predicts, both the beta mixture
and the unpenalized prior leave $R_0$ of order $s$. For the other three priors, the theory gives $R_0/s\to 0$, because the fixed
penalty and the bounded mixture give linear penalties and the rapidly vanishing
mixture gives only the slightly smaller penalty $q/\log^{1/3}(e+q)$. Over the
sample sizes in Figure~\ref{fig:mix}(a), the estimates for these priors were much
lower than for the other two but declined only slowly overall.

\Needspace{5\baselineskip}
The bounded mixture and the beta mixture have the same mean
penalty coefficient $1/3$. At $n=10^6$ and $k=3$,
the estimated total risk ratio under the beta mixture exceeds
that under the bounded mixture by $0.569$ (paired standard error $0.004$). The null coordinates contribute $+0.570$ and the signals $-0.001$. Almost the entire difference
comes from null coordinates, as predicted by Section~\ref{sec:mixing}.

The beta mixture and the rapidly vanishing mixture have the
same support $(0,1)$. At $n=10^3$ and $s=5$, the estimated difference in $R_n/s$
(beta mixture minus the rapidly vanishing mixture) was $+0.737$ for $k=3$
(paired standard error $0.017$). For $k=2$ the ordering reversed, but only at this sample size (Figure~\ref{fig:oracle-supp-product}(b) and Table~\ref{tab:s3:loss}). For this setting the beta mixture increased $R_0/s$ by 0.723 and decreased $R_S/s$ by 0.853, so its estimated $R_n/s$ was lower by 0.130 (paired standard
error 0.039).
% discussion.tex
\Needspace{19\baselineskip}
\section{Discussion}\label{sec:discussion}

Even when the posterior mean attains the oracle risk, fitting noise at null
coordinates can shift the variance posterior downwards. Under~\eqref{eq:model},
the risk $R_0$ of fitting this noise equals the prediction risk in directions
orthogonal to the span of the active predictors. With correlated predictors,
inactive predictors may also contribute to the fitted mean within that span.
A natural open problem is to characterize the designs for which the risk in
the orthogonal complement alone determines whether the shift is negligible
on the $n^{-1/2}$ scale.

\Needspace{4\baselineskip}
\section*{Acknowledgement}
\noindent
The author was supported in part by JSPS KAKENHI Grant Number JP26K21188
and the RIKEN Incentive Research Project.
The author used ChatGPT (OpenAI) to check and revise proofs, edit the
manuscript and generate code.

% guide.tex
\clearpage
\section*{Guide to the Appendices}
\begingroup
\small
\setlength{\tabcolsep}{3pt}
\renewcommand{\arraystretch}{1.19}
\newcommand{\entry}[3]{\hyperref[#1]{#2} & #3 & \ref{#1} & \pageref{#1}\\}
\noindent\begin{tabular*}{\linewidth}{@{\extracolsep{\fill}}llcr@{}}
\toprule
Topic & Related result or display & Section & Page\\
\midrule
\entry{app:conditions}{Product scale and hyperpriors}{\eqref{eq:bins}--\eqref{eq:depth}}
\addlinespace[4pt]
\entry{sm:moments}{One-coordinate moments}{Appendix~\ref{app:conditions} and \eqref{eq:moments}}
\entry{sm:location}{Posterior concentration}{\eqref{eq:balance}, \eqref{eq:location} and \eqref{eq:depth}}
\entry{sm:risk}{Minimax and oracle risks}{Theorem~\ref{thm:main}(i)--(iii), \eqref{eq:Rj}}
\entry{sm:variance}{Variance score and posterior limit}{Theorem~\ref{thm:main}(iv), Corollary~\ref{cor:two}}
\hyperref[prf:residual]{Residual directions} & Proposition~\ref{prop:residual} &
\ref{sm:variance} & \pageref{prf:residual}\\
\addlinespace[4pt]
\entry{sm:hyperprior}{Hyperprior choice and mixing}{Table~\ref{tab:hyperpriors}, \eqref{eq:criteria}--\eqref{eq:mixorder}}
\hyperref[prf:attain]{Attaining both goals} & Proposition~\ref{prop:attain}, \eqref{eq:both} &
\ref{sm:hyperprior} & \pageref{prf:attain}\\
\entry{sm:signals}{Signal strength and limiting risk}{\eqref{eq:uniform} and \eqref{eq:window}}
\entry{sm:fixed}{Fixed number of scale factors}{Appendix~\ref{app:conditions}}
\addlinespace[4pt]
\entry{sm:design}{Design and posterior integration}{\eqref{s3:joint}, Figures~\ref{fig:tv} and~\ref{fig:mix}}
\entry{sm:accuracy}{Risk, coverage and numerical checks}{\eqref{s3:tv} and Table~\ref{tab:slab-comparison}}
\entry{sm:slab}{Cauchy slab with weaker signals}{Figure~\ref{fig:oracle-supp-slab} and Table~\ref{tab:coverage}}
\entry{sm:product}{Normal product priors, weaker signals}{Figure~\ref{fig:oracle-supp-product} and Table~\ref{tab:s3:loss}}
\bottomrule
\end{tabular*}
\endgroup

\bigskip
If a fixed positive fraction of the
signals reach the threshold for signal retention, Theorem~\ref{thm:main}(ii) gives
\(R_0\asymp s/F_s\) for the risk at zero coefficients. At a fixed value of the shared parameter
near its posterior centre, these same coordinates lower the expected
variance score by an amount of order \(R_0\log n\). The comparison
in~\eqref{s1:moments} explains the extra factor of \(\log n\).
The proof in Appendix~\ref{sm:variance} shows why the shift in the expected score persists after
averaging over the shared parameter.

When \(|S|=s\) and \(M_n=o(s)\), the two comparisons in Corollary~\ref{cor:two} reduce to
\[
 \frac{R_0}{s}\asymp\frac{1}{F_s},\qquad
 \frac{R_0}{\svar}\asymp\frac{s}{\svar F_s},
 \qquad \svar=\frac{n^{1/2}}{\log n}.
\]
The posterior mean attains the oracle risk if and only if the first ratio tends to zero. Inference on the error variance is efficient if and only if the second ratio tends to zero.
The two conditions coincide when \(s\asymp \svar\).

\appendix
% hyperprior-conditions.tex
\section{Normal Product Priors and Hyperprior Conditions}\label{app:conditions}

\emph{The scale for the normal product prior.} For a standard normal $G$, put $K(t)=\log E(|G|^t)$. For $b=\ell/\log n$,
the bound $Q_\ell=pn^{-J(b)}$ in Section~\ref{sec:priors} has Chernoff exponent $J(b)\log n$, where
\[
  J(b)=\max_{t\ge0}\{-t/2-bK(t)\}\qquad(b>0).
\]
The function $J$ is zero up to $b_0=-1/\{2K'(0)\}$ and increases thereafter.

For the product prior, put $z=L$ and $d(z)=J(z/\log n)\log n$. Otherwise put $z=-\log\tau$ and
$d(z)=z$. Thus $q=pe^{-d(z)}$ in all three families, with larger $d$ giving
stronger shrinkage.

Let $t_b$ maximize $-t/2-bK(t)$ over $t\ge0$. For $b>b_0$,
$\alpha(b)=(1+t_b)/2$ lies strictly between $1/2$ and one.
For the product prior, $\gamma_s=\alpha(b_s)$, where $J(b_s)=A_s/\log n$ and $A_s=\log(p/s)$.
Since $\eta \log n\le A_s\le \log n$, $b_s$ stays in a compact subinterval of $(b_0,\infty)$.
If $A_s/\log n\to1/2$, as in Section~\ref{sec:mixing}, then $b_s$ tends to the solution of
$J(b)=1/2$, about $3.77$, and $\gamma_s$ tends to about $0.80$.

\emph{Bins.} To compare posterior odds, we group values of the shared parameter into bins
within which both $q$ and the risk scale at null coordinates vary by bounded factors.
We can then allow any distribution within a bin.

Fix $0<4\delta<\eta$. For the product prior, each integer $L$ with
$\delta \log n\le d(L)\le d(L_e)$ forms one bin. For the other families, partition
$\delta \log n\le d\le\log p$ into intervals of length between one and two.
For a bin $I$, let $d_I$ be its value of $d$ for the product prior and its midpoint
otherwise, and put $q_I=pe^{-d_I}$. The upper endpoint $d_{\rm end}$ is
$d(L_e)$ for the product prior and $\log p$ otherwise. The last bin $I_e$ has
$q_{I_e}\asymp1$. Below $d=\delta \log n$ the hyperprior is unrestricted.

\emph{The penalty condition.} We separate a polynomial factor $b_I>0$ from
the penalty. For a common $a_n>0$ and a continuous nondecreasing function
$\psi_n\ge0$, we require
\begin{equation}\label{eq:bins}
  c\,a_nb_Ie^{-C\psi_n(q_I)}\le\pi_n(I)\le C\,a_nb_Ie^{-c\psi_n(q_I)}.
\end{equation}
The penalty may be nondifferentiable or identically zero.

\emph{The polynomial-factor condition.} For bins $I,I'$ with $t=q_I/q_{I'}\ge1$, we require
\begin{equation}\label{eq:tilt}
  ct^{-\omega}\le b_I/b_{I'}\le Ct^{B}\qquad(0\le\omega<1,\ B<\infty).
\end{equation}
\emph{The growth condition.} Assume that for fixed $0<a_-\le a_+<\infty$,
\begin{equation}\label{eq:growth}
  \begin{aligned}
  &ct^{a_-}\psi_n(q)\le\psi_n(tq)\le Ct^{a_+}\psi_n(q)&&(q>0,\ t\ge1),\\
  &\psi_n(q)\le Cq\log^{\chi}(e+q)&&(q\ge1),
  \end{aligned}
\end{equation}
where $0\le\chi<1/2$ for the horseshoe and the slab. For the product prior let
$J(b_R)=1$ and $\alpha_R=\alpha(b_R)$, and require $0\le\chi<1-\alpha_R$.

\emph{The endpoint condition.} We bound the probability of the last bin from below, and beyond the
endpoint we allow truncation or an exponentially decreasing tail,
\begin{equation}\label{eq:end}
\begin{aligned}
&\pi_n(I_e)\ge e^{-C(\log n)^2},\\
&\pi_n\{d(z)>d_{\rm end}+t\}\le Ce^{-ct}\pi_n(I_e) \quad (t\ge 0).
\end{aligned}
\end{equation}
For earlier conditions on interval probabilities for posterior contraction, see
\citet[Conditions~2--4]{VanderPasEtAl2017Adaptive} and
\citet[Theorem~3.1]{Song2020Sharp}.

\emph{Examples.} In the penalty condition~\eqref{eq:bins}, common factors
are absorbed into $a_n$. For the product prior with~\eqref{eq:linear}, each bin
contains a single value of $L$ and $b_I=1$. For the penalized half-Cauchy prior in
Section~\ref{sec:balance}, $b_I=q_I$, and for the $\mathrm{Beta}(a,1+c_np)$
slab weight, $b_I=q_I^a$. All three choices satisfy the polynomial-factor
condition~\eqref{eq:tilt} with $\omega=0$ and have penalty $\psi_n(q)=c_nq$.

The $\mathrm{Beta}(1,p^u)$ prior with fixed $u>1$ discussed by
\citet{CastilloEtAl2015Bayesian} falls outside our class. The last bin requires
a slab weight of at least $1/p$. Its probability is therefore at most
$\exp(-p^{u-1})$, which violates the lower bound in the endpoint condition~\eqref{eq:end}
throughout our sparsity range.

\emph{The balance equation.} The left side of~\eqref{eq:balance} increases continuously from zero to
infinity, so $q_s$ is unique. For the product prior, $A_s\le \log n$ gives $\gamma_s\le\alpha_R$.
Thus~\eqref{eq:growth} gives $1\le F_s\lesssim (\log n)^{\gamma_s+\chi}=o(\log n)$ in every family.
For $p=n$ and fixed sparsity, nonzero coefficients and variance, $b_R$ also determines
the cutoff for attaining the oracle risk with a fixed number of scale factors (Appendix~\ref{sm:fixed}).

\emph{Posterior concentration of the number of scale factors.} For the product prior, put $j_s=J'(b_s)$. Near $b_s\log n$, $d(L+1)-d(L)\asymp1$, so~\eqref{eq:location}
is equivalent to
\begin{equation}\label{eq:depth}
L=L_s+O_{\Pi,*}(1),\qquad L_s=b_s\log n+\log(s/q_s)/j_s.
\end{equation}
Since $\log(s/q_s)=O(\log\log n)$, Taylor expansion gives $d(L_s)=\log(p/q_s)+O\{(\log\log n)^2/\log n\}$.
Without a penalty $q_s=s(\log n)^{\gamma_s}$. A penalty adds $(\log F_s)/j_s=O(\log\log n)$
to $L_s$, leaving the leading order of $L/\log n$ unchanged.
% proofs.tex
\section{Proofs of Theorem~\ref*{thm:main} and Corollary~\ref*{cor:two}}\label{sm:main}

Lemmas~\ref{lem:moments} and~\ref{lem:marg} bound the risk at one zero
coefficient and the shift in the expected score used in Theorem~\ref{thm:main}(ii) and (iv).
Lemmas~\ref{lem:restrict}--\ref{lem:tails} control the posterior mass away
from the balance point, giving the upper bound needed in part (i) and the
two-sided comparisons used in parts (ii)--(iv).
Lemma~\ref{lem:active} supplies the contribution from signals at or above the
threshold to the risk bounds in parts (ii)--(iv).

\subsection{One-Coordinate Bounds}\label{sm:moments}

A large observation at a zero coefficient can increase its own fitted value
and favour weaker shrinkage at every other coordinate. We first fix the shared
parameter and calculate the contribution of one observation to risk and to
the variance score. To bound the risk after averaging over shrinkage and
variance, we later condition on this observation when comparing posterior
probabilities of different amounts of shrinkage.

In Theorem~\ref{thm:main}(i), \(s\) bounds \(|S|\) from above. In parts (ii)--(iv)
and Corollary~\ref{cor:two}, \(s=|S|\). All bounds are uniform over the ranges
in the theorem. Positive constants \(c\) and \(C\) may change from line to
line. We write \(a\lesssim b\) for \(a\le Cb\) and \(a\asymp b\) when both
\(a\lesssim b\) and \(b\lesssim a\).

Fix the shared parameter \(z\) and the variance ratio \(r=v/v^*\).
Let \(\phi_r\) be the density of \(N(0,r)\) and write \(\phi=\phi_1\).
In the noise units of Section~\ref{sec:criteria}, the prior for a mean coordinate is \(N(0,W^2)\)
given its local scale \(W\). We allow \(W=0\). Write \(P_z\) for its law.
For the normal product prior, \(z=L\) and
\(W=n^{1/2}\,\prod_{k=1}^L |G_k|/\sigma^*\).
For the horseshoe, \(W=\tau |C_{\rm loc}|/\sigma^*\), where \(C_{\rm loc}\) is standard Cauchy.
For the slab, \(W\) is zero with probability \(1-\tau\) and equals
\(1/(\sigma^*|G|)\) with probability \(\tau\), where \(G\) is standard
normal. The slab representation uses the fact that the ratio of two
independent standard normals is Cauchy. For the horseshoe and the slab,
\(z=-\log\tau\).

For an observation \(x\), the marginal density is \(m_{z,r}(x)\) and the
conditional posterior mean is \(xh_{z,r}(x)\), where
\begin{equation}\label{s1:kernel}
\begin{aligned}
 m_{z,r}(x)&=\int\phi_{r+w^2}(x)\,\mathrm{d}P_z(w),\\
 m_{z,r}(x)h_{z,r}(x)&=\int u_r(w)\phi_{r+w^2}(x)\,\mathrm{d}P_z(w),
 & u_r(w)&=\frac{w^2}{r+w^2}.
\end{aligned}
\end{equation}
These identities follow by conditioning first on \(W\). In particular,
\(0\le h_{z,r}\le1\). We omit \(r\) from subscripts at \(r=1\).
Coordinates \(i>p\) have density \(\phi_r\) and no fitted mean.

Write \(H=\log n\). For now we restrict \(r\) to a compact subinterval of
\((0,\infty)\) and call \(z\) regular if
\[
                 \delta H\le d(z)\le DH,
\]
where \(\delta\) is as in Appendix~\ref{app:conditions} and \(D>2\) is fixed.
Appendix~\ref{sm:location}
will justify these restrictions. For the normal product prior, put
\[
 a_z=H^{-1/2}e^{-d(z)},\qquad \kappa_z=t_{z/H}.
\]
For the horseshoe and the slab put \(a_z=e^{-z}\) and \(\kappa_z=1\).
Set \(U_z=a_z H^{-\kappa_z/2}\) and let \(E_0\) denote expectation
for \(Z\sim N(0,1)\).

\begin{lemma}\label{lem:moments}
For regular \(z\) at \(r=1\), the two moments at a zero coefficient satisfy
\begin{equation}\label{s1:moments}
 E_0\{Z^2h_z(Z)^2\}\asymp U_z,\qquad
 E_0[Z^2h_z(Z)\{1-h_z(Z)\}]\asymp H U_z .
\end{equation}
\end{lemma}

The first expression is the risk at a zero coefficient. The second
determines the shift in the expected score in~\eqref{eq:moments}. We derive the
factor \(H\) below and the sign of this shift in~Appendix~\ref{sm:variance}.

\emph{The distribution of the product scale.}
The product prior needs a density bound that covers both noise observations
and signals of order \(n^{1/2}\). For the log moment function \(K\) in Appendix~\ref{app:conditions}, direct integration gives
\[
 K(t)=\tfrac12 t\log 2+\log\Gamma\{(1+t)/2\}-\log\Gamma(1/2),
 \qquad t>-1 .
\]
Strict convexity and \(K'(0)<0<K'(1)\) give a unique minimum at some
\(t_*\in(0,1)\). For \(b>b_0\), \(K'(t_b)=-1/(2b)\) and
\(J'(b)=-K(t_b)>0\). Taking \(t=t_*\) in the definition of \(J\) gives
\(J(b)\ge-t_*/2-bK(t_*)\to\infty\) since \(K(t_*)<K(0)=0\). Thus for regular \(z=L\), \(z/H\) lies in a compact subinterval
of \((b_0,\infty)\), and \(\kappa_z\) stays away from both zero and \(t_*\).

For \(1\le y\le Cn^{1/2}\), define
\[
 D_z(y)=\max_{\xi\ge0}\{\xi(\log y-H/2)-zK(\xi)\}.
\]
Its maximizer \(\xi\) solves \(zK'(\xi)=\log y-H/2\). It lies between
\(\kappa_z\) and \(t_*+O(H^{-1})\), and \mbox{\(D_z(1)=d(z)\)}.
This choice of \(\xi\) is the saddlepoint tilt for the sum of the log scales
\citep[cf.][]{Daniels1954Saddlepoint}. We need a density bound that is
uniform in both the number of factors and the target scale \(y\).
Give each \(\log|G_k|\) the density obtained by multiplying its original
density at \(u\) by \mbox{\(\exp\{\xi u-K(\xi)\}\)}.
Under this change of measure the sum has mean \(\log y-H/2\).
Thus the scale \(w=y/\sigma^*\) now corresponds to the centre of the
sum. This lets us estimate how much prior mass lies near that scale.
If \(k_{z,\xi}\) is the density of the centred sum, changing back to the
original measure gives the density of \(W\) at \(w>0\),
\begin{equation}\label{s1:tilt}
 f_z(w)=e^{-D_z(y)}(y/\sigma^*)^\xi w^{-1-\xi}
          k_{z,\xi}\{\log(w\sigma^*/y)\}.
\end{equation}

We give the density estimate used in~\eqref{s1:tilt} because the factor
\(H^{-1/2}\) in \(a_z\) affects the risk. Uniformly for \(\xi\) in a fixed
compact subset of \((-1,\infty)\),
\[
 \sup_u\left|z^{1/2}\,k_{z,\xi}(u)-
           \phi_{K''(\xi)}(u/z^{1/2})\right|\longrightarrow0
 \qquad (z\to\infty).
\]
Under the tilted law, the characteristic function of a single centred summand has modulus \mbox{\(|\Gamma\{(1+\xi+iv)/2\}|/\Gamma\{(1+\xi)/2\}\)}.
Near the origin the logarithm of this function is
\mbox{\(-K''(\xi)v^2/2+O(|v|^3)\)}, with
\(K''(\xi)\) bounded above and away from zero. On every compact set
away from zero the modulus is uniformly below one, since each law has
a density. At infinity it decays exponentially by Stirling's formula.
In the Fourier inversion integral the part outside a fixed neighbourhood
of zero is therefore \(O(z^{1/2}\,e^{-cz})\) after rescaling.
Inside that neighbourhood put \(v=t/z^{1/2}\). The integrand, apart
from the phase, converges to \(\exp\{-K''(\xi)t^2/2\}\) uniformly on
bounded sets and is bounded by \(e^{-ct^2}\). This gives the stated
uniform approximation.

In particular \(k_{z,\xi}\lesssim H^{-1/2}\) everywhere and
\(k_{z,\xi}(u)\gtrsim H^{-1/2}\) for \(|u|\le C\log H\).
Taking \(y=1\) gives \(f_z(w)\lesssim a_z w^{-1-\kappa_z}\) for all
\(w>0\), with a matching lower bound for \(H^{-B}\le w\le H^B\) for
each fixed \(B>0\). To cover larger observations, put \(y=1+|x|\) and
\[
                  g_z(x)=H^{-1/2}e^{-D_z(y)}/y .
\]
The derivatives of \(D_z(y)\) with respect to \(\log y\) and \(z\)
are \(\xi\) and \(-K(\xi)\), where we allow real \(z\) for this calculation.
The derivative of \(\xi\) with respect to \(\log y\) is \(1/\{zK''(\xi)\}\).
A Taylor expansion at \(y=1\) now gives
\begin{equation}\label{s1:g}
 \begin{aligned}
 g_z(x)&\asymp a_z y^{-1-\kappa_z} && (|x|\le CH^{1/2}),\\
 g_z(x)&\gtrsim a_z y^{-2} && (|x|\le Cn^{1/2}).
 \end{aligned}
\end{equation}
The remainder in the first line is \(O\{(\log y)^2/H\}\) on the log scale.
The second line uses \(\xi\le1\). For regular \(z'\ge z\),
\begin{equation}\label{s1:comp}
 d(z')-d(z)\le \log\{g_z(x)/g_{z'}(x)\}
          \le C\{d(z')-d(z)\},\qquad |x|\le Cn^{1/2} .
\end{equation}
In fact \(-K(\xi)\ge -K(\kappa_z)=d'(z)\) for large \(n\), since
\(\kappa_z\) stays strictly below \(t_*\) and \(\xi\le t_*+O(H^{-1})\).
Also \(d'(z)\) is bounded away from zero.

For the horseshoe and the slab, take \(g_z(x)=a_z y^{-2}\). Both
\eqref{s1:g} and~\eqref{s1:comp} then hold directly. Their scale densities
on \(w>0\) are proportional, respectively, to
\(\tau/(w^2+\tau^2/v^*)\) and
\(\tau w^{-2}\exp\{-1/(2v^* w^2)\}\), with factors bounded above and
away from zero. Both are at most \(Ca_z w^{-2}\) and at least
\(ca_z w^{-2}\) for \(w\ge1\). In all three cases, integration over
\(w\le1\) and \(w>1\) gives \(E_z\{\min(W^2,1)\}\lesssim a_z\), where
\(E_z\) refers to \(P_z\).

\begin{lemma}\label{lem:marg}
For regular \(z\), \(r\) in a fixed compact subinterval of \((0,\infty)\)
and \(|x|\le Cn^{1/2}\), the marginal density and the fitted fraction satisfy
\begin{equation}\label{s1:marg}
\begin{aligned}
 |m_{z,r}(x)-\phi_r(x)|&\lesssim g_z(x),&
 m_{z,r}(x)&\ge (1-Ca_z)\phi_r(x),\\
 m_{z,r}(x)&\asymp\phi_r(x)+g_z(x),&
 m_{z,r}(x)h_{z,r}(x)&\asymp g_z(x).
\end{aligned}
\end{equation}
Moreover, for \(k=1,\ldots,4\),
\begin{equation}\label{s1:prec}
 \int (r+w^2)^{-k}\phi_{r+w^2}(x)\,\mathrm{d}P_z(w)
           \lesssim \phi_r(x)+g_z(x)y^{-2k}.
\end{equation}
\end{lemma}

For \(k=1\) the left side, multiplied by \(r\), is
\(m_{z,r}(x)\{1-h_{z,r}(x)\}\).

\begin{proof}[Proof of Lemma~\ref{lem:marg}]
First take \(w\le1\). Differentiating the normal
density in its variance bounds the integrated absolute difference from
\(\phi_r(x)\) by \(Ca_z(1+x^2)e^{-cx^2}\). The integral with weight
\(u_r(w)\) is at most \(Ca_z e^{-cx^2}\).
Both bounds are \(O\{g_z(x)y^{-2k}\}\) for each fixed \(k\).
For \(w>1\) use~\eqref{s1:tilt}, or put \(\xi=1\) for the other two
priors. The integral with weight \((r+w^2)^{-k}\), now including \(k=0\),
is at most
\[
 C g_z(x)y^{1+\xi}\int_1^\infty
          w^{-2-\xi-2k}e^{-cx^2/w^2}\,\mathrm{d}w
       \lesssim g_z(x)y^{-2k}.
\]
Use \(|x|/w\) as the variable when \(|x|\ge1\). On \(y\le w\le2y\)
the lower density bound gives a contribution at least \(cg_z(x)\)
to the numerator of \(h_{z,r}\). Finally,
\(\phi_{r+w^2}(x)/\phi_r(x)\ge(1+w^2/r)^{-1/2}\ge1-C\min(w^2,1)\).
This proves~\eqref{s1:marg} and~\eqref{s1:prec}. For arbitrary \(x\)
the upper bounds on \(|m_{z,r}-\phi_r|\) and \(m_{z,r}h_{z,r}\) still
hold with \(a_z y^{-1-\kappa_z}\) in place of \(g_z(x)\), by using the
density bound at \(y=1\) in~\eqref{s1:tilt}.
\end{proof}

\begin{proof}[Proof of Lemma~\ref{lem:moments}]
For \(x\ge0\) put \(T_z(x)=a_z e^{x^2/2}(1+x)^{-1-\kappa_z}\).
Let \(w_z\) solve \(T_z(w_z)=1\). The log derivative is
\(x-(1+\kappa_z)/(1+x)\), so there is a unique positive solution for
large \(n\), and \(w_z\asymp H^{1/2}\).
For the slab, \(w_z\) plays the role of the pseudothreshold used by
\citet[Section~5.4 and Proposition~1(b)]{JohnstoneSilverman2004Needles}.
For the horseshoe, \citet[Proposition~4]{Han2026HigherOrder} gives a sharp
asymptotic expression for the risk at a zero coefficient as the nonrandom
global scale tends to zero. We use \(w_z\) to bound both integrals
in~\eqref{s1:moments} for all three families.

Up to \(CH^{1/2}\),
\eqref{s1:g} and~\eqref{s1:marg} give
\(h_z(x)\asymp\min\{1,T_z(x)\}\).
By symmetry we need only integrate over positive \(x\).

For the squared fit, the interval \([w_z,w_z+1/w_z]\) alone gives
a lower bound of order \(w_z e^{-w_z^2/2}\asymp U_z\). The entire
upper tail has this order even if we replace \(h_z\) by one.
Below \(w_z\) the integral is bounded by
\[
 C a_z^2\{1+e^{w_z^2/2}w_z^{-1-2\kappa_z}\}\lesssim U_z .
\]
For this bound differentiate \(e^{x^2/2}x^{-1-2\kappa_z}\) above a
fixed large constant. For the second moment in~\eqref{s1:moments},
\(h_z\le1/2\) on \([1,w_z/2]\). This interval contributes at least
\[
         c a_z\int_1^{w_z/2} x^{1-\kappa_z}\,\mathrm{d}x
            \asymp H U_z .
\]
Integrating \(x^2h_z(x)\phi(x)\) up to \(w_z\) and adding the same
Gaussian tail gives the matching upper bound. This proves
\eqref{s1:moments}.
\end{proof}

Thus moderate observations make a larger contribution
to the score because their small fitted fractions enter to the first power.

\emph{Remark.} For the horseshoe with \(\sigma^*=1\) and regular
\(z=-\log\tau\), put \(\zeta_\tau=\{2\log(1/\tau)\}^{1/2}\).
The argument leading to (38) in \citet{VanderPasEtAl2014Horseshoe}
uses a positive lower bound on the fitted fraction throughout \(x>\zeta_\tau\).
For fixed \(c>1\), such a bound holds at \(x=c^{1/2}\zeta_\tau\), since
\(T_z(x)\to\infty\). At \(x_\tau=\zeta_\tau+1/\zeta_\tau\), however,
\eqref{s1:g} and~\eqref{s1:marg} give
\[
 h_z(x_\tau)\asymp T_z(x_\tau)
 =\frac{\exp\{1+1/(2\zeta_\tau^2)\}}{(1+x_\tau)^2}
 \asymp\zeta_\tau^{-2}.
\]
Thus the lower bound on the fitted fraction is not uniform down to
\(\zeta_\tau\). The equation \(T_z(w_z)=1\) gives
\(w_z^2=\zeta_\tau^2+4\log(1+w_z)\), so the contribution to the risk from
\(Z>w_z\) is of order \(w_z\phi(w_z)\asymp\tau/\zeta_\tau\), in agreement
with \citet[Proposition~4]{Han2026HigherOrder}.

\subsection{Posterior Concentration and the Balance Equation}\label{sm:location}

We next find the values of \(z\) that matter after averaging. A small
value of \(d(z)\) gives weak shrinkage. Noise is then fitted at many null coordinates, and the corresponding likelihood limits the posterior mass in this region. To rule out
too much shrinkage we need information from the signals. We keep the two
arguments separate because the minimax upper bound must also cover
arbitrarily weak signals.

\emph{The reference bin.}
To locate the posterior we use the solution \(q_s\) of~\eqref{eq:balance},
\[
                  q_s H^{-\gamma_s}+\psi_n(q_s)=s.
\]
The first term will give the order of the risk at null coordinates. The
second term measures the prior penalty for weak shrinkage.
The left side is continuous and strictly increasing in \(q_s\). By~\eqref{eq:growth}, \(\psi_n(q)\lesssim q^{a_-}\) for \(q\le1\), so the
left side increases from zero to infinity and \(q_s\gtrsim1\).
If \(q_s<s\), the upper bound in~\eqref{eq:growth} gives
\(s\lesssim q_s\log^\chi(e+s)\). For \(q_s\ge s\) this bound follows
directly from \(\log(e+s)\ge1\). Thus
\begin{equation}\label{s1:qs}
 \frac{cs}{\log^\chi(e+s)}\le q_s\le sH^{\gamma_s},\qquad
 1\le F_s\lesssim H^{\gamma_s+\chi}=o(H).
\end{equation}
For the last step, \(t_b\) increases with \(b>b_0\), so
\(\gamma_s\le\alpha_R\) for the product prior. For the other priors
\(\gamma_s=1/2\). In both cases the restriction on \(\chi\) gives a
fixed gap between \(\gamma_s+\chi\) and one.

For the product prior, let \(z_\pi=L_s\) in~\eqref{eq:depth}. For the other priors
let \(z_\pi=\log(p/q_s)\). Choose the nearest original bin \(I_\pi\)
to \(z_\pi\), and write \(\bar z\) for its representative. Then
\begin{equation}\label{s1:reference}
 \begin{aligned}
 |z_\pi-\bar z|&=O(1),\qquad
 d(\bar z)=\log(p/q_s)+O(1)=A_s+O(\log H),\\
 pU_{\bar z}&\asymp q_s H^{-\gamma_s}=s/F_s .
 \end{aligned}
\end{equation}
Indeed \(\log(s/q_s)=O(\log H)\) by~\eqref{s1:qs}. For the product prior, a Taylor
expansion at \(b_sH\), with derivative \(j_s\), gives
\(d(z_\pi)=\log(p/q_s)+O\{(\log H)^2/H\}\).
The target is between \(\eta H-O(\log H)\) and \(\log p+O(1)\).
For consecutive values of \(L\) in this range, the spacing is of constant order in
\(d\). Also the change in \(\alpha(z/H)\log H\) over \(O(\log H)\) consecutive values of \(L\) is \(O\{(\log H)^2/H\}\). These facts give~\eqref{s1:reference}
even when the closest bin is the last one. We will use \(I_\pi\)
as a point of comparison. We need to control how much the fit can
change when the posterior puts weight on other bins.

\emph{Restricting the posterior.}
Write \(\boldsymbol{x}=(x_1,\ldots,x_n)\),
\(\mathcal N=\{1,\ldots,p\}\setminus S\) and \(N=|\mathcal N|\sim p\).
Let \(\mathcal I=[1-H^{-6},1+H^{-6}]\) and
\(\mathcal E=\{\max_{i\le n}|Z_i|\le C_1H^{1/2}\}\).

\begin{lemma}\label{lem:restrict}
For any fixed \(A>0\) we may choose \(C_1\) and then \(D\) large enough
that \(\operatorname{pr}^*(\mathcal E^c)=O(n^{-A-6})\) and
\begin{equation}\label{s1:restrict}
 E^*[\Pi\{(r,d(z))\notin\mathcal I\times[\delta H,DH]\mid\boldsymbol{x}\}]=O(n^{-A}).
\end{equation}
\end{lemma}

\begin{proof}[Proof of Lemma~\ref{lem:restrict}]
We use the testing approach to posterior contraction described by
\citet[Section~8.3]{GhosalVanderVaart2017Fundamentals} and
\citet[Chapter~1]{Castillo2024Bayesian}. After bounding the posterior
denominator from below, we use one test to exclude \(d(z)<\delta H\)
and a second to exclude \(r\notin\mathcal I\) when \(d(z)\ge\delta H\).
For the remaining region, where \(d(z)>DH\) and \(r\in\mathcal I\),
we compare the likelihood directly with that in the last bin.

Divide all likelihoods by the true density. On
\(\mathcal E\) the posterior denominator is at least
\(\exp\{-C(sH+H^2)\}\). In fact, restrict \(z\) to the last bin \(I_e\)
and \(r\) to \([1,1+n^{-2}]\). Their joint prior mass is at least
\(cn^{-2}\exp(-CH^2)\) by independence, the lower bound on \(\pi_n(I_e)\)
in~\eqref{eq:end} and the inverse gamma density near \(v^*\). Here \(p\sup_{z\in I_e}a_z\lesssim1\).
The normal likelihood ratio on all noise coordinates is bounded below
by a constant, and the factors \(1-Ca_z\) in~\eqref{s1:marg} have a
product bounded away from zero. At a signal, \(|x_j|\le Cn^{1/2}\)
on \(\mathcal E\), so~\eqref{s1:g} and~\eqref{s1:marg} give a marginal
density at least \(n^{-C}\). The true density is bounded above.

We also need a bound beyond the last bin. For \(d(z)>d_{\rm end}\),
\(z'\in I_e\) and \(h=d(z)-d_{\rm end}\),
\begin{equation}\label{s1:beyond}
 E_z\{\min(W^2,1)\}\lesssim e^{-ch}a_{z'},\qquad
 |m_{z,r}(x)-\phi_r(x)|\lesssim e^{-ch}g_{z'}(x)
\end{equation}
for \(|x|\le Cn^{1/2}\) and \(r\) in a fixed compact interval.
For the product prior, fix the tilt \(\xi\) solving
\(z'K'(\xi)=\log y-H/2\) and apply it to all \(z\) factors.
The centre of the tilted sum moves from \(z'K'(\xi)\) to \(zK'(\xi)\),
but its density is bounded everywhere by \(Cz^{-1/2}\lesssim H^{-1/2}\).
Changing back to the original law as in~\eqref{s1:tilt} gives
\[
 f_z(w)\lesssim H^{-1/2}e^{-D_{z'}(y)}
       e^{(z-z')K(\xi)}(y/\sigma^*)^\xi w^{-1-\xi}.
\]
The extra factor \(e^{(z-z')K(\xi)}\) is at most \(e^{-ch}\), since
\(K(\xi)\le-c\) for the endpoint tilts and \(d'\) is bounded above.
Take \(y=1\) for the first bound in~\eqref{s1:beyond} and \(y=1+|x|\)
for the second, repeating the integration in the proof of~\eqref{s1:marg}.
For the other priors the upper density bound on \(w>0\) gains the factor
\(e^{-(z-z')}\). The atom at zero contributes nothing to either bound.

We use two tests. They may depend on \(S\), since they serve only to
bound posterior probabilities. First consider \(d(z)<\delta H\).
Under the marginal model at \((z,r)\), each \(i\in\mathcal N\) has
probability at least \(n^{-2\delta}\) of satisfying
\(|x_i|>C_1H^{1/2}\), uniformly in \(r\). It suffices to bound the
probability that \(W\ge2C_1H^{1/2}\). The conditional normal tail then
has a fixed positive lower bound. The horseshoe and slab scale laws
give the required bound directly. For the product prior with \(z\ge b_0H\),
use~\eqref{s1:tilt} at \(y=1\), allowing a zero tilt at equality, and
integrate from \(2C_1H^{1/2}\) to \(4C_1H^{1/2}\).
This gives at least \(cn^{-\delta}H^{-C}\).
For \(z\le b_0H/2\), \(\log W\) has mean at least \(H/4-O(1)\)
and variance \(O(H)\), so Chebyshev's inequality suffices.
For intermediate values of \(L\), its mean is bounded below and its standard
deviation is of order \(H^{1/2}\). The normal limit for the centred sum
then gives a positive lower bound. By independence the probability that
all \(N\) observations stay within the cutoff is at most
\(\exp(-cpn^{-2\delta})\).

For \(d(z)\ge\delta H\) use the average of \(\cos x_i\) over \(i\notin S\),
including \(i>p\). Its true mean is \(e^{-1/2}\).
The average is the real part of the empirical characteristic function
at frequency one. \citet[Section~4.1]{CommingesEtAl2021Adaptive} use the
modulus of the empirical characteristic function to estimate the noise
variance in a sparse vector model. Here the test may use \(S\), so we
can omit the signal coordinates. Under the marginal model the mean
of the average is
\[
 e^{-r/2}\left[1-\frac{N}{n-|S|}
                E_z\{1-e^{-W^2/2}\}\right]=e^{-r/2}+O(n^{-\delta}),
\]
by the scale bounds and~\eqref{s1:beyond}. For \(r\notin\mathcal I\)
the means differ by at least \(cH^{-6}\). Accept the true model when
the average is within \(cH^{-6}/2\) of \(e^{-1/2}\).
Hoeffding's inequality bounds each error by \(2\exp(-c'nH^{-12})\).

On \(\mathcal E\) and acceptance, the expected posterior mass of either
alternative is bounded by its largest acceptance probability times
\(\exp\{C(sH+H^2)\}\). Indeed, integrating the likelihood ratio
against the true law over the acceptance event gives the acceptance
probability under each alternative. We then integrate this bound
against the prior \citep[cf.][proof of Theorem~1, equation~(8.5)]{GhosalVanderVaart2007Convergence}. Add the true rejection
probability and \(\operatorname{pr}^*(\mathcal E^c)\). Both bounds suffice because
\(sH+H^2=o(pn^{-2\delta})\) and \(sH+H^2=o(nH^{-12})\).

It remains to exclude \(d(z)>DH\) when \(r\in\mathcal I\). For all
\(z'\in I_e\),~\eqref{s1:beyond} and~\eqref{s1:marg} give on \(\mathcal E\)
\[
 \frac{m_{z,r}(x_i)}{m_{z',r}(x_i)}
        \le 1+C/p+Ce^{-c(D-1)H}\qquad(i\le p).
\]
The constants here do not depend on \(D\). Choose \(D\) so the product
of these bounds stays bounded. Compare the two likelihoods at the same
\(r\), integrate over \(r\), and apply~\eqref{eq:end}. The posterior mass is at
most \(C\pi_n\{d>DH\}/\pi_n(I_e)=O(n^{-A})\) after increasing \(D\).
This proves~\eqref{s1:restrict}.
\end{proof}

Write \(\widetilde\Pi\) for the posterior restricted to the retained
range and renormalized. On \(\mathcal E\), removing mass \(\epsilon\)
changes each fit by at most \(2|x_j|\epsilon\) and the total loss by
\(O(n^2\epsilon)\). On \(\mathcal E^c\) use Cauchy--Schwarz. The loss
is bounded by \(2\sum_{j\le p}(x_j^2+\theta_j^2)\), whose second moment
is \(O(n^4)\). We take \(A\) sufficiently large throughout, so these
changes in expected loss are \(o(n^{-2})\).

\emph{Comparing two bins.}
Extend the bins beyond \(d_{\rm end}\) to the rest of the regular
range, using individual values of \(L\) or intervals of length between one and two.
There are \(O(H)\) bins and only a bounded number per unit length in
\(d\). A bin subscript denotes evaluation at its representative.
The derivative of \(\log U_z\) with respect to \(d\) is
\(-1+O(\log H/H)\), so \(U_z\asymp U_I\) throughout bin \(I\).

To study the risk at a given null coordinate, we condition on the corresponding observation. Let \(\mathcal N'\) be \(\mathcal N\), either in full or with that
one index removed. Put \(N'=|\mathcal N'|\),
\(\lambda_{z,r}=m_{z,r}/\phi_r\), and define
\[
 \Lambda(z,r)=\sum_{i\in\mathcal N'}\log\lambda_{z,r}(Z_i),
 \qquad \mathcal E_0=\{\max_{i\in\mathcal N'}|Z_i|\le C_1H^{1/2}\}.
\]
Here \(\Lambda\) compares the marginal likelihood at these null coordinates
with pure noise at the same variance.

\begin{lemma}\label{lem:half}
Let \(I\) be a bin in the regular range. For either choice of \(\mathcal N'\),
with both extrema taken over \(I\times\mathcal I\), we have
\begin{equation}\label{s1:half}
 E^*[1_{\mathcal E_0}e^{\sup\Lambda/2}]\le C e^{-cpU_I},\qquad
 E^*[1_{\mathcal E_0}e^{-\inf\Lambda/2}]\le C e^{CpU_I}.
\end{equation}
\end{lemma}

The negative exponent in the first bound is the likelihood cost of
weak shrinkage. The next comparison lets us retain the same likelihood cost after conditioning on one observation.

\begin{lemma}\label{lem:odds}
Let \(I,I'\) be two bins in the regular range. Let \(\mathcal A\) be any measurable subset of \(I\times\mathcal I\), possibly
depending on the data. Let \(P_{\rm rem}(z,r)\) be the product of
the marginal densities at the signals and at the omitted null coordinate, if any.
Suppose that on \(\mathcal D\subseteq\mathcal E_0\), for every
\((z,r)\in\mathcal A\) and \(z'\in I'\),
\(P_{\rm rem}(z,r)/P_{\rm rem}(z',r)\le e^T\), with deterministic \(T\).
For \(\pi_n(I')>0\) we have
\begin{equation}\label{s1:odds}
 E^*[1_{\mathcal D}\widetilde\Pi(\mathcal A\mid\boldsymbol{x})]
 \le C\left\{\frac{\pi_n(I)}{\pi_n(I')}\right\}^{1/4}
              \exp\{T/4-cpU_I+CpU_{I'}\}.
\end{equation}
The bound also holds conditionally on the observation at the omitted null coordinate, if any.
\end{lemma}

\begin{proof}[Proof of Lemma~\ref{lem:odds}]
Fix \(r\) and keep only the contribution from \(I'\)
in the denominator. The pure normal factors for \(\mathcal N'\) and
the residuals cancel. At each \(r\), the numerator is at most the
retained denominator times
\[
 W_{II'}=\frac{\pi_n(I)}{\pi_n(I')}
       \exp\left\{T+\sup_{I\times\mathcal I}\Lambda
                     -\inf_{I'\times\mathcal I}\Lambda\right\}.
\]
This bound is uniform in \(r\). Since \(z\) and \(r\) are independent
a priori, integrating both sides against the same variance prior gives
\(\widetilde\Pi(\mathcal A\mid\boldsymbol{x})\le\min(1,W_{II'})
\le W_{II'}^{1/4}\). The fourth root lets us apply Cauchy--Schwarz
with the two half powers in~\eqref{s1:half}. This gives
\eqref{s1:odds}. The same proof works conditionally on the omitted
observation because the observations at the remaining null coordinates retain their independent normal laws.
\end{proof}

\begin{proof}[Proof of Lemma~\ref{lem:half}]
For one \(Z\sim N(0,1)\) write \(\lambda=\lambda_{z,1}(Z)\),
\(h=h_z(Z)\) and \(\zeta=a_z+T_z(|Z|)\).
The global bounds following~\eqref{s1:prec} give
\[
 \lambda\ge1-Ca_z,\qquad |\lambda-1|+\lambda h\lesssim\zeta,\qquad
 E_0(\zeta)\lesssim a_z,\qquad E_0\{\min(\zeta^2,\zeta)\}\lesssim U_z.
\]
For the last bound split at \(w_z\) as in~\eqref{s1:moments}.
Below \(w_z\) integrate the square, using \(x^2\ge1\) for \(x\ge1\).
Above \(w_z\) we use the first power. Its integral is at most
\[
 Ca_z\int_{w_z}^\infty x^{-1-\kappa_z}\,\mathrm{d}x
       =Ca_z w_z^{-\kappa_z}/\kappa_z\lesssim U_z .
\]

Since \(E_0(\lambda)=1\), Taylor expansion at one, with a linear bound
on the remainder away from one, gives
\(E_0(\lambda^{-1/2})\le1+CU_z\). For the other sign,
\[
 1-E_0(\lambda^{1/2})=\tfrac12 E_0\{(\lambda^{1/2}-1)^2\}\ge cU_z.
\]
To see the lower bound, take \(B\) large and fixed. On
\([BH^{1/2},2BH^{1/2}]\), \(\lambda_{z,1}\ge4\) by~\eqref{s1:g}
and~\eqref{s1:marg}. The \(m_z\)-mass of this interval is at least
\(ca_z H^{-\kappa_z/2}\).

We next allow \(r\) to vary. Put \(Q=(r+w^2)^{-1}\).
The derivative of the component log density is
\((x^2Q^2-Q)/2\). Subtract the value at \(w=0\) and average over
\(W\) given \(x,z,r\). Since \(1/r-Q=u_r(w)/r\),
\begin{equation}\label{s1:scorebd}
 |\partial_r\log\lambda_{z,r}(x)|\lesssim(1+x^2)h_{z,r}(x).
\end{equation}
The log derivatives of both positive integrals in~\eqref{s1:kernel}
are \(O(1+x^2)\), by the same bound on each integrand where positive.
Thus on \(\mathcal E_0\), \(h_{z,r}(Z_i)/h_z(Z_i)=1+O(H^{-5})\)
for \(i\in\mathcal N'\). The change in \(\Lambda\) is at most
\(\epsilon_H\sum_{i\in\mathcal N'}h_z(Z_i)\), where
\(\epsilon_H=CH^{-5}\).

For \(\nu=\pm1/2\), let \(Y_{z,\nu}=\nu\log\lambda+\epsilon_H h\) and
\(M_z=E_0(e^{Y_{z,\nu}})\). We have \(E_0(\lambda^\nu h)\lesssim a_z\).
Since \(\epsilon_H a_z=o(U_z)\), the two bounds at \(r=1\) give
\[
 \tfrac12\le M_z\le
 \begin{cases}
 \exp(-cU_z)&(\nu=1/2),\\
 \exp(CU_z)&(\nu=-1/2).
 \end{cases}
\]
The lower bound follows from \(E_0(|\lambda-1|)=o(1)\).
Independence proves~\eqref{s1:half} for a fixed number of scale factors.

For an interval we need to control the supremum without paying for a
fine grid of \(z\)-values. A dot denotes differentiation in \(z\).
For both continuous models \(|\dot P_z|\le CP_z\) as measures.
This follows by differentiating the horseshoe scale density or the
two slab probabilities. Since \(\int\mathrm{d}\dot P_z=0\), the bound on the
integrated absolute density difference in~Appendix~\ref{sm:moments}
also gives \(|\dot\lambda|\lesssim\zeta\). Direct differentiation gives
\(|\dot\lambda|\lesssim\lambda\), \(|\dot h|\lesssim h\) and
\(E_0(\dot\lambda)=0\). This argument differentiates only the law of the local scale.
It allows the hyperprior to have atoms.

Set \(P(z)=\exp\{\sum_{i\in\mathcal N'}Y_{z,\nu}(Z_i)\}\).
To control \(P'(z)\), we need the mean and variance of \(\dot Y_{z,\nu}\)
under the law with density \(e^{Y_{z,\nu}}/M_z\) relative to the standard
normal law. Write \(E^\dagger\) for expectation under this tilted law.
In both continuous models, a bound of order \(a_z\) on
\(|E^\dagger(\dot Y_{z,\nu})|\) would give \(N'a_z=H^{1/2}N'U_z\) after summation. This can diverge
even when the likelihood cost \(N'U_z\) stays bounded.

The first-order term cancels because \(E_0(\dot\lambda)=0\). Indeed,
using \(\dot Y_{z,\nu}=\nu\dot\lambda/\lambda+\epsilon_H\dot h\), we obtain
\[
 \begin{aligned}
 M_z E^\dagger(\dot Y_{z,\nu})
 &=\nu E_0(\lambda^{\nu-1}\dot\lambda)
      +O\{\epsilon_H E_0(\lambda^\nu h)\}\\
 &=\nu E_0\{(\lambda^{\nu-1}-1)\dot\lambda\}+O(\epsilon_H a_z).
 \end{aligned}
\]
The first line uses \(|e^{\epsilon_H h}-1|\lesssim\epsilon_H h\),
\(|\dot\lambda|\lesssim\lambda\) and \(|\dot h|\lesssim h\).
For \(\zeta\le1\), both \(|\lambda^{\nu-1}-1|\) and \(|\dot\lambda|\)
are \(O(\zeta)\). For \(\zeta>1\), the first factor is bounded and the
second is \(O(\zeta)\). Thus
\[
 |(\lambda^{\nu-1}-1)\dot\lambda|
   +\lambda^\nu(\dot\lambda/\lambda)^2
 \lesssim \min(\zeta^2,\zeta),
\]
where the bound on the square uses \(|\dot\lambda|\lesssim\lambda\)
when \(\zeta>1\). Also \(E_0\{e^{Y_{z,\nu}}(\epsilon_H\dot h)^2\}
\lesssim\epsilon_H^2 a_z\) since \(h^2\le h\).
Now \(E_0\{\min(\zeta^2,\zeta)\}\lesssim U_z\), \(M_z\ge1/2\) and
\(\epsilon_H a_z=o(U_z)\), so
\[
 |E^\dagger(\dot Y_{z,\nu})|\lesssim U_z,\qquad
 E^\dagger\{(\dot Y_{z,\nu})^2\}\lesssim U_z .
\]

The density of the product of the tilted laws relative to the joint noise
law is \(P(z)/M_z^{N'}\). The summands in \(P'(z)/P(z)\) remain independent
under this change of measure. We bound the expected absolute value of the
sum by the absolute value of its mean plus its standard deviation,
\[
 \begin{aligned}
 E^*|P'(z)|
 &=M_z^{N'}E^\dagger\left|\sum_{i\in\mathcal N'}\dot Y_{z,\nu}(Z_i)\right|\\
 &\le M_z^{N'}\left[N'|E^\dagger(\dot Y_{z,\nu})|
      +\{N'\operatorname{var}^\dagger(\dot Y_{z,\nu})\}^{1/2}\right]\\
 &\le C M_z^{N'}\{N'U_z+(N'U_z)^{1/2}\}.
 \end{aligned}
\]
On \(\mathcal E_0\), with \(z_-=\inf I\),
\[
 \sup_{I\times\mathcal I} e^{\nu\Lambda(z,r)}
 \le \sup_{z\in I}P(z)
 \le P(z_-)+\int_I |P'(z)|\,\mathrm{d}z .
\]
Take expectations and use \(E^*P(z_-)=M_{z_-}^{N'}\).
Since \(|I|\le2\), \(U_z\asymp U_I\) and \(N'\sim p\), we can absorb
the polynomial factor into the exponential bounds on \(M_z^{N'}\)
by changing the constants. This proves~\eqref{s1:half}.
\end{proof}

\emph{The two tails of the posterior.}
Order the bins by increasing \(d\) and put
\(k=|d_I-d_{I_\pi}|\), \(k_e=(\log q_{I_\pi})_+\).
The prior bounds~\eqref{eq:bins}--\eqref{eq:end} imply
\begin{equation}\label{s1:prior}
 \log\frac{\pi_n(I)}{\pi_n(I_\pi)}\le
 \begin{cases}
 C(s+k)-cs e^{a_- k}1_{\{F_s>2\}} & (I<I_\pi),\\
 Cs+\omega\min(k,k_e)-c(d_I-d_{\rm end})_+ & (I>I_\pi).
 \end{cases}
\end{equation}
Here \(\log0=-\infty\). To see the first line, \(q_{I_\pi}\asymp q_s\)
and \(\psi_n(q_{I_\pi})\lesssim s\) by~\eqref{eq:growth} and~\eqref{eq:balance}.
If \(F_s>2\), then \(\psi_n(q_s)=s(1-1/F_s)>s/2\), and~\eqref{eq:growth} gives
\(\psi_n(q_I)\gtrsim s e^{a_- k}\) on the weaker side.
On the stronger side~\eqref{eq:tilt} bounds the increase in the log weight by
\(\omega k+O(1)\) up to \(I_e\). The distance to \(I_e\) is
\(k_e+O(1)\). Beyond it compare \(I_e\) with \(I_\pi\) and use~\eqref{eq:end}.

Write
\(\mu_j=|\theta_j|\), \(Y_j=\operatorname{sign}(\theta_j)x_j\) and
\(S_+=\{j\in S:\mu_j\ge\rho_s\}\). For fixed \(a_0>0\), let \(\mathcal D_s\) be the event that at least
\(\delta_1s\) indices in \(S_+\) satisfy \(Y_j\ge\rho_s+1\), where
\(\delta_1=a_0\bar\Phi(1)/2\).
A bin in a posterior probability denotes the event \(z\in I\).

\Needspace{16\baselineskip}
For the horseshoe, \citet{VanderPasEtAl2017Adaptive,VanderPasEtAl2017Uncertainty}
study concentration of the posterior of the global scale. To bound the
risk at a null coordinate, we need tail bounds that continue to hold
after conditioning on that coordinate's observation. This is why
Lemma~\ref{lem:odds} allows us to omit one null coordinate from \(\Lambda\).

\begin{lemma}\label{lem:tails}
For some fixed \(K_0,c'>0\), the bound for weaker shrinkage holds uniformly on \(\Theta_s\),
\begin{equation}\label{s1:weak}
 E^*[1_{\mathcal E}\widetilde\Pi(I\mid\boldsymbol{x})]
       \le C\exp\{-cs e^{c'k}\}\qquad(I<I_\pi,\ k\ge K_0).
\end{equation}
For stronger shrinkage, if \(|S_+|\ge a_0s\), then
\begin{equation}\label{s1:strong}
 E^*[1_{\mathcal E\cap\mathcal D_s}\widetilde\Pi(I\mid\boldsymbol{x})]
 \le C \exp\{-cs\min(k,H^{1/2})\}
                \qquad(I>I_\pi,\ k\ge K_0).
\end{equation}
Both bounds hold conditionally on any one observation corresponding to a zero mean.

For any fixed \(B>0\) and sufficiently large \(K_1\), let
\(\mathcal B_n=\{z:|d(z)-A_s|\le K_1\log H\}\).
If \(|S_+|\ge a_0s\), then
\begin{equation}\label{s1:wide}
 E^*[1_{\mathcal E}\widetilde\Pi(z\notin\mathcal B_n\mid\boldsymbol{x})]
                =O(H^{-B}).
\end{equation}
The one-sided bound obtained by replacing \(z\notin\mathcal B_n\) with
\(d(z)<A_s-K_1\log H\) holds uniformly on \(\Theta_s\), without any
condition on \(|S_+|\).
\end{lemma}

\begin{proof}[Proof of Lemma~\ref{lem:tails}]
When \(I<I_\pi\), each of the remaining likelihood ratios in
\eqref{s1:odds} is at most \(Ce^{Ck}\) on \(\mathcal E\), by
\eqref{s1:comp} and~\eqref{s1:marg}. There are at most \(s+1\) such
ratios. For \(F_s>2\) the negative term in~\eqref{s1:prior} dominates
\(Cs(1+k)\) for large \(k\). For \(F_s\le2\), the likelihood gives
\(pU_I\gtrsim(s/F_s)e^{k/2}\). Thus for some fixed \(K_0,c'>0\) we obtain~\eqref{s1:weak},
including the conditional bound.

Now take \(I>I_\pi\). Each remaining likelihood ratio is at most \(C\).
We show that enough of the signals give a much smaller ratio.
Suppose \(|S_+|\ge a_0s\). Each index in \(S_+\) succeeds with probability
at least \(\bar\Phi(1)\), independently. A binomial tail bound gives
\[
 \operatorname{pr}^*(\mathcal D_s^c)\le e^{-cs},\qquad
 \inf_s \operatorname{pr}^*(\mathcal D_s)>0 .
\]
If \(M_n=O(s)\), then \(\operatorname{pr}^*(\mathcal D_s)\to1\), even for bounded
\(s\). Indeed, for fixed \(B>1\), the fraction of \(S_+\) with \(u_j\le B\)
is at most \(M_n/\{2A_sa_0s\bar\Phi(B)\}=o(1)\). For the others the
failure probability is at most \(\bar\Phi(B-1)\). Let \(B\to\infty\).
The same conclusion holds if a fixed fraction have
\(\mu_j\ge(1+\epsilon)\rho_s\), by applying this argument just to that
fraction and choosing \(a_0\) accordingly.

For each success and \(z'\in I_\pi\), we have
\(g_{z'}(x_j)/\phi_r(x_j)\ge \exp(c_1H^{1/2})\) on \(\mathcal E\)
uniformly over \(r\in\mathcal I\). Up to \(C_2H^{1/2}\), this follows from
\eqref{s1:g},~\eqref{s1:reference} and
\((\rho_s+1)^2/2-A_s=\rho_s+1/2\). Above that range use
\(g_{z'}(x_j)\ge n^{-C}\) and choose \(C_2\) large.
By~\eqref{s1:comp}, \(g_z(x_j)/g_{z'}(x_j)\le Ce^{-k}\) for \(z\in I\).
Thus each success gives a marginal likelihood ratio bounded by
\(C(e^{-k}+\exp(-c_1H^{1/2}))\).

There are at least \(m=\max(1,\delta_1s)\) successes on \(\mathcal D_s\).
The log prior ratio plus the log ratio of the remaining likelihoods
is therefore at most
\[
             Cs-m\min(k,c_1H^{1/2})+\omega\min(k,k_e).
\]
For \(k\le c_1H^{1/2}\) we use \(m-\omega\ge(1-\omega)m\gtrsim s\).
This is where \(\omega<1\) matters for bounded \(s\). For larger \(k\),
\(k_e=O(1+\log s+\log H)=o(sH^{1/2})\).
Since \(pU_{I_\pi}\lesssim s\), \eqref{s1:odds} implies~\eqref{s1:strong} for large \(K_0\), even conditional on the observation at any one null coordinate.
Summing over \(k\ge K\ge K_0\) gives the bound
\(Ce^{-csK}+CH \exp(-csH^{1/2})\). When \(\operatorname{pr}^*(\mathcal D_s)\to1\),
\eqref{s1:restrict},~\eqref{s1:weak} and~\eqref{s1:strong} prove
\eqref{eq:location}, since \(\log q=\log p-d(z)\) and
\(d(\bar z)=\log(p/q_s)+O(1)\) by~\eqref{s1:reference}.
Distances in \(d\) and \(z\) are comparable on the regular range,
which gives~\eqref{eq:depth} for the product prior.

\Needspace{6\baselineskip}
We now prove~\eqref{s1:wide}. When \(s\) is bounded and the signals are at
the threshold, \(\operatorname{pr}^*(\mathcal D_s)\) need not tend to one.
With a single signal of magnitude \(\rho_s\), for example,
\(\operatorname{pr}^*(\mathcal D_s)=\bar\Phi(1)\).
For bounded \(s\), the endpoint condition~\eqref{eq:end} controls the
posterior mass beyond the wider band in~\eqref{s1:wide} on the side of
stronger shrinkage, even when \(\mathcal D_s\) fails.

On the weaker side, \(d(\bar z)=A_s+O(\log H)\) by~\eqref{s1:reference}.
For large \(K_1\), every bin meeting \(d(z)<A_s-K_1\log H\) therefore has
\(k\ge (K_1/2)\log H\). Summing~\eqref{s1:weak} over these bins proves
the one-sided bound for every signal configuration.

On the stronger side, suppose \(|S_+|\ge a_0s\). If \(s>C_B\log H\),
sum~\eqref{s1:strong} over the bins meeting \(d(z)>A_s+K_1\log H\)
and add \(\operatorname{pr}^*(\mathcal D_s^c)\le e^{-cs}=O(H^{-B})\)
for large \(C_B\). If \(s\le C_B\log H\), then
\(d_{\rm end}-A_s=\log s+O(1)\) and \(k_e=O(\log H)\).
The upper edge of the band now lies beyond \(d_{\rm end}\).
Each remaining likelihood ratio is at most \(C\) even on \(\mathcal D_s^c\),
so the exponential tail in~\eqref{eq:end}, through~\eqref{s1:prior}
and~\eqref{s1:odds}, gives
\[
 E^*[1_{\mathcal E}\widetilde\Pi(I\mid\boldsymbol{x})]
 \le C\exp\{C'_B\log H-c(d_I-d_{\rm end})\}
 \qquad(d_I>d_{\rm end}).
\]
For large \(K_1\), the bins above the band have
\(d_I-d_{\rm end}\ge(K_1/2)\log H\). Summing the geometric tail gives
\(O(H^{-B})\) and proves~\eqref{s1:wide}.
\end{proof}

\subsection{Risk of the Posterior Mean}\label{sm:risk}

\emph{Risk at the zero coefficients.}
The posterior mean averages the fits before we square them.
Jensen's inequality gives an upper bound on the risk. For a lower
bound we must show that enough posterior mass remains on values of
\(z\) that allow the observed noise to enter the fit. Write
\(\bar h_j=\int h_{z,r}(x_j)\,\mathrm{d}\widetilde\Pi(z,r\mid\boldsymbol{x})\).
For \(|x|\le C_1H^{1/2}\) and \(r\in\mathcal I\),
\eqref{s1:comp} and~\eqref{s1:marg} give
\begin{equation}\label{s1:hcompare}
 \begin{aligned}
 h_{z,r}(x)&\le C\exp[C\{d(\bar z)-d(z)\}_+]h_{\bar z}(x),\\
 h_{z,r}(x)&\ge c_K h_{\bar z}(x)
                  &&(|d(z)-d(\bar z)|\le K).
 \end{aligned}
\end{equation}
Indeed \(\phi_r(x)\asymp\phi(x)\) here, so it suffices to compare
\(g_z/(\phi+g_z)\) at the two values of \(z\).

Fix \(j\in\mathcal N\) and condition on \(x_j\).
Jensen's inequality,~\eqref{s1:hcompare} and the conditional bound
\eqref{s1:weak} yield
\[
 E^*[1_{\mathcal E}\bar h_j^2\mid x_j]
 \lesssim h_{\bar z}(x_j)^2
 \left\{1+\sum_{l\ge\lfloor K_0\rfloor}\exp(Cl-cs e^{c'l})\right\}
 \lesssim h_{\bar z}(x_j)^2 .
\]
We grouped bins by the integer part \(l\) of their distance \(k\).
Outside \(|x_j|\le C_1H^{1/2}\) the left side is zero.
Multiply by \(x_j^2\), integrate and sum over \(j\). By
\eqref{s1:moments} and~\eqref{s1:reference}, the upper bound is
\(CpU_{\bar z}\lesssim s/F_s\) throughout \(\Theta_s\).

For the reverse inequality assume \(|S_+|\ge a_0s\).
Given any \(|x_j|\le C_1H^{1/2}\), independence gives
\(\operatorname{pr}^*(\mathcal E\cap\mathcal D_s\mid x_j)\ge c_0>0\).
Write \(V_K\) for the \(\widetilde\Pi\)-mass outside
\(|d(z)-d(\bar z)|\le K\). By~\eqref{s1:weak} and~\eqref{s1:strong}
we can fix \(K\) so that
\(E^*[1_{\mathcal E\cap\mathcal D_s}V_K\mid x_j]\le c_0/4\).
The lower bound in~\eqref{s1:hcompare} now gives
\[
 E^*[1_{\mathcal E}\bar h_j^2\mid x_j]
 \ge c_K^2 h_{\bar z}(x_j)^2
 E^*[1_{\mathcal E\cap\mathcal D_s}(1-V_K)^2\mid x_j]
 \ge \tfrac12 c_0 c_K^2 h_{\bar z}(x_j)^2 .
\]
Here we used \((1-V_K)^2\ge1-2V_K\).
The interval \([w_{\bar z},w_{\bar z}+1/w_{\bar z}]\) from
Appendix~\ref{sm:moments} lies inside the allowed range for large \(C_1\).
Integration over that interval gives the lower bound. The error from
\eqref{s1:restrict} is negligible since \(s/F_s\gtrsim s/H\). We have proved
\begin{equation}\label{s1:rzero}
 R_0\lesssim s/F_s\quad(\beta^*\in\Theta_s),\qquad
 R_0\asymp s/F_s\quad(|S_+|\ge a_0s).
\end{equation}
The second conclusion only needs a positive probability of
\(\mathcal D_s\). It therefore also applies when \(s\) is bounded and
all signals are at the threshold.

\emph{Worst-case risk, part (i).}
We first bound the amount by which the fit can differ from the data on \(S\).
For \(y_j=x_j^2/(2r)\) put
\[
 D_S(z,r)=\sum_{j\in S}y_j\{1-h_{z,r}(x_j)\}^2 .
\]
On \(\mathcal E\), for every retained \((z,r)\),
\begin{equation}\label{s1:cap}
 y_j\{1-h_{z,r}(x_j)\}^2\le \min\{y_j,d(z)\}+C\log H.
\end{equation}
When \(y_j\le d(z)+C_3\log H\), use \(0\le h_{z,r}\le1\).
Otherwise \(\phi_r(x_j)/g_z(x_j)\le H^{-3}\) for \(|x_j|\le C_2H^{1/2}\)
by~\eqref{s1:g}, with \(C_3\) large.
By~\eqref{s1:prec}, \(1-h_{z,r}(x_j)\lesssim H^{-3}+(1+|x_j|)^{-2}\).
For \(|x_j|>C_2H^{1/2}\) use \(g_z(x_j)\ge n^{-C}\) and choose \(C_2\)
large enough that \(\phi_r(x_j)/g_z(x_j)\le n^{-2}\).
The left side of~\eqref{s1:cap} is then bounded.

Up to and including \(I_\pi\),~\eqref{s1:cap} gives
\(D_S\le s(A_s+C\log H)\). In any bin of stronger shrinkage,
for \(z'\in I_\pi\),
\[
 \log\frac{m_{z,r}(x_j)}{m_{z',r}(x_j)}
 \le A_s+C\log H-y_j\{1-h_{z,r}(x_j)\}^2 .
\]
For \(|x_j|\le C_2H^{1/2}\) the numerator is at most
\(C e^{-\min\{y_j,d(z)\}}\) and the denominator is at least
\(e^{-A_s-C\log H}\). Apply~\eqref{s1:cap}. For larger \(|x_j|\)
the density ratio and the shrinkage loss are both bounded.

Thus on the set \(D_S>s(A_s+C_4\log H)+t\), the total loglikelihood
ratio on \(S\) is at most \(-t-(C_4-C)s\log H\).
Apply~\eqref{s1:odds} with all null coordinates included and \(I'=I_\pi\).
The log prior ratio is at most \(Cs+C\log H\) by~\eqref{s1:prior}.
There are \(O(H)\) bins. Choosing \(C_4\) sufficiently large gives
\[
 E^*[1_{\mathcal E}\widetilde\Pi\{D_S>s(A_s+C_4\log H)+t
                   \mid\boldsymbol{x}\}]\le Ce^{-t/4}\qquad(t\ge0).
\]
Integrating in \(t\) gives
\(E^*[1_{\mathcal E}\int D_S\,\mathrm{d}\widetilde\Pi]\le s(A_s+C_4\log H)+O(1)\).
For the restricted posterior mean \(\widetilde\theta_j=x_j\bar h_j\),
Jensen's inequality and \(x_j^2=2ry_j\) give
\[
 \sum_{j\in S}(\widetilde\theta_j-x_j)^2
 \le 2\int rD_S(z,r)\,\mathrm{d}\widetilde\Pi
 \le 2(1+H^{-6})\int D_S(z,r)\,\mathrm{d}\widetilde\Pi(z,r\mid\boldsymbol{x}).
\]
Take expectations on \(\mathcal E\). The argument following~\eqref{s1:restrict}
bounds the cost of restoring the full posterior and including \(\mathcal E^c\)
by \(o(n^{-2})\). Hence
\(E^*\{\sum_{j\in S}(\hat\theta_j-x_j)^2\}\le2sA_s+O(s\log H)\).
The expected squared norm of the noise on \(S\) is at most \(s\).
The triangle inequality in \(L^2\), \(A_s\ge\eta H\) and
\eqref{s1:rzero} give \(R_n\le2sA_s\{1+o(1)\}\) uniformly.

For the lower bound we may give the estimator the true variance.
This can only reduce the minimax risk.
We use a prior with independent blocks, as in
\citet[Section~5.1]{MukherjeeJohnstone2015Exact}. Their Proposition~7
gives a related bound for a single block under squared error loss.
Placing one signal in each block gives exactly \(s\) signals, even when
\(s\) is bounded. Form \(s\) disjoint blocks of size \(m=\lfloor p/s\rfloor\). Independently
in each block put one positive mean of size
\(\mu=(1-\epsilon)(2\log m)^{1/2}\) at a uniformly chosen position, with
\(0<\epsilon<1\) fixed. Set all other means to zero. This distribution
is supported on \(\Theta_s\) for large \(n\) since
\(\sigma^*\mu/n^{1/2}=o(1)\). If \(v_j\) are the posterior probabilities
of the possible positions within one block, the Bayes risk in that block is
\[
       \mu^2\left\{1-E\left(\sum_j v_j^2\right)\right\}
                 \ge \mu^2\{1-E(\max_j v_j)\}.
\]
The expectation is over the block prior and the observations.
Since \(v_j\propto e^{\mu x_j}\), choosing the largest \(v_j\) amounts
to choosing the largest observation. The probability of a correct
choice is \(E(\max_j v_j)\). Put \(b_m=(1-\epsilon/2)(2\log m)^{1/2}\).
A correct choice requires the signal observation to exceed \(b_m\)
or all other observations to fall below \(b_m\), up to ties of
probability zero. Hence
\[
 E(\max_j v_j)\le\bar\Phi(b_m-\mu)+\exp\{-(m-1)\bar\Phi(b_m)\}=o(1).
\]
Here \(b_m-\mu\to\infty\), and \(m\bar\Phi(b_m)\to\infty\) by the
normal tail bound.
The blocks are independent and the unused observations carry no
information about the positions. Sum the risks, use \(\log m\sim A_s\)
uniformly and let \(\epsilon\downarrow0\). This proves Theorem~\ref{thm:main}(i).

\emph{Signals at or above the threshold.}
We now take \(|S|=s\). Let \(R_j=E^*\{(\hat\theta_j-\theta_j)^2\}\).
The following is a uniform version of~\eqref{eq:Rj}.

\begin{lemma}\label{lem:active}
Suppose \(|S|=s\) and \(|S_+|\ge a_0s\) for fixed \(a_0>0\).
For each \(j\in S_+\) we have
\begin{equation}\label{s1:active}
 R_j-1=2A_s\bar\Phi(u_j)\{1+O(e_H)\}+O(H^{-1}),\qquad
 e_H=\frac{(\log H)^{3/2}}{H^{1/2}}.
\end{equation}
\end{lemma}

The term \(2A_s\bar\Phi(u_j)\) is the approximate loss from shrinking a signal near the threshold to zero, multiplied by the probability that the observation in the signal direction falls below the threshold. We need an additive error of order
\(H^{-1}\). An error of order \(H^{-1/2}\) per signal could hide the contribution of the null coordinates when \(F_s\) is large.

\begin{proof}[Proof of Lemma~\ref{lem:active}]
First restrict the posterior to \(\mathcal B_n\) in~\eqref{s1:wide},
with \(B=4\), in addition to the restrictions in~\eqref{s1:restrict}.
On \(\mathcal E\), \(|x_j|\{1-h_{z,r}(x_j)\}\lesssim H^{1/2}\) over
the whole regular range by~\eqref{s1:cap}. Both before and after the
additional restriction the estimation error is \(O(H^{1/2})\), and
the difference between the fits is at most \(CH^{1/2}\) times the
removed mass. Thus the change in \(R_j\) is \(O(H^{-3})+o(n^{-2})\).
The restricted region has positive prior mass by~\eqref{s1:reference}.

By symmetry take \(X=Y_j=\mu+Z\), where \(\mu=\mu_j\), \(Z\sim N(0,1)\)
and \(u=\mu-\rho_s\). Hold the other observations fixed and write
\(x-b(x)\) for the restricted posterior mean in the direction of the
signal when \(X=x\). Let \(E_x\) and \(\operatorname{cov}_x\) refer
to the restricted posterior of \((z,r,W_j)\) at this value of \(x\).
Only the factor \(\phi_{1/Q}(x)\), with \(Q=(r+W_j^2)^{-1}\), depends
on \(x\) in the unnormalized posterior. Thus
\begin{equation}\label{s1:bprime}
 b(x)=xE_x(rQ),\qquad
 b'(x)=E_x(rQ)-x^2\operatorname{cov}_x(rQ,Q).
\end{equation}
Both \(r\) and \(Q\) are bounded, which justifies differentiation.
The covariance accounts for the change in the posterior weights
of \(z\) and \(r\) as \(x\) varies.

Put \(w=C_5\log H/\rho_s\), and take \(U=C_6n^{1/2}\) so large
that \(U-\mu\ge n^{1/2}\) uniformly. For sufficiently large fixed
\(C_5\), uniformly in the other observations,
\begin{equation}\label{s1:edge}
\begin{aligned}
 |b(x)-x|&\le C|x|H^{-5}
      &&(|x|\le\rho_s-w),\\
 |b(x)|&\le C/|x|,\qquad |b'(x)|\le C/x^2
      &&(\rho_s+w\le|x|\le U).
\end{aligned}
\end{equation}
In fact, for \(z\in\mathcal B_n\), \(d(z)=A_s+O(\log H)\).
Since \(\rho_sw=C_5\log H\) and \(H|r-1|=o(1)\),
\eqref{s1:g} gives \(g_z/\phi_r\le H^{-5}\) below the lower cutoff
in absolute value and \(\phi_r/g_z\le H^{-6}\) from the upper cutoff
up to \(C_2H^{1/2}\). Beyond \(C_2H^{1/2}\) use~\eqref{s1:g} with
large \(C_2\) to get \(\phi_r/g_z\le(1+|x|)^{-8}\) up to \(U\).
The first line of~\eqref{s1:edge} follows from~\eqref{s1:marg}.
For the second line divide~\eqref{s1:prec} by \(m_{z,r}\) and average
over \(z,r\). This gives \(E_x(Q^k)\lesssim |x|^{-2k}\) for
\(k=1,\ldots,4\). Apply~\eqref{s1:bprime}.

The excess over the unit risk of \(X\) is the expectation of
\(G=b(X)^2-2Zb(X)\). We compare the posterior mean with a one-sided
hard threshold, as in \citet[Proposition~5]{Han2026HigherOrder}. Here we
need an error bound uniform over \(\mu\ge\rho_s\) in the parameter
range of the theorem after averaging over both \(z\) and \(r\).
If the fit were zero below \(\rho_s\) and equal
to \(X\) above it, this expectation would be
\begin{equation}\label{s1:ideal}
 E[(\mu^2-Z^2)1_{\{X\le\rho_s\}}]
       =(\mu^2-1)\bar\Phi(u)-u\phi(u).
\end{equation}
We bound the error of this approximation in three regions.

For \(|X|\le\rho_s-w\), replacing \(b(X)\) by \(X\) in \(G\)
costs \(O(H^{-4})\) in expectation by~\eqref{s1:edge}.
The part \(X<-\rho_s+w\) costs \(o(H^{-1})\) for both expressions.
Indeed \(|b(X)|\le|X|\) and the tail starts at distance
\(\mu+\rho_s-w\) from the mean. The part \(X>U\) is exponentially small.

For \(l=\rho_s+w\le X\le U\), \(b(X)^2=O(H^{-1})\).
For the cross term, integrate by parts with the other observations
held fixed. This gives
\[
 E[Zb(X)1_{\{l\le X\le U\}}\mid\boldsymbol{x}_{-j}]
  =b(l)\phi(l-\mu)-b(U)\phi(U-\mu)
                +\int_l^U b'(x)\phi(x-\mu)\,\mathrm{d}x .
\]
By~\eqref{s1:edge} this is \(O\{H^{-1}+H^{-1/2}\phi(u-w)\}\).
The derivative bound is what makes the integrated term \(O(H^{-1})\).

It remains to control the strip \(|X-\rho_s|\le w\).
For \(0\le u=O\{(\log H)^{1/2}\}\), we have \(uw=o(1)\) and
\(\phi(u)/\bar\Phi(u)\lesssim1+u\). The strip probability is therefore
at most \(Cw\phi(u)\lesssim w(1+u)\bar\Phi(u)\lesssim e_H\bar\Phi(u)\).
For \(0\le u\le(6\log H)^{1/2}\), both integrands are \(O(H)\)
there. The boundary term \mbox{\(H^{-1/2}\phi(u-w)\)} is also
\(O\{e_H H\bar\Phi(u)\}\). In~\eqref{s1:ideal},
\(\mu^2=2A_s\{1+O(e_H)\}\) and
\(1+u\phi(u)/\bar\Phi(u)=O(\log H)\).
For \(u>(6\log H)^{1/2}\), the whole region \(X\le l\) contributes
\(o(H^{-1})\) in absolute expectation. To see this, integrate
\(C(H+u^2+Z^2)\) over \(Z\le-u+w\). The boundary term and
\(H\bar\Phi(u)\) are \(o(H^{-1})\) as well.
Combining the bounds proves~\eqref{s1:active}.
\end{proof}

\emph{Signals below the threshold.}
Let \(S_-=S\setminus S_+\). For \(j\in S_-\) we have
\begin{equation}\label{s1:below}
 |R_j-1|\le C(1+\mu_j^2)\le C'w_j\bar\Phi(u_j)
\end{equation}
because \(|\hat\theta_j|\le|x_j|\) and \(\bar\Phi(u_j)\ge1/2\).
For a lower bound, retain only \(d(z)\ge A_s-K_1\log H\)
within the regular range and \(r\in\mathcal I\).
The one-sided version of~\eqref{s1:wide} costs \(o(H^{-1})\) in risk
without any condition on \(|S_+|\). The first line of~\eqref{s1:edge}
still holds since it uses only this lower bound on \(d(z)\).

If \(\mu_j\le\rho_s/2\), the probability of \(|x_j|>\rho_s-w\)
is at most \(Ce^{-cH}\). On the complement the fit has absolute value
at most \(C|x_j|H^{-5}\). Cauchy--Schwarz on the tail gives
\(R_j=\mu_j^2+o(H^{-1})\) uniformly.
If \(\rho_s/2<\mu_j<\rho_s\), the event
\(-2\le Y_j-\mu_j\le-1\) has a fixed positive probability.
There \(|x_j|\le\rho_s-w\) for large \(n\), so the fit is \(o(1)\)
and \(R_j\ge c\mu_j^2\). In both ranges, for any fixed \(\delta_{\min}>0\),
\begin{equation}\label{s1:belowlo}
 R_j-1\ge c_{\delta_{\min}}w_j\bar\Phi(u_j)\ge c_{\delta_{\min}}/2
       \qquad(j\in S_-,\ \mu_j\ge1+\delta_{\min}).
\end{equation}
The first range also explains the role of the lower bound in part (iii).
For a unit signal, the risk of shrinking to zero is already one.
For example, let half the signals have magnitude one and the other half
magnitude \(2\rho_s\). The first group has risk \(1+o(H^{-1})\) per signal
and the second has risk \(1+O(H^{-1})\) by~\eqref{s1:active}. Hence
\(R_n/s\to1\) if \(F_s\to\infty\), by~\eqref{s1:rzero}, although
\(M_n/s=\bar\Phi(1-\rho_s)/2+A_s\bar\Phi(\rho_s)\to1/2\).

\emph{Combining the risk bounds.}
Write \(M_+\) and \(M_-\) for the sums in~\eqref{eq:Mn} over \(S_+\) and \(S_-\).
If \(|S_+|\ge a_0s\),~\eqref{s1:active} gives
\[
 \sum_{j\in S_+}(R_j-1)=M_++O(e_HM_++s/H).
\]
When \(S_-=\varnothing\), we have \(M_+=M_n\) and
\(s/H=o(s/F_s)\) by~\eqref{s1:qs}. Thus
\[
 R_0\asymp s/F_s,\qquad
 R_n=s+R_0+M_n+o(s/F_s+M_n).
\]
The second bound in~\eqref{s1:rzero} gives the first assertion of part (ii).
The expansion above proves~\eqref{eq:expansion}, the second assertion,
even when \(M_n/s\) diverges.
Allowing signals in \(S_-\) and using~\eqref{s1:below} gives
\begin{equation}\label{s1:rs}
            R_S=s+O(M_n+s/H)\qquad (|S_+|\ge a_0s).
\end{equation}
This proves the signal risk assertion of part (iv).
Each index in \(S_-\) adds at least \(1/2\) to \(M_n\).
Thus \(M_n=o(s)\) implies \(|S_-|=o(s)\), and if also \(F_s\to\infty\)
we obtain \(R_n/s\to1\). This proves sufficiency in part (iii).

For necessity suppose \(\min_{j\in S}\mu_j\ge1+\delta_{\min}\) and
\(R_n/s\to1\). If \(|S_+|/s\to0\) on some subsequence, the risk
on \(S_-\) alone is at least \((1+c_{\delta_{\min}}/2)|S_-|\) by
\eqref{s1:belowlo}, a contradiction. Hence \(\liminf |S_+|/s>0\).
By~\eqref{s1:rzero},~\eqref{s1:active} and~\eqref{s1:belowlo},
\[
 R_n-s\ge cs/F_s+(1-Ce_H)M_++c_{\delta_{\min}}M_--Cs/H .
\]
Divide by \(s\). Since \(e_H\to0\), both \(1/F_s\) and \(M_n/s\)
must tend to zero. This proves part (iii).

\subsection{Inference on the Error Variance and Proof of Corollary~\ref*{cor:two}}\label{sm:variance}

We now assume \(M_n=O(s)\) and \(|S_+|\ge a_0s\), as in part (iv).
The efficiency criterion~\eqref{eq:efficient} is a Bernstein--von Mises
statement for the error variance. For background on such limits for
functionals, see \citet[Chapter~5]{Castillo2024Bayesian} and
\citet[Section~12.3]{GhosalVanderVaart2017Fundamentals}.
At fixed \(z\), the posterior of \(r\) can have the oracle spread while
its centre lies below the oracle centre. We first quantify this downward
shift and then show why averaging over \(z\) cannot cancel it when it
is of the same order as the posterior standard deviation or larger.

\emph{The score at a zero coefficient.}
Let \(f(x)=xh_z(x)\) and let \(V(x)\) be the posterior variance of
the mean coordinate given \(x,z\) and \(r=1\). At unit noise variance,
the normal posterior moment formulae of \citet[equation~(2.8)]{Efron2011Tweedie}
give \(f'(x)=V(x)\). Indeed, differentiating the posterior mean with
respect to \(x\) gives the posterior covariance of \(\vartheta\) and
\(\vartheta-x\), where \(\vartheta\) denotes the mean coordinate.
Differentiating in \(r\) instead gives the one-coordinate version of
the variance score in \citet[Proposition~3.1]{FinocchioSchmidtHieber2020Variance},
\[
  2\left.\partial_r\log m_{z,r}(x)\right|_{r=1}
        =\{x-f(x)\}^2+V(x)-1 .
\]
The prior on \(\vartheta\) is independent of \(r\), so only the
normal likelihood is differentiated. Its derivatives in a neighbourhood
of \(r=1\) are bounded by integrable functions of \(\vartheta\)
for fixed \(x\).

Subtract the pure noise score \((x^2-1)/2\).
By Stein's identity \citep[Lemma~1]{Stein1981Estimation},
\(E_0\{V(Z)\}=E_0\{f'(Z)\}=E_0\{Zf(Z)\}\).
The boundary term vanishes since \(|f(x)|\le |x|\).
For a related calculation at a null coordinate, see
\citet[proof of Lemma~B.4]{Han2026HigherOrder}. It follows that
\begin{equation}\label{s1:shift}
 \begin{aligned}
 \left.E_0\{\partial_r\log\lambda_{z,r}(Z)\}\right|_{r=1}
  &=\tfrac12 E_0\{f(Z)^2-Zf(Z)\}\\
  &=-\tfrac12 E_0[Z^2h_z(Z)\{1-h_z(Z)\}] .
 \end{aligned}
\end{equation}
Together with~\eqref{s1:moments}, this proves~\eqref{eq:moments}. The shift in the expected score is negative for every regular \(z\).
By~\eqref{s1:moments} its magnitude is of order \(H U_z\).
In the reference bin, summing over the \(N\sim p\) null coordinates therefore
gives a shift in the expected score of order \(sH/F_s\). The random part of the oracle
score has standard deviation of order \(n^{1/2}\). We next check
that the other terms do not change this comparison.

\emph{The score and curvature of the full likelihood.}
The marginal loglikelihood \(\ell_z(r)\) is the sum of
\(\log m_{z,r}(x_j)\) over \(j\le p\) and \(\log\phi_r(x_i)\) over \(i>p\).
For fixed \(K\) put
\[
 \mathcal C_K=\{z:|d(z)-d(\bar z)|\le K\},\qquad
 B_{n,z}=\frac{N}{(2n)^{1/2}}\,
          E_0[Z^2h_z(Z)\{1-h_z(Z)\}] .
\]
Thus \(B_{n,z}=B_q/(n/2)^{1/2}\), where \(B_q\) is the magnitude of the shift in the expected score
in~Section~\ref{sec:mechanism} at \(q=pe^{-d(z)}\). We claim, uniformly for \(z\in\mathcal C_K\), that
\begin{align}
 \frac{\ell_z'(1)}{(n/2)^{1/2}}&=Z_{\rm or}-B_{n,z}
                 +o_{\mathrm p}(1)+O_{\mathrm p}(s/n^{1/2}), \label{s1:score}\\
 \sup_{r\in\mathcal I}\left|n^{-1}\ell_z''(r)+\tfrac12\right|
                    &=o_{\mathrm p}(1). \label{s1:curv}
\end{align}
For large \(n\) this entire band is regular by~\eqref{s1:reference}.
The pure normal terms for \(i\notin S\) give exactly \(Z_{\rm or}\)
in~\eqref{s1:score}. Their second derivatives are
\(1/(2r^2)-Z_i^2/r^3\), so the law of large numbers and \(s=o(n)\)
give their contribution \(-1/2+o_{\mathrm p}(1)\) after division by \(n\),
uniformly on \(\mathcal I\).

For the corrections at \(j\in\mathcal N\), the first and second
derivatives of the component log density are
\(D_1=(x^2Q^2-Q)/2\) and \(D_2=Q^2/2-x^2Q^3\), respectively,
where \(Q=(r+W^2)^{-1}\).
The first derivative of the log mixture is the conditional mean of
\(D_1\) given \(x,z,r\). By the observed information identity of
\citet[equation~(3.2)]{Louis1982Finding}, the second derivative is the
conditional mean of \(D_2\) plus the conditional variance of \(D_1\). In each case subtract the value
at \(W=0\). The identity \(1/r-Q=u_r(W)/r\) and \(0\le u_r\le1\)
give
\begin{equation}\label{s1:derivs}
 |\partial_r^k\log\lambda_{z,r}(x)|
        \lesssim (1+|x|^{2k})h_{z,r}(x),\qquad k=1,2 .
\end{equation}
For the variance term use the conditional second moment of
\(D_1-D_1|_{W=0}\) as an upper bound.

For every fixed \(x\), \(\sup_{z\in\mathcal C_K,r\in\mathcal I}
h_{z,r}(x)\to0\) by~\eqref{s1:marg}.
Dominated convergence in~\eqref{s1:derivs} now gives two bounds.
For each \(z\) the centred sum of the first derivatives at \(r=1\)
has variance \(o(n)\), uniformly in \(z\). The sum over the null coordinates of
the expected suprema of the absolute second derivatives is \(o(n)\).
By~\eqref{s1:shift} the mean of the first sum before centring,
divided by \((n/2)^{1/2}\), is \(-B_{n,z}\).

To pass from a variance bound at each \(z\) to a bound on the supremum
of the centred sum, note first that \(\mathcal C_K\) contains only a
bounded number of possible values of \(L\) for the normal product prior. For the two continuous models,
\(|\dot P_z|\le CP_z\) as in~Appendix~\ref{sm:location}.
Differentiate the conditional mean of \(D_1-D_1|_{W=0}\) in \(z\).
The quotient rule and the same bound on the mixing measure give
\[
 |\partial_z\partial_r\log\lambda_{z,r}(x)|
                 \lesssim (1+x^2)h_{z,r}(x).
\]
Thus the derivative of the centred sum also has variance \(o(n)\),
uniformly over this bounded interval. The expected supremum of the
absolute centred sum is bounded by its expected absolute value at
one endpoint plus the integral of the expected absolute derivative.
Cauchy--Schwarz gives \(o(n^{1/2})\). This proves the required
uniformity for the null coordinates.

We next bound the contribution from the signals. A bound of order \(H\) per signal would allow a score as large as
\(sH\), which could obscure the shift in the expected score of order \(sH/F_s\) at null coordinates. For
\(\rho_s+w\le |x_j|\le U\), with \(w,U\) as in~\eqref{s1:edge}, the
proof of that bound gives
\(E(Q^k\mid x_j,z,r)\lesssim |x_j|^{-2k}\) for \(k=1,\ldots,4\),
uniformly on \(\mathcal C_K\times\mathcal I\).
The formulae for \(D_1,D_2\) then bound both derivatives of
\(\log m_{z,r}(x_j)\) by a constant. For \(|x_j|<\rho_s+w\), the
bounds are \(CH\) and \(CH^2\), since \(Q\) is bounded.

Among \(j\in S_+\), the expected number with \(|x_j|<\rho_s+w\)
is at most
\[
 \sum_{j\in S_+}\bar\Phi(u_j-w)
       \le C\sum_{j\in S_+}\bar\Phi(u_j)+O(sH^{-3})
       =O(s/H).
\]
For \(u_j\le(6\log H)^{1/2}\) use the strip probability in the proof
of~\eqref{s1:active}. For larger \(u_j\) use the normal tail bound.
The last equality uses \(M_+\le M_n=O(s)\) and \(A_s\ge\eta H\).
On \(S_-\) the sum of the absolute scores is bounded by
\(C\sum_{j\in S_-}(1+x_j^2)\), whose expectation is \(O(M_-)\) by~\eqref{eq:Mn}.
Hence the whole signal score is \(O_{\mathrm p}(s)\) by Markov's inequality.
On \(\mathcal E\) the signal contribution to the second derivative
is at most \(CsH^2=o(n)\). This proves~\eqref{s1:score} and
\eqref{s1:curv}.

\emph{The conditional normal approximation.}
The magnitude of the shift in the normalized expected score is of order
\begin{equation}\label{s1:shiftorder}
 B_*=\frac{sH}{n^{1/2} F_s},\qquad
 c_K B_*\le B_{n,z}\le C_K B_*,\qquad
 s/n^{1/2}=o(B_*).
\end{equation}
The inequalities follow from~\eqref{s1:moments} and
\eqref{s1:reference}, since \(U_z\asymp U_{\bar z}\) in this band.
The last relation follows from \(F_s=o(H)\).
In particular \(\sup_{z\in\mathcal C_K}|\ell_z'(1)|=o_{\mathrm p}(nH^{-6})\)
by \(s\le n^{1-\eta}\). By~\eqref{s1:curv}, with probability tending
to one the score has a unique zero \(\hat r_z\) in \(\mathcal I\)
for every \(z\in\mathcal C_K\). The distance from one is
\(o_{\mathrm p}(H^{-6})\) uniformly. To locate this zero, the mean value
theorem gives, for some \(\tilde r_z\) between one and \(\hat r_z\),
\[
 (n/2)^{1/2}\,(\hat r_z-1)=
 \frac{\ell_z'(1)}{(n/2)^{1/2}}\left\{-\frac{2\ell_z''(\tilde r_z)}{n}\right\}^{-1}.
\]
The term in braces tends to one uniformly in probability.
Substituting~\eqref{s1:score} and~\eqref{s1:shiftorder} gives
\begin{equation}\label{s1:centre}
 (n/2)^{1/2}\,(\hat r_z-1)
       =Z_{\rm or}-B_{n,z}+o_{\mathrm p}(1+B_*)
       \qquad(z\in\mathcal C_K).
\end{equation}
Here we used \(Z_{\rm or}=O_{\mathrm p}(1)\). Keeping the error relative to
\(1+B_*\) allows \(B_*\) to diverge.

Condition on \(z\) and \(r\in\mathcal I\) and put
\(t=(n/2)^{1/2}\,(r-\hat r_z)\). Taylor's formula and
\eqref{s1:curv} give
\[
 \ell_z(\hat r_z+t(2/n)^{1/2})-\ell_z(\hat r_z)
          =-t^2/2+o_{\mathrm p}(1)
\]
uniformly for bounded \(t\) and \(z\in\mathcal C_K\).
With probability tending to one the left side is at most \(-t^2/4\)
throughout the transformed interval. Both endpoints recede to infinity
in absolute value, and the ratio of the prior density at \(r\) to
that at \(\hat r_z\) tends uniformly to one. Integrate first on a
bounded interval and then use the envelope \(Ce^{-t^2/4}\) for the
tails. After normalization this gives
\begin{equation}\label{s1:normal}
 \sup_{z\in\mathcal C_K}
 \left\|\mathcal L(t\mid\boldsymbol{x},z,r\in\mathcal I)
                           -N(0,1)\right\|_{\rm TV}=o_{\mathrm p}(1).
\end{equation}

\emph{Averaging over shrinkage, part (iv).}
By~\eqref{s1:restrict},~\eqref{s1:weak} and~\eqref{s1:strong}, and
since \(\operatorname{pr}^*(\mathcal D_s)\to1\),
\[
 \lim_{K\to\infty}\limsup_{n\to\infty}
 E^*[\Pi\{(z,r)\notin\mathcal C_K\times\mathcal I\mid\boldsymbol{x}\}]=0 .
\]
If \(B_*\to0\), the centres in~\eqref{s1:centre} differ from
\(Z_{\rm or}\) by \(o_{\mathrm p}(1)\) uniformly on each fixed band.
By~\eqref{s1:normal} the conditional distances in~\eqref{eq:efficient} tend to zero
there. Total variation distance to a fixed law is bounded by the
average of the conditional distances. The mass outside the band adds
at most its own weight, so~\eqref{eq:efficient} follows.

Conversely, suppose \(B_*\ge b_*>0\) along a subsequence.
We compare distribution functions at the oracle centre. For each
fixed \(K\),~\eqref{s1:shiftorder} and~\eqref{s1:centre} place the
conditional centres at least \(c_Kb_*/2\) below \(Z_{\rm or}\), with
probability tending to one. This holds even if \(B_*\) diverges.
Write \(G_z\) for the conditional distribution function of
\((n/2)^{1/2}(r-1)\) given \(\boldsymbol{x},z,r\in\mathcal I\).
By~\eqref{s1:normal}, for some \(\epsilon_K>0\),
\[
       \inf_{z\in\mathcal C_K} G_z(Z_{\rm or})
                        \ge \tfrac12+\epsilon_K
\]
with probability tending to one.

The lower bound \(\epsilon_K\) may decrease as the band widens. We
therefore use two bands. The first fixes a positive gap in the distribution function on a set
of substantial posterior mass. The second controls how much the rest
of the posterior can offset that gap.

Write \(p_K=\Pi(\mathcal C_K\times\mathcal I\mid\boldsymbol{x})\).
Choose \(K\) so that \(p_K\ge3/4\) with probability at least \(3/4\)
for all large \(n\). With \(\epsilon_K\) now fixed, choose \(K'>K\)
so that \(1-p_{K'}\le\epsilon_K/4\) with probability at least \(7/8\).
Both choices follow from the expected mass bound above and Markov's
inequality. On the wider band the same sign of the displacement gives
\(G_z(Z_{\rm or})\ge1/2-o_{\mathrm p}(1)\) uniformly.

Let \(G\) be the full posterior distribution function of
\((n/2)^{1/2}(r-1)\). Averaging over the inner band and the part of
the wider band outside it gives
\[
 G(Z_{\rm or})-\tfrac12
 \ge p_K\epsilon_K-\tfrac12(1-p_{K'})-o_{\mathrm p}(1).
\]
The two mass bounds hold together with probability at least \(5/8\).
Hence \(G(Z_{\rm or})>1/2+\epsilon_K/4\) with probability bounded
away from zero. The target normal distribution assigns probability
\(1/2\) to the same half-line. This contradicts~\eqref{eq:efficient}, proving necessity
in~\eqref{eq:variance} and completing the proof of Theorem~\ref{thm:main}.

\emph{Proof of Corollary~\ref{cor:two}.}
If \(M_n=o(s)\), then \(|S_-|\le2M_n=o(s)\). Hence part (iv) applies.
The signal risk satisfies \(R_S=s+o(s)\) by~\eqref{s1:rs}. It follows
from \(R_n=R_S+R_0\) that \(R_n/s=1+R_0/s+o(1)\).
This gives the first equivalence in~\eqref{eq:two}. For the second, put
\(\svar=n^{1/2}/H\). By~\eqref{s1:rzero},
\(R_0/\svar\asymp sH/(n^{1/2}F_s)=B_*\).
Thus~\eqref{eq:variance} says that~\eqref{eq:efficient} holds exactly when \(R_0=o(\svar)\).
Since \(R_0/s\asymp1/F_s\), both conditions hold exactly when
\[
       \frac{1}{F_s}+\frac{s}{\svar F_s}=\frac{1+s/\svar}{F_s}\longrightarrow0.
\]
Equivalently, \(F_s/(1+s/\svar)\to\infty\).
If \(s=o(\svar)\), attaining the oracle risk implies efficient inference.
If \(s\asymp \svar\), the two conditions are equivalent.
If \(\svar=o(s)\), efficient inference implies attainment of the oracle risk.
Finally, if \(M_n=o(s/F_s)\), then
\(R_S-s=O(M_n+s/H)=o(s/F_s)\) by~\eqref{s1:qs} and~\eqref{s1:rs}.
Since \(R_0\asymp s/F_s\), we obtain \mbox{\(R_n-s\sim R_0\)}.
This allows \(R_n-s\) to replace \(R_0\) in both comparisons in~\eqref{eq:two}.

\leavevmode\phantomsection\label{prf:residual}\emph{Variance estimation from the residual directions (Proposition~\ref{prop:residual}).}
Suppose \(p=o(n)\). Write \(P_X=XX^{\T}/n\) for the
orthogonal projection onto the column space of \(X\). Only the last
\(n-p\) coordinates in the rotated basis of Section~\ref{sec:criteria} enter the
residual mean square \mbox{\(\hat v_\perp=\|(I_n-P_X)Y\|^2/(n-p)\)}.
Put \(Z_\perp=(2n)^{-1/2}\sum_{i>p}(Z_i^2-1)\). Then
\[
 (n/2)^{1/2}(\hat v_\perp/v^*-1)=\frac{n}{n-p}Z_\perp,\qquad
 \operatorname{var}(Z_{\rm or}-Z_\perp)=\frac{p-s}{n}\longrightarrow0 .
\]
Indeed, the difference contains only the \(p-s\) zero coefficients
in the column space. Their centred squares are independent with
variance two. Since \(n/(n-p)\to1\) and \(Z_\perp=O_{\mathrm p}(1)\), the
normalized residual mean square is \(Z_{\rm or}+o_{\mathrm p}(1)\), the
same first-order fluctuation as for the oracle based on all \(n-s\)
noise coordinates. Yet if \(M_n=o(s)\), \(s\asymp \svar\) and
\(F_s\) stays bounded, \(R_0\asymp \svar\). Thus the marginal variance posterior
fails~\eqref{eq:efficient} by~\eqref{eq:two}.
% further-results.tex
\Needspace{10\baselineskip}
\section{Hyperprior Choice and Signal Strength}\label{sm:further}

\subsection{Hyperprior Probabilities, Mixing and Attainability}\label{sm:hyperprior}

For Table~\ref{tab:hyperpriors} and equations~\eqref{eq:criteria} and~\eqref{eq:both}, take \(|S|=s\),
\(M_n=o(s)\), \(H=\log n\) and \(\svar=n^{1/2}/H\).
Theorem~\ref{thm:main}(iv) and Corollary~\ref{cor:two} reduce the comparison of hyperpriors
to finding the order of \(F_s\). With \(D_{\rm TV}\) as in~\eqref{eq:efficient},
\begin{equation}\label{s2:goals}
 \frac{R_0}{s}\asymp\frac{1}{F_s},\qquad
 \frac{R_n}{s}\to1\ \Longleftrightarrow\ F_s\to\infty,\qquad
 D_{\rm TV}\xrightarrow{\mathrm{pr}^*}0\ \Longleftrightarrow\ s=o(\svar F_s).
\end{equation}

\emph{Where to evaluate the penalty.}
Let \(T=sH^{\gamma_s}\) be the solution of~\eqref{eq:balance} without a
penalty. In general \(T=F_sq_s\) and \(\psi_n(q_s)/s=1-1/F_s\).
Applying~\eqref{eq:growth} with \(t=F_s\ge1\) gives
\begin{equation}\label{s2:test}
 c F_s^{a_-}(1-1/F_s)
 \le \frac{\psi_n(T)}{s}
 \le C F_s^{a_+}(1-1/F_s).
\end{equation}
If \(F_s\to\infty\), the lower bound in~\eqref{s2:test} diverges.
Along any subsequence with bounded \(F_s\), the upper bound stays
bounded. This proves the first equivalence in~\eqref{eq:criteria}.
The second follows from~\eqref{s2:goals}. In particular,
\(\psi_n(T)\asymp s\) leaves \(R_0\asymp s\).

\emph{The first six rows of Table~\ref{tab:hyperpriors}.}
In checking~\eqref{eq:bins}--\eqref{eq:end} we absorb common factors
into \(a_n\). Each product bin in~\eqref{eq:linear} contains one value of \(L\),
so \(b_I=1\) and \(\psi_n(q)=c_nq\). The prior ends at \(L_e=O(H)\),
where it has its largest mass, at least \(1/L_e\).

For the horseshoe, \(d=-\log\tau\) has density proportional to
\[
           \frac{e^{-d}}{1+e^{-2d}}\exp(-c_np e^{-d}).
\]
On each bin, \(pe^{-d}\asymp q_I\), the bin length is between one
and two, and \(1+e^{-2d}\asymp1\). Thus~\eqref{eq:bins} holds with
\(b_I=q_I\) and \(\psi_n(q)=c_nq\). The unnormalized mass of the last
bin is of order \(p^{-1}\). The mass beyond \(\log p+t\) is at most
\(p^{-1}e^{-t}\), and the full integral is bounded above by its value
at \(c_n=0\). This proves both bounds in~\eqref{eq:end}.

For the slab, a \({\rm Beta}(a,1+c_np)\) prior on \(\tau\), with
fixed \(a>0\), gives a density proportional to
\(e^{-ad}(1-e^{-d})^{c_np}\) on \(d>0\). On the bins,
\(e^{-d}\le-\log(1-e^{-d})\le2e^{-d}\) for large \(n\).
Hence \(b_I=q_I^a\) and the penalty is again \(c_nq\).
The unnormalized mass of the last bin is of order \(p^{-a}\), the
mass beyond \(\log p+t\) is at most \(p^{-a}e^{-at}/a\), and the
full integral is at most \(1/a\). The uniform law has \(a=1,c_n=0\).
All these choices of \(b_I\) satisfy~\eqref{eq:tilt} with \(\omega=0\), and
\(0\le c_n\le C_0\) ensures~\eqref{eq:growth}.

For all three families,~\eqref{eq:balance} gives \(F_s=1+c_nH^{\gamma_s}\),
where \(\gamma_s=\alpha(b_s)\) for the product prior and \(\gamma_s=1/2\) otherwise.
Substitution in~\eqref{s2:goals} gives the first six rows, including \(c_n=0\).
For the product prior, the penalty shifts the centre in~\eqref{eq:depth} by
\((\log F_s)/j_s=O(\log H)\) relative to the uniform prior, yet
changes the risk at null coordinates from order \(s\) to order \(s/F_s\).

\emph{Comparing penalties at the same sparsity.}
Take \(p=n\), \(0<\eta<1/2\) and \(s\asymp(n/H)^{1/2}\).
Then \(s/\svar\asymp H^{1/2}\). For the product prior, \(A_s/H\to1/2\),
so \(\gamma_s\) tends to a limit strictly between \(1/2\) and one.
For a fixed \(c_n=c>0\), all three families have \(F_s\to\infty\).
The ratio \(F_s/H^{1/2}=H^{-1/2}+cH^{\gamma_s-1/2}\) tends to infinity for the normal product prior and to \(c\) for the horseshoe and the slab.
For the product prior, reducing the coefficient to \(c_n=H^{-1/2}\) gives
\[
 F_s=1+H^{\gamma_s-1/2}\to\infty,\qquad
 \frac{F_s}{H^{1/2}}=H^{-1/2}+H^{\gamma_s-1}\to0 .
\]
By~\eqref{s2:goals}, the posterior mean still attains the oracle risk, while inference is inefficient.

\emph{Mixing over the penalty.}
Equation~\eqref{eq:mixture} averages the normalized prior probabilities for the number of scale factors
over \mbox{\(c\sim G_{\rm mix}\)}. For small \(c\) many values of \(L\) have comparable weights.
Specifically, uniformly for \(0<c\le1\),
\begin{equation}\label{s2:normaliser}
 Z(c)=\sum_{\ell=1}^{L_e}e^{-cQ_\ell}
      \asymp 1+\min\{H,\log(1/c)\}.
\end{equation}
On \(d(\ell)\ge\delta H\) the increments of \(d\) are bounded above and
away from zero by Appendix~\ref{sm:moments}. Thus the number of such values of \(\ell\) with \(cQ_\ell\le1\), including \(L_e\), has order
\(1+\min\{\log p-\delta H,\log(1/c)\}\). Each contributes at least
\(e^{-1}\). This proves the lower bound since
\(\log p-\delta H\asymp H\) for \(p\ge n^\eta\).

For \(c\le n^{-\eta/2}\), \(Z(c)\le L_e=O(H)\) suffices for the
upper bound. Otherwise values of \(\ell\) with \mbox{\(d(\ell)<\delta H\)} have
\(cQ_\ell\ge n^{\eta/2-\delta}\), so their total contribution is
\(o(1)\). On the remaining bins \(cQ_\ell\) increases at least geometrically
as \(\ell\) decreases. Hence the weights with \(cQ_\ell>1\)
sum to at most \(C\sum_{k\ge0}\exp(-c_0e^{c_1k})<\infty\).
This proves~\eqref{s2:normaliser}.

For \(G_{\rm mix}={\rm Beta}(a,1)\), \(0<a<1\), put \(q=Q_\ell\).
The substitution \(u=cq\) in~\eqref{eq:mixture} gives
\begin{equation}\label{s2:beta}
 \pi_n(\ell)=a q^{-a}\int_0^q
                 \frac{u^{a-1}e^{-u}}{Z(u/q)}\,\mathrm{d}u .
\end{equation}
For \(q>2\) and \(0<u\le q^{1/2}\),~\eqref{s2:normaliser} gives
\(Z(u/q)\gtrsim1+\log q\), since \(q\le n\).
On \(1/2\le u\le1\) we also have the reverse bound. For \(u>q^{1/2}\)
use \(Z(u/q)\ge e^{-1}\) and the exponential tail of the integrand.
Thus the integral in~\eqref{s2:beta} has order \(1/(1+\log q)\). For \(q\le2\) on
the bins, \(q\asymp1\) and integration over \(1/2\le c\le1\) gives
a fixed positive lower bound on the mass. This proves~\eqref{eq:mixorder}.

The mixing probability near zero supplies \(q^{-a}\), and normalization
supplies the logarithm. Take \(b_I=q_I^{-a}/(1+\log_+q_I)\) and
\(\psi_n=0\). For \(t=q_I/q_{I'}\ge1\),
\[
       \frac{t^{-a}}{1+\log t}\le\frac{b_I}{b_{I'}}\le t^{-a}.
\]
For \(a<\omega<1\), we have \(1+\log t\lesssim t^{\omega-a}\),
which proves~\eqref{eq:tilt}. The prior ends at \(L_e\) and assigns it mass bounded away from zero. We obtain \(F_s=1\), which gives
the penultimate row. The posterior mean attains the oracle risk for every fixed \(c>0\), but the
mixture leaves \(R_0\asymp s\). Theorem~\ref{thm:main}(i) still applies.

Now let \(G_{\rm mix}\) be supported on \([c_-,c_+]\subset(0,\infty)\).
The term at \(L_e\) gives \(Z(c)\ge e^{-c_+}\). By monotonicity and
\eqref{s2:normaliser}, \(Z(c)\le Z(\min\{c_-,1\})=O(1)\).
The mixed mass lies between fixed multiples of \(e^{-c_+q}\)
and \(e^{-c_-q}\). Hence~\eqref{eq:bins} holds with \(b_I=1\) and
\(\psi_n(q)=q\), and the endpoint mass is bounded below.
This gives \(F_s\asymp H^{\gamma_s}\) and the last row of Table~\ref{tab:hyperpriors}.

The posterior mean can also attain the oracle risk when the support of the mixing law extends to zero.
Consider the density proportional to \(\exp\{-\exp(c^{-3})\}\) on
\((0,1)\) in~Section~\ref{sec:mixing}. For large \(q\), put
\(l=(\log q)^{-1/3}\). If \(c\le l\), then \(\exp(c^{-3})\ge q\).
If \(c>l\), then \(cq>lq\). Thus the mass in~\eqref{eq:mixture} is at most
\(Ce^{-lq}\). On \([2l,3l]\) we have \(\exp(c^{-3})\le q^{1/8}\)
and \(Z(c)\lesssim1+\log(1/l)\). The mass is at least
\[
        \frac{c_0 l}{1+\log(1/l)}\exp(-3lq-q^{1/8})
                       \ge c_1 e^{-Clq}.
\]
For bounded \(q\) the interval \(1/2\le c\le1\) gives a positive lower
bound. Hence~\eqref{eq:bins} holds with \(b_I=1\) and
\(\psi_n(q)=q/\log^{1/3}(e+q)\). We verify~\eqref{eq:growth} below.
Since \(\log(e+T)=O(H)\) and \(\gamma_s\ge1/2\),
\(\psi_n(T)/s\gtrsim H^{1/6}\). Thus~\eqref{eq:criteria} shows that the posterior mean attains the oracle risk throughout the sparsity range.

\leavevmode\phantomsection\label{prf:attain}\emph{Attaining both goals (Proposition~\ref{prop:attain}).}
Fix the prior family and \(\chi\) in~\eqref{eq:growth}. The proof of
\eqref{s1:qs} gives \(F_s\lesssim H^{\gamma_s}\log^\chi(e+s)\).
To show that this order is attainable, set
\(\psi_n(q)=q\log^\chi(e+q)\). This penalty and the preceding one
both satisfy~\eqref{eq:growth}. Indeed, for \(t\ge1\),
\[
       1\le\frac{\log(e+tq)}{\log(e+q)}\le1+\log t .
\]
For \(q\log^u(e+q)\) with \(u=\chi\) or \(u=-1/3\), the ratio of
the penalties at \(tq\) and \(q\) is therefore between constant
multiples of \(t^{1/2}\) and \(t^{3/2}\). Both functions are increasing.

For the product prior, assign weight \(\exp\{-\psi_n(Q_\ell)\}\) to each integer \(1\le\ell\le L_e\). For the horseshoe and the slab, multiply
the half-Cauchy and uniform densities, respectively, by
\(\exp\{-\psi_n(p\tau)\}\) and normalize. On each bin
\(\psi_n(p\tau)\asymp\psi_n(q_I)\) by~\eqref{eq:growth}. At the endpoint and
beyond it the multiplier is bounded away from zero. The bin and tail
bounds proved above therefore apply to these three priors.

With this penalty,~\eqref{eq:balance} reads
\(s=q_s\{H^{-\gamma_s}+\log^\chi(e+q_s)\}\).
Hence \(s/\{2\log^\chi(e+s)\}\le q_s\le s\), which gives
\(\log(e+q_s)\asymp\log(e+s)\), also for bounded \(s\).
It follows that \(F_s\asymp H^{\gamma_s}\log^\chi(e+s)\).
This order diverges. By~\eqref{s2:goals}, both goals are therefore
attainable exactly when
\[
                  s=o\{\svar H^{\gamma_s}\log^\chi(e+s)\}.
\]
This proves~\eqref{eq:both} without using \(s\) to choose the hyperprior.

\emph{A penalty outside the class.}
For the product prior with weights \(\exp(-Q_\ell^\nu)\) on \(1\le\ell\le L_e\),
fixed \(\nu>1\) violates~\eqref{eq:growth}. We show that
\begin{equation}\label{s2:power}
 \sup_{\beta^*\in\Theta_s} R_n(\beta^*)\sim 2s A_\nu,\qquad
 A_\nu=\log(p/s^{1/\nu}).
\end{equation}
As in Theorem~\ref{thm:main}(i), we allow \(|S|\le s\) and arbitrarily weak signals.

The prior assigns \(L_e\) mass at least \(1/L_e\), so the restriction in
\eqref{s1:restrict} still holds. Since
\(A_s\le A_\nu\le\log p\), choose a reference bin \(I'\) with
\(d_{I'}=A_\nu+O(1)\). Then \(Q_{I'}^\nu\asymp s\) and
\(pU_{I'}\le Q_{I'}\lesssim s\). For a bin \(I\) corresponding to fewer scale factors than \(I'\), put \(k=d_{I'}-d_I\).
The log prior ratio is \(Q_{I'}^\nu(1-e^{\nu k})\le Cs-c_0se^{\nu k}\).
On \(\mathcal E\) the signals and the observation at any one omitted null coordinate contribute
at most \(Cs(1+k)\) to the loglikelihood ratio. Thus \eqref{s1:odds}
gives \eqref{s1:weak} with \(I'\) as the reference bin,
even after we condition on an observation at a null coordinate. The upper bound based on
\eqref{s1:hcompare} now gives \(R_0\lesssim pU_{I'}\lesssim s\).

For bins with more scale factors, the log prior ratio is at most \(Cs\).
In the proof following \eqref{s1:cap}, the reference density
at \(|x|\le C_2H^{1/2}\) is now at least
\(\exp(-A_\nu-C\log H)\). For larger observations the density ratio
is still bounded. For the shrinkage loss \(D_S\) of Appendix~\ref{sm:risk},
we can therefore replace \(A_s\) by \(A_\nu\) in the same argument.
For \(t\ge0\) this gives
\[
 E^*[1_{\mathcal E}\widetilde\Pi\{D_S>s(A_\nu+C_4\log H)+t
                         \mid\boldsymbol{x}\}]\le Ce^{-t/4}.
\]
Integration and the triangle inequality give the upper bound in
\eqref{s2:power}, since \(A_\nu\asymp H\).

For the lower bound take \(s\) signals of standardized size
\(\mu=(1-\epsilon)(2A_\nu)^{1/2}\), with \(0<\epsilon<1\) fixed.
The corresponding coefficient vector lies in \(\Theta_s\) for large
\(n\), since \(\sigma^*\mu/n^{1/2}\to0\). At each signal,
\(|x_j|\le(1-\epsilon/2)(2A_\nu)^{1/2}\) with probability tending
to one. By \eqref{s1:restrict} and the bound for bins with fewer scale factors,
the posterior mass of
\(d<A_\nu-K\log H\) tends to zero in probability for fixed large \(K\).
For the remaining regular values of \(L\) and \(r\in\mathcal I\),
\eqref{s1:g} and \eqref{s1:marg} give
\(h_{z,r}(x_j)\le CH^K e^{-c_\epsilon A_\nu}\) on this event.
Consequently \(\hat\theta_j/\mu\to0\) in probability.
The expected squared error is at least \(\mu^2\{1-o(1)\}\)
at each signal. Sum over the signals and let \(\epsilon\downarrow0\)
to prove~\eqref{s2:power}.

\subsection{Signal Strength and the Limiting Risk Ratio}\label{sm:signals}

Assume~\eqref{eq:bins}--\eqref{eq:end} and \(|S|=s\), allowing \(M_n\) to be large.
By~\eqref{eq:Rj}, proved in \eqref{s1:active}, shrinking a signal near \(\rho_s=(2A_s)^{1/2}\) to zero incurs a squared error of about \(2A_s\). To attain the oracle risk,
the probability of falling below \(\rho_s\) must therefore be \(o(1/A_s)\),
which determines the gap needed above \(\rho_s\).

\emph{A lower bound on all signals.}
Let \(\Theta_s(m)\) be the nonempty class in~\eqref{eq:uniform}.
If \(A_s\bar\Phi(m-\rho_s)\to0\), then \(m>\rho_s\) eventually,
and~\eqref{eq:Mn} gives
\[
      \sup_{\beta^*\in\Theta_s(m)} M_n/s
                     \le 2A_s\bar\Phi(m-\rho_s)\to0 .
\]
If \(F_s\to\infty\) as well,~\eqref{eq:expansion} shows that the posterior mean attains the oracle risk uniformly.
This proves sufficiency in~\eqref{eq:uniform}. For necessity, take all \(s\) standardized magnitudes equal to
\(\max(m,\rho_s)\). This choice is admissible because the class is
nonempty and \(\rho_s=O(H^{1/2})=o(n^{1/2})\).
With \(d_n=(m-\rho_s)_+\),~\eqref{eq:expansion} gives
\[
 \frac{R_n}{s}-1=\frac{R_0}{s}+2A_s\bar\Phi(d_n)
                  +o\{F_s^{-1}+A_s\bar\Phi(d_n)\},
 \qquad \frac{R_0}{s}\asymp F_s^{-1}.
\]
Both leading terms are nonnegative and must tend to zero for uniform attainment of the oracle risk. This rules out \(m\le\rho_s\) on any subsequence
and proves necessity.

\emph{The transition.}
For fixed real \(x\), define
\(d_x=\{2\log A_s-\log\log A_s+x\}^{1/2}\) for large \(n\).
Mills' ratio gives
\begin{equation}\label{s2:mills}
 2A_s\bar\Phi\{d_x\}
 \sim \frac{2A_s e^{-d_x^2/2}}{(2\pi)^{1/2}\,d_x}
 =\frac{2(\log A_s)^{1/2}}{(2\pi)^{1/2}\,d_x}e^{-x/2}
 \longrightarrow \frac{e^{-x/2}}{\pi^{1/2}}.
\end{equation}
The term \(-\log\log A_s\) in \(d_x^2\) compensates for the factor
\(1/d_x\) in the normal tail. The tail condition in~\eqref{eq:uniform} has the equivalent form
\[
       d_n^2-2\log A_s+\log\log A_s\longrightarrow+\infty .
\]
Indeed, if the displayed limit holds, then \(d_n\ge d_x\) eventually for every fixed \(x\). By monotonicity,
\(\limsup_n 2A_s\bar\Phi(d_n)\le e^{-x/2}/\pi^{1/2}\).
Letting \(x\to\infty\) gives the tail condition in~\eqref{eq:uniform}.
If the limit fails, then \(d_n\le d_x\) along a subsequence for some
fixed \(x\), and~\eqref{s2:mills} bounds the scaled tail away from
zero on that subsequence. This proves the equivalence.

Now suppose \(F_s\to\infty\) and all gaps equal \(d_n\ge0\) with \(d_n^2=d_x^2+o(1)\),
as in~\eqref{eq:window}. Replacing \(x\) by \(x+o(1)\) leaves the limit in
\eqref{s2:mills} unchanged. Since \(F_s\to\infty\),~\eqref{eq:expansion} gives
\[
       \frac{R_n}{s}=1+2A_s\bar\Phi(d_n)+o(1)
                  \longrightarrow 1+\frac{e^{-x/2}}{\pi^{1/2}}.
\]
All the excess risk in the limit comes from excessive shrinkage of signals.
Since \(M_n=O(s)\) and all the signals reach \(\rho_s\), Theorem~\ref{thm:main}(iv)
still gives efficient inference precisely when \(s=o(\svar F_s)\).

\emph{Unequal gaps.}
Suppose \(|\theta_j|\ge(1+\epsilon)\rho_s\) outside a set \(T\). By~\eqref{eq:Mn},
\[
 M_n\le 2sA_s\bar\Phi(\epsilon\rho_s)
          +\sum_{j\in T}\min\{1+\theta_j^2,2A_s\}.
\]
The first term is \(o(s)\) for fixed \(\epsilon>0\).
Thus \(\sum_{j\in T}(1+\theta_j^2)=o(s)\) suffices for \(M_n=o(s)\).
This covers \(o(s)\) exceptions of bounded magnitude. The cap \(2A_s\)
also allows \(o(s/A_s)\) exceptions of arbitrary magnitude. With
\(F_s\to\infty\), either condition suffices for the posterior mean to attain the oracle risk by Theorem~\ref{thm:main}(iii).
The example following~\eqref{s1:belowlo} shows why necessity
requires a lower bound on the signal magnitudes.

\emph{Comparing the two losses at fixed sparsity.}
Take \(p=n\), \(0<\eta<1/2\) and \(s\asymp \svar H^{1/4}\).
For the normal product prior with \(c_n=c>0\) in~\eqref{eq:linear},
\(F_s=1+cH^{\gamma_s}\) and \(s/(\svar F_s)\to0\).
In the window~\eqref{eq:window}, \(M_n/s\) tends to the positive
limit in~\eqref{s2:mills}. Theorem~\ref{thm:main}(iv) gives efficient inference, whereas the limiting risk ratio exceeds one.

Keeping the same sparsity and prior, increase the common gap until
\(2A_s\bar\Phi(u_j)=H^{-1/4}\). Then \(M_n=sH^{-1/4}=o(s)\).
Both goals hold by Corollary~\ref{cor:two}. Since \(H^{1/4}/F_s\to0\),
\eqref{eq:expansion} gives
\[
 R_0\asymp s/F_s=o(\svar),\qquad
 R_n-s\sim M_n\asymp \svar .
\]
Using the total excess risk in place of \(R_0\) in~\eqref{eq:two}
would therefore give the wrong conclusion for inference on the error variance.

For still larger gaps, \(M_n=o(s/F_s)\) gives \(R_n-s\sim R_0\).
Indeed, if every gap is at least \(2(\log A_s)^{1/2}\), Mills' ratio
gives \(M_n/s=O[1/\{A_s(\log A_s)^{1/2}\}]=o(1/F_s)\) by
\eqref{s1:qs}. A fixed relative margin suffices as well,
since \(u_j\ge\epsilon\rho_s\ge2(\log A_s)^{1/2}\) for large \(n\).

\subsection{Attaining the Oracle Risk with a Fixed Number of Scale Factors}\label{sm:fixed}

Fix the number of scale factors \(L\) in advance. Take \(p=n\) and keep \(s\ge1\), the nonzero
coefficients and \(v^*\) fixed. We still integrate over \(v\) under
its independent inverse gamma prior. For \(b_n=L/H\) in a compact
subinterval of \((b_0,\infty)\), we will show that
\begin{equation}\label{s2:fixedrisk}
 R_0\asymp n^{1-J(b_n)}H^{-\alpha(b_n)},\qquad
 R_S=s+O(n^{-1/2}).
\end{equation}

\emph{Integrating over the variance.}
Since \(J(b_n)\) is bounded above and away from zero, we can include
these values of \(L\) in the regular range of Appendix~\ref{sm:moments}.
Put \(a_L=H^{-1/2}e^{-HJ(b_n)}\). To prove concentration on
\(\mathcal I=[1-H^{-6},1+H^{-6}]\) as in~\eqref{s1:restrict},
we replace the last bin by the fixed value of \(L\). On \(\mathcal E\),
\(m_{L,r}\ge(1-Ca_L)\phi_r\) at null coordinates and each fixed signal costs
at most \(CH\) on the log scale by~\eqref{s1:g} and~\eqref{s1:marg}.
Integrating over \(1\le r\le1+n^{-2}\) bounds the denominator relative
to the true density below by \(\exp\{-C(H+na_L)\}\).
Since \(H+na_L=o(nH^{-12})\), the cosine test in Appendix~\ref{sm:location}
gives \(E^*\{\Pi(r\notin\mathcal I\mid\boldsymbol{x},L)\}=O(n^{-A})\)
for any fixed \(A>0\).

At a null coordinate, \(|x_j|\le C_1H^{1/2}\) on \(\mathcal E\).
The log derivative bound following \eqref{s1:scorebd} gives
\[
 \frac{h_{L,r}(x_j)}{h_L(x_j)}=1+O(H^{-5})\qquad(r\in\mathcal I).
\]
The same relative bound holds after averaging over this interval.
By \eqref{s1:moments}, the risk at null coordinates with \(r=1\) is
\[
 (n-s)E_0\{Z^2 h_L(Z)^2\}\asymp
          n e^{-HJ(b_n)}H^{-\alpha(b_n)}.
\]
This is bounded below by a fixed inverse power of \(n\).
Taking \(A\) and \(C_1\) large makes the errors from the two
restrictions negligible relative to it. At each signal,
\(|x_j|\asymp n^{1/2}\) on \(\mathcal E\). By
\eqref{s1:marg} and \eqref{s1:prec},
\(|x_j|\{1-h_{L,r}(x_j)\}=O(n^{-1/2})\) uniformly on \(\mathcal I\).
Expanding the squared error about \(x_j-\theta_j=Z_j\) gives risk
\(1+O(n^{-1/2})\) per signal. This proves~\eqref{s2:fixedrisk}.

\emph{The critical number of scale factors.}
For \(L=bH+O(1)\) with fixed \(b>b_0\), the order of \(R_0\) is
\(n^{1-J(b)}H^{-\alpha(b)}\). This tends to zero exactly when
\(J(b)\ge1\), including equality because \(\alpha(b)>0\).
Since \(J(b_R)=1\) and \(J\) is strictly increasing above \(b_0\),
the posterior mean attains the oracle risk exactly when \(b\ge b_R\).

To see why the remainder in \(L\) matters, write \(L=b_RH+u\)
with \(u=O(\log H)\), and let \(j_R=J'(b_R)>0\).
Taylor expansion gives \(HJ(b_n)=H+j_Ru+O(u^2/H)\) and
\(\{\alpha(b_n)-\alpha_R\}\log H=O(|u|\log H/H)\). Thus
\begin{equation}\label{s2:boundary}
            R_0\asymp\exp\{-j_Ru-\alpha_R\log H\}.
\end{equation}
In~\eqref{s2:boundary}, \(u=O(1)\) gives \(R_0\to0\), while
\(u=-(\alpha_R/j_R)\log H+O(1)\) gives \(R_0\asymp1\).
In both cases \(L/H\to b_R\). A change of order \(\log H\), as under the
fixed positive linear penalty in Appendix~\ref{sm:hyperprior}, can decide
whether the posterior mean attains the oracle risk.
% computations.tex
\section{Numerical Methods and Sensitivity Analysis}\label{sm:sim}
\subsection{Simulation Design and Posterior Integration}\label{sm:design}

We set \(p=n\), \(v^*=1\) and \(S=\{1,\ldots,s\}\). We generated independent
\(x_j\sim N(\theta_j,1)\) with \(\theta_j=k\rho_s\) on \(S\) and zero elsewhere,
where \(\rho_s=(2A_s)^{1/2}\) and \(A_s=\log(n/s)\).
Section~\ref{sec:numerical} reports results for \(k=3\). We repeated the
comparison with \(k=2\). In both cases the gap \((k-1)\rho_s\) grows faster than
\((2\log A_s)^{1/2}\), placing the signals above the transition in~\eqref{eq:window}.
The risk ratios refer to these signal vectors. The supremum in
Theorem~\ref{thm:main}(i) also includes signals below the threshold.

We used the ten sample sizes
\[
 n/1000\in\{1,2,5,10,20,50,100,200,500,1000\}.
\]
For both prior families we took \(s\) nearest to \(\svar=n^{1/2}/\log n\).
For the Cauchy slab we also used \(s=2\) and \(s\) nearest to
\((n/\log n)^{1/2}\). At each \((n,s)\) we used the same \(2000\) independent
noise vectors for all priors and both signal strengths. Only the observations
entered the fit.

\emph{Joint posterior.}
To evaluate the risk in~\eqref{eq:risk}, we averaged the conditional posterior
means over shrinkage and variance before squaring the errors.
Squaring first would add the posterior variance of the conditional means
to the loss. Put \(a=(n/2)^{1/2}\) and \(y=a\log v\).
Since \(r=v\), the kernels in~\eqref{s1:kernel} and the independent
inverse gamma prior with shape 2 and scale 1 give
\begin{equation}\label{s3:joint}
 \begin{aligned}
 \mathrm{d}\Pi(z,y\mid x)&\ \propto\
   v^{-2}e^{-1/v}\prod_{j=1}^n m_{z,v}(x_j)\,\pi_n(\mathrm{d}z)\,\mathrm{d}y,
    \qquad v=e^{y/a},\\
 \hat\theta_j&=x_j\int h_{z,v}(x_j)\,\mathrm{d}\Pi(z,y\mid x).
 \end{aligned}
\end{equation}
The factor \(v^{-2}\) includes the Jacobian \(v/a\).
We used a grid in \(\log v\) for~\eqref{s3:joint}.

\emph{Cauchy slab.}
We compared the uniform and \(\mathrm{Beta}(1,1+p)\) priors on the slab
weight \(\tau\), with \(z=-\log\tau\). For a single observation \(t\), let
\(B=w\{(t+i)/(2v)^{1/2}\}/(2\pi v)^{1/2}\), where \(w\) is the
Faddeeva function. The convolution with a standard Cauchy density gives
\[
 m_{z,v}(t)=(1-\tau)\phi_v(t)+\tau\operatorname{Re}B,\qquad
 t m_{z,v}(t)h_{z,v}(t)=\tau\operatorname{Im}B .
\]
We used Gauss--Legendre quadrature to integrate over \(\tau\).

\emph{Normal product priors.}
For the number of scale factors \(z=L\), we summed over \(L=1,\ldots,L_e\).
For \(D=\sum_{j=1}^z\log|G_j|\), the squared local scale is
\(W^2=ne^{2D}\). We used the fast Fourier transform to convolve the
densities \(2e^u\phi(e^u)\) of the summands in \(D\).

The unpenalized prior (\(c=0\)) is uniform on \(1,\ldots,L_e\).
We compared it with the fixed penalty \(c=1/3\) and three mixtures
in~\eqref{eq:mixture}. The bounded mixture uses \(c\) uniform on
\((1/6,1/2)\), the beta mixture uses \(c\sim\mathrm{Beta}(1/2,1)\) and the
rapidly vanishing mixture has density proportional to
\(\exp\{-\exp(c^{-3})\}\) on \((0,1)\).
For each mixture we normalized the prior probabilities for \(L\) at each
\(c\) before integrating over \(c\) by Gauss--Legendre quadrature.

\subsection{Risk and Inference on the Error Variance}\label{sm:accuracy}

For each sample, we compared the posterior of \(T=a(v-1)\) with the oracle
law \(N(Z_{\rm or},1)\) in~\eqref{eq:efficient}, where
\mbox{\(Z_{\rm or}=(2n)^{-1/2}\sum_{j>s}(x_j^2-1)\)}.
Let \(f_x\) denote the marginal posterior density of \(y\).
Since \(\mathrm{d}T/\mathrm{d}y=e^{y/a}\), the total variation distance is
\begin{equation}\label{s3:tv}
 D_{\rm TV}(x)=1-\int_{\mathbb R}\min\big[
 f_x(y),\,e^{y/a}\phi\{a(e^{y/a}-1)-Z_{\rm or}\}\big]\,\mathrm{d}y .
\end{equation}
This expression includes the normal probability below \(-a\), outside the support of \(T\).

\begin{figure}[!t]
\centering
\begingroup
  \edef\plottext{\csname descriptionslab-weak\endcsname}%
  \BeginAccSupp{method=escape,Alt={\plottext}}%
  \includegraphics[width=.82\linewidth]{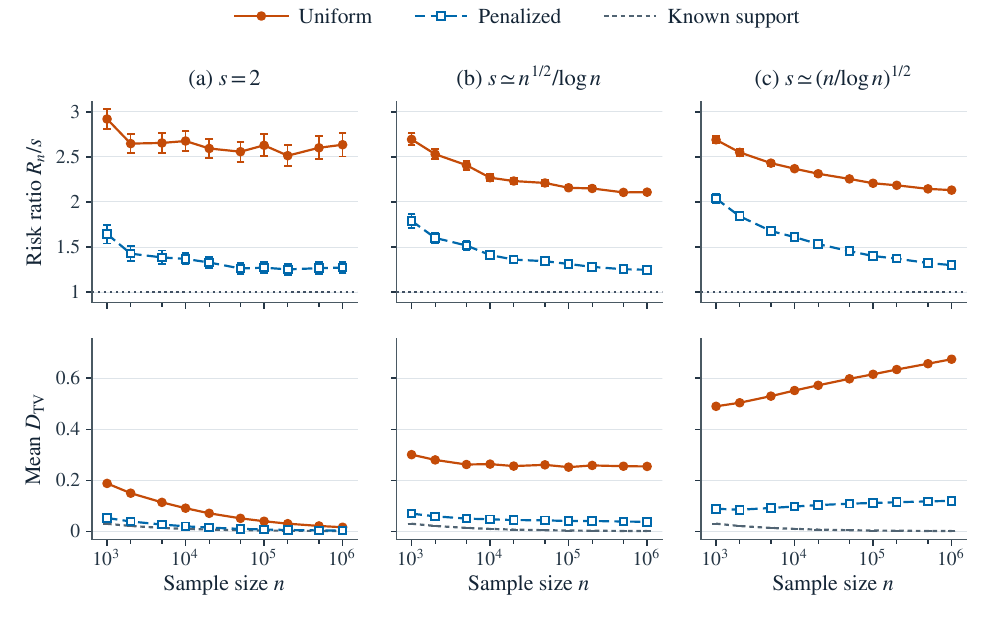}%
  \EndAccSupp{}%
\endgroup
\linespread{1.04}\small
\caption[Risk and inference on the error variance for the Cauchy slab]{Cauchy slab with \(k=2\).
The two rows show \(R_n/s\) and the mean distance in~\eqref{s3:tv}, as in Figure~\ref{fig:tv}.
Vertical bars show \(\pm1.96\) Monte Carlo standard errors over \(2000\) replications.}
\label{fig:oracle-supp-slab}
\end{figure}

The equal-tailed \(95\%\) credible interval covers \(v^*=1\) if
\(\operatorname{pr}(y\le0\mid x)\) lies in \([0.025,0.975]\).
For the grey curves in Figures~\ref{fig:tv} and~\ref{fig:oracle-supp-slab},
only observations at null coordinates inform the variance.
We applied~\eqref{s3:tv} to the resulting inverse gamma posterior
with shape \(2+(n-s)/2\) and scale \(1+\sum_{j>s}x_j^2/2\).

\emph{Monte Carlo averages.}
We evaluated~\eqref{s3:tv} separately for each sample and then averaged
the distances. To estimate \(R_0/s\) and \(R_S/s\) we averaged
\[
       \frac{1}{s}\sum_{j>s}\hat\theta_j^2,\qquad
       \frac{1}{s}\sum_{j\le s}(\hat\theta_j-k\rho_s)^2 ,
\]
respectively. Each Monte Carlo standard error is the sample standard
deviation divided by \(2000^{1/2}\). For paired comparisons we applied
the same rule to the differences within replications.

\emph{Numerical checks.}
For a small set of pilot samples, generated separately from the main
simulations, we refined the grids and quadrature rules
and widened the integration ranges. The absolute changes in the total
variation distance, the posterior mean of \(T\) and the squared loss per
signal were all below \(10^{-5}\). No coverage decision changed.

% Place each sensitivity analysis with its figure and table.
\setlength{\floatsep}{14pt plus 1pt minus 2pt}
\setlength{\textfloatsep}{12pt plus 1pt minus 2pt}
\setlength{\abovecaptionskip}{7pt}
\setlength{\belowcaptionskip}{0pt}
\setlength{\captionindent}{0pt}

\clearpage
\begin{table}[!t]
\centering
\begingroup
\linespread{1}\footnotesize
\setlength{\tabcolsep}{3pt}
\renewcommand{\arraystretch}{1.08}
\begin{tabular*}{\linewidth}{@{\extracolsep{\fill}}rrlrrrr@{}}
\toprule
\(s\)&\(k\)&Prior on \(\tau\)&Mean \(D_{\rm TV}\)&Mean displacement&Mean s.d.&Coverage (\%)\\
\midrule
72&3&Unpenalized&\(0.255\)&\(-0.651\)&\(1.004\)&\(90.65\ (0.65)\)\\
72&2&Unpenalized&\(0.254\)&\(-0.648\)&\(1.004\)&\(90.65\ (0.65)\)\\
72&3&Penalized&\(0.038\)&\(-0.095\)&\(1.000\)&\(94.75\ (0.50)\)\\
72&2&Penalized&\(0.037\)&\(-0.092\)&\(1.000\)&\(94.75\ (0.50)\)\\[3pt]
269&3&Unpenalized&\(0.677\)&\(-1.988\)&\(1.009\)&\(48.35\ (1.12)\)\\
269&2&Unpenalized&\(0.674\)&\(-1.975\)&\(1.009\)&\(49.20\ (1.12)\)\\
269&3&Penalized&\(0.126\)&\(-0.316\)&\(1.001\)&\(93.85\ (0.54)\)\\
269&2&Penalized&\(0.119\)&\(-0.299\)&\(1.001\)&\(94.05\ (0.53)\)\\
\bottomrule
\end{tabular*}
\par\endgroup\medskip
\linespread{1.04}\small
\caption[Inference on the error variance for the Cauchy slab at \(n=10^6\)]{Inference on the error variance for the Cauchy slab at \(n=10^6\) under the priors in Figure~\ref{fig:oracle-supp-slab}. Displacement is \(E(T\mid x)-Z_{\rm or}\)
and s.d. denotes the posterior standard deviation of \(T\).
Parentheses give Monte Carlo standard errors for coverage in percentage points.}
\label{tab:coverage}
\end{table}
\subsection{Cauchy Slab with Weaker Signals}\label{sm:slab}
Figure~\ref{fig:oracle-supp-slab} shows the two scales in Corollary~\ref{cor:two}.
At \(n=10^6\), increasing \(s\) from 72 to 269 under the unpenalized prior
changed the estimated risk ratio from \(2.109\) to \(2.132\).
The estimates of \(R_0/s\) were nearly equal (\(0.987\) and \(0.985\)),
yet \(R_0/\svar\) rose from \(0.98\) to \(3.66\).
The mean distance rose from \(0.254\) to \(0.674\) and coverage of the \(95\%\) intervals fell from
\(90.65\%\) to \(49.20\%\). The penalized prior gave lower estimated risk ratios
and mean distances in all 30 settings.

At \(s=269\) the unpenalized prior placed the posterior mean of \(T\) nearly
two units below \(Z_{\rm or}\) on average at both strengths, yet the posterior
standard deviation stayed near one under both priors (Table~\ref{tab:coverage}).

\clearpage
\begin{figure}[!t]
\centering
\begingroup
  \edef\plottext{\csname descriptionproducts-weak\endcsname}%
  \BeginAccSupp{method=escape,Alt={\plottext}}%
  \includegraphics[width=.82\linewidth]{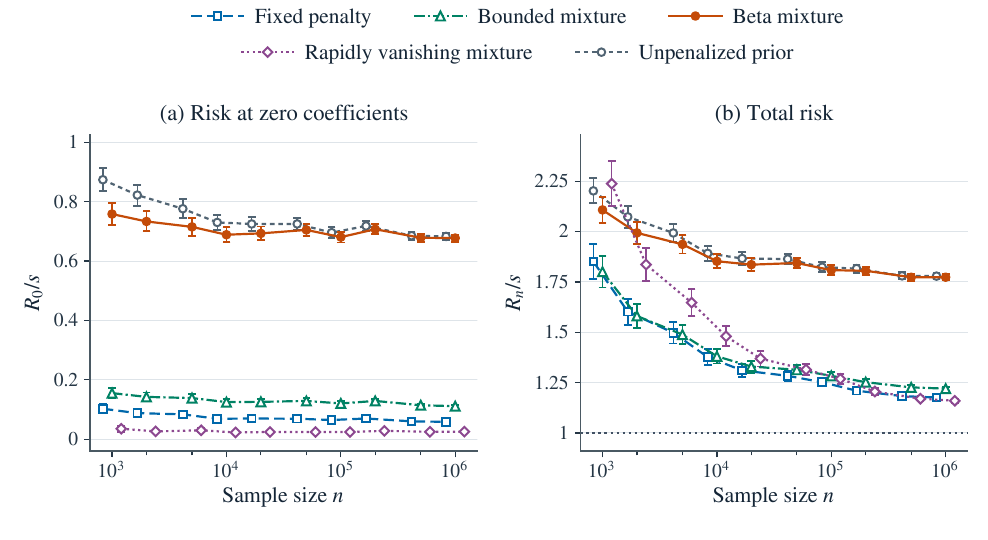}%
  \EndAccSupp{}%
\endgroup
\linespread{1.04}\small
\caption[Risk for the normal product prior]{Normal product priors with \(k=2\) and \(s\) nearest to \(\svar\).
Panels (a) and (b) show \(R_0/s\) and \(R_n/s\) for the beta mixture and four other priors.
The horizontal dotted line in (b) marks one.
Bars show \(\pm1.96\) Monte Carlo standard errors over \(2000\) replications. Offsets separate methods.}
\label{fig:oracle-supp-product}
\end{figure}
\begin{table}[!t]
\centering
\begingroup
\linespread{1}\footnotesize
\setlength{\tabcolsep}{3pt}
\renewcommand{\arraystretch}{1.08}
\begin{tabular*}{\linewidth}{@{\extracolsep{\fill}}rrrccc@{}}
\toprule
\(n\)&\(s\)&\(k\)&\(\Delta R_0/s\)&\(\Delta R_S/s\)&\(\Delta R_n/s\)\\
\midrule
\(1000\)&5&3&\(0.743\ (0.017)\)&\(-0.007\ (0.0002)\)&\(\phantom{-}0.737\ (0.017)\)\\
\(1000\)&5&2&\(0.723\ (0.017)\)&\(-0.853\ (0.035)\)&\(-0.130\ (0.039)\)\\
\(2000\)&6&2&\(0.707\ (0.016)\)&\(-0.550\ (0.025)\)&\(\phantom{-}0.157\ (0.029)\)\\
\(10^6\)&72&2&\(0.652\ (0.005)\)&\(-0.039\ (0.002)\)&\(\phantom{-}0.613\ (0.006)\)\\
\bottomrule
\end{tabular*}
\par\endgroup\medskip
\linespread{1.04}\small
\caption[Risk differences between two mixing laws on \((0,1)\) for the normal product prior]{Risk differences for the normal product prior, beta mixture minus rapidly vanishing mixture.
The latter has density proportional to \(\exp\{-\exp(c^{-3})\}\) on \((0,1)\).
Parentheses give paired Monte Carlo standard errors. Entries are rounded separately.}
\label{tab:s3:loss}
\end{table}
\subsection{Normal Product Priors with Weaker Signals}\label{sm:product}

\emph{A common mean penalty coefficient.}
In Figure~\ref{fig:oracle-supp-product}, the fixed penalty, the bounded mixture
and the beta mixture all have mean coefficient \(1/3\).
At all ten sample sizes the beta mixture had higher estimated \(R_0/s\)
and \(R_n/s\) than the bounded mixture. At \(n=10^6\) the
difference in \(R_n/s\) was \(0.553\) (paired standard error \(0.004\)),
close to \(0.569\) for \(k=3\).

\emph{A common support.}
The beta mixture and the rapidly vanishing mixture in Section~\ref{sec:mixing} have the same support \((0,1)\) and different means.
Table~\ref{tab:s3:loss} decomposes the risk difference into contributions from null coordinates and signals.

At \(n=1000\) and \(s=5\), reducing \(k\) from 3 to 2 hardly changed
the excess loss at null coordinates under the beta mixture. The reduction in loss on the signals rose from \(0.007\) to \(0.853\), more than offsetting the extra
\(0.723\) at null coordinates. The estimated risk per signal was then lower by \(0.130\).
At \(n=2000\) this reduction fell to \(0.550\), below the extra \(0.707\) at null coordinates. The rapidly vanishing mixture gave lower estimated risk at
all larger sample sizes. At \(n=10^6\), the two methods differed by
only \(0.039\) on the signals and by \(0.652\) at null coordinates.

\clearpage
\bibliographystyle{plainnat}
\bibliography{references}
\end{document}